\documentclass[a4paper]{amsart}
\usepackage[T1]{fontenc}
\usepackage{lmodern}
\usepackage[hmargin=25mm,vmargin=20mm]{geometry}
\usepackage{amsmath,amssymb,amsthm,mathtools}
\usepackage{mathrsfs}

\usepackage{tikz}
\usetikzlibrary{arrows.meta,calc,positioning}
\usepackage{tikz-cd}

\usepackage{enumitem}
\usepackage{booktabs,array}
\usepackage{microtype}
\usepackage{xcolor}

\usepackage[autostyle=false]{csquotes}
\usepackage{xurl}
\usepackage[backend=biber,style=alphabetic,sorting=nyt,giveninits=true,maxbibnames=10]{biblatex}
\AtBeginBibliography{\emergencystretch=1em}

\usepackage[unicode,colorlinks=true,linkcolor=blue!45!black,citecolor=green!35!black,urlcolor=blue!45!black]{hyperref}

\setlist[enumerate,1]{label=\textup{(\roman*)},leftmargin=*}
\setlist[itemize]{leftmargin=*}
\DeclareRobustCommand{\SkipTocEntry}[5]{}

\newtheorem{introtheorem}{Theorem}

\numberwithin{equation}{subsection}
\newtheorem{theorem}[equation]{Theorem}
\newtheorem{proposition}[equation]{Proposition}
\newtheorem{lemma}[equation]{Lemma}
\newtheorem{corollary}[equation]{Corollary}

\theoremstyle{definition}
\newtheorem{definition}[equation]{Definition}
\newtheorem{convention}[equation]{Convention}
\newtheorem{example}[equation]{Example}

\theoremstyle{remark}
\newtheorem{remark}[equation]{Remark}

\DeclareMathOperator{\Aut}{Aut}
\DeclareMathOperator{\cofib}{cofib}

\DeclareMathOperator{\Cone}{Cone}
\DeclareMathOperator{\Conf}{Conf}
\DeclareMathOperator{\conn}{conn}
\DeclareMathOperator{\Diff}{Diff}

\DeclareMathOperator{\fib}{fib}

\DeclareMathOperator{\Fun}{Fun}
\DeclareMathOperator{\hAut}{hAut}
\DeclareMathOperator{\hdim}{hdim}
\DeclareMathOperator{\hEq}{hEq}
\DeclareMathOperator*{\hocolim}{hocolim}
\DeclareMathOperator{\hofib}{hofib}
\DeclareMathOperator*{\holim}{holim}
\DeclareMathOperator{\Hom}{Hom}

\DeclareMathOperator{\id}{id}

\DeclareMathOperator{\interior}{int}
\DeclareMathOperator{\Lie}{Lie}
\DeclareMathOperator{\Map}{Map}
\DeclareMathOperator{\pr}{pr}
\DeclareMathOperator{\Punct}{Punct}
\DeclareMathOperator{\Ran}{Ran}

\DeclareMathOperator{\res}{res}

\DeclareMathOperator{\RHom}{RHom}
\DeclareMathOperator{\tfib}{tfib}
\DeclareMathOperator{\Th}{Th}
\DeclareMathOperator{\Tot}{Tot}
\DeclareMathOperator{\tr}{tr}

\newcommand{\CoAlg}{\mathrm{CoAlg}}
\newcommand{\FI}{\mathrm{FI}}
\newcommand{\Gr}{\mathsf{Gr}}
\newcommand{\HF}{\mathrm{HF}}
\newcommand{\OI}{\mathrm{OI}}
\newcommand{\Sp}{\mathrm{Sp}}
\newcommand{\Spaces}{\mathcal{S}}
\newcommand{\Sub}{\mathsf{Sub}}
\newcommand{\XI}{\mathrm{XI}}

\newcommand{\bbD}{\mathbb{D}}

\newcommand{\bbP}{\mathbb{P}}
\newcommand{\Q}{\mathbb{Q}}
\newcommand{\R}{\mathbb{R}}
\newcommand{\Sph}{\mathbb{S}}
\newcommand{\Z}{\mathbb{Z}}

\newcommand{\calB}{\mathcal{B}}
\newcommand{\calC}{\mathcal{C}}
\newcommand{\calD}{\mathcal{D}}
\newcommand{\calE}{\mathcal{E}}
\newcommand{\calF}{\mathcal{F}}
\newcommand{\calI}{\mathcal{I}}
\newcommand{\calJ}{\mathcal{J}}
\newcommand{\calK}{\mathcal{K}}
\newcommand{\calL}{\mathcal{L}}

\newcommand{\calP}{\mathcal{P}}
\newcommand{\calQ}{\mathcal{Q}}
\newcommand{\calR}{\mathcal{R}}

\newcommand{\calU}{\mathcal{U}}
\newcommand{\calV}{\mathcal{V}}
\newcommand{\calW}{\mathcal{W}}
\newcommand{\calZ}{\mathcal{Z}}

\newcommand{\frakD}{\mathfrak{D}}
\newcommand{\frakS}{\mathfrak{S}}

\newcommand{\sfC}{\mathsf{C}}
\newcommand{\scrA}{\mathscr{A}}
\newcommand{\scrM}{\mathscr{M}}

\newcommand{\finset}[1]{\lbrack #1 \rbrack}
\newcommand{\hatC}{\widehat{\sfC}}
\newcommand{\matchM}{\mathrm{M}}
\newcommand{\overC}{\overline{C}}

\newcommand{\sgn}{\mathrm{sgn}}

\newcommand{\aug}{\mathrm{aug}}
\newcommand{\barLabel}{\mathrm{bar}}
\newcommand{\blk}{\mathrm{blk}}

\newcommand{\clq}{\mathrm{clq}}
\newcommand{\compl}{\mathrm{c}}

\newcommand{\full}{\mathrm{full}}
\newcommand{\gl}{\mathrm{gl}}

\newcommand{\ntc}{\mathrm{n2c}}
\newcommand{\op}{\mathrm{op}}

\newcommand{\st}{\mathrm{st}}
\newcommand{\sub}{\mathrm{sub}}

\definecolor{figblue}{HTML}{246A86}
\definecolor{figred}{HTML}{BF5935}
\definecolor{figgray}{HTML}{737980}
\tikzset{
  diagram arrow/.style={-{Latex[length=2mm]},line width=.65pt},
  diagram edge/.style={line width=.8pt},
  diagram vertex/.style={circle,fill=black,inner sep=1.6pt},
  diagram open vertex/.style={circle,draw=black,fill=white,inner sep=1.4pt,line width=.6pt},
  circleone/.style={draw=figblue,line width=1.3pt},
  circletwo/.style={draw=figred,line width=1.3pt},
  tether/.style={draw=figgray,line width=1.5pt},
}
\title[Homotopy invariance of configuration spaces I]{Homotopy invariance of configuration spaces I:\\Highly connected manifolds}
\author{Najib Idrissi}
\address{Université Paris Cité, Sorbonne Université, CNRS, IMJ-PRG, F-75013 Paris, France}
\email{najib.idrissi-kaitouni@u-pariscite.fr}
\date{\today}
\thanks{The author was supported by the ANR project SHoCoS ANR-22-CE40-0008 and the Institut Universitaire de France.}

\begin{document}
\begin{abstract}
  We prove homotopy invariance of configuration spaces up to $c$ points for $c$-connected closed smooth $d$-manifolds, where $c\geq2$ and $d\geq3$.
  The homotopy equivalences we construct are compatible up to homotopy with point-forgetting maps, permutations, and the inclusions into ambient products.
  It also extends to graphical configuration spaces indexed by finite chordal graphs with clique number at most $c$.
  For $c\geq1$, we also prove that the configuration spaces have equivalent Postnikov truncations in degree $(\max(2,c)+1)(d-2)$ in every arity.
\end{abstract}
\maketitle
\tableofcontents

\addtocontents{toc}{\SkipTocEntry}
\section*{Introduction}

For a manifold $M$ of dimension $d$, the ordered configuration space of $r$ points in $M$ is
\[
  \Conf_r(M)\coloneqq\{(x_1,\ldots,x_r)\in M^r\mid x_i\ne x_j\text{ for }i\ne j\}.
\]
Configuration spaces appear in embedding calculus~\cite{BoavidaWeiss}, factorization homology~\cite{AyalaFrancis}, and motion planning~\cite{Farber}.
An important question is: do homotopy-equivalent manifolds have homotopy-equivalent configuration spaces?
The difficulty is that even if we have a homotopy equivalence between the manifolds, two points of a configuration may have the same image.
For simply connected closed manifolds, the answer is conjectured to be yes.

We give two answers for $c$-connected closed smooth manifolds of dimension at least three.
When $c\geq2$, we prove homotopy invariance for configurations of at most $c$ points.
When $c\geq1$, for an arbitrary number of points, we prove invariance of a Postnikov truncation in a range that grows with $c$.

\addtocontents{toc}{\SkipTocEntry}
\subsection*{Invariance results}

Forgetting points or permuting them gives maps between configuration spaces.
Both invariance theorems give equivalences compatible with these maps.
To state them, we index configurations by finite sets rather than integers.
For a finite set $S$, let $\Conf_S(M)\subset M^S$ be the space of injective maps $S\to M$, so that $\Conf_r(M)=\Conf_{\finset r}(M)$ for $\finset r\coloneqq\{1,\ldots,r\}$.
Let $\FI$ be the category of finite sets and injections, and let $\Spaces$ be the $\infty$-category of spaces.
Precomposition with injections gives the co-FI-space $\Conf_\bullet(M) \in \Fun(\FI^{\op},\Spaces)$.
A subscript $\leq c$ restricts to sets of cardinality at most $c$.

\begin{introtheorem}[Section~\ref{proof:configuration-diagrams}]
  \label{thm:A}
  Let $f:M\simeq N$ be a homotopy equivalence of $c$-connected closed smooth $d$-manifolds, where $d\geq3$ and $c\geq2$.
  There is an equivalence
  \[
    \Conf_\bullet(M)\simeq\Conf_\bullet(N)
    \quad\text{in }\Fun(\FI_{\leq c}^{\op},\Spaces)
  \]
  lying over the product maps $f^S:M^S\to N^S$.
\end{introtheorem}

Let $\frakS_r$ be the symmetric group.
Since the equivalence respects permutations, for $r\leq c$ and $G\leq\frakS_r$ it gives $\Conf_r(M)/G\simeq\Conf_r(N)/G$.

Let $P_jX$ be the Postnikov truncation of $X$, equipped with a map $X\to P_jX$ inducing isomorphisms on homotopy groups in degrees at most $j$ and satisfying $\pi_{>j}(P_jX)=0$.
Even for simply connected closed smooth manifolds, the truncation degree below is independent of the number of points.

\begin{introtheorem}[Section~\ref{proof:postnikov-comparisons}]
  \label{thm:postnikov-comparisons}
  \label{thm:C}
  Let $f:M\simeq N$ be a homotopy equivalence of $c$-connected closed smooth $d$-manifolds, where $d\geq3$ and $c\geq1$.
  Let $j\coloneqq(\max(2,c)+1)(d-2)$.
  There is an equivalence
  \[
    P_j\Conf_\bullet(M)\simeq P_j\Conf_\bullet(N)
    \quad\text{in }\Fun(\FI^{\op},\Spaces).
  \]
  Moreover, $P_j(\Conf_r(M)/G)\simeq P_j(\Conf_r(N)/G)$ for every $r$ and every $G\leq\frakS_r$.
\end{introtheorem}

\addtocontents{toc}{\SkipTocEntry}
\subsection*{Proof strategy: induction}

We prove the first theorem by induction on the number of points, starting from two points.
For the second, we recover the Postnikov truncations from the equivalences up to $\max(2,c)$ points and the suspension spectra of the configuration spaces.

Let $f:M\simeq N$ satisfy the hypotheses of Theorem~\ref{thm:A}.
Proposition~\ref{prop:stable-comparison-diagram} refines results of Knudsen and Malin~\cite{Knudsen,Malin} by giving a fiberwise stable equivalence
\[
  \alpha=\alpha_\bullet(f):\Sigma^\infty_+\Conf_\bullet(M)\simeq(f^\bullet)^*\Sigma^\infty_+\Conf_\bullet(N).
\]
Our induction uses the restrictions of a configuration to several subsets at once.
For example, restriction along $\{1,2\}\sqcup\{2,3\}\to\{1,2,3\}$ sends $(x_1,x_2,x_3)$ to $((x_1,x_2),(x_2,x_3))$.
The pairs that agree at vertex $2$ form the graphical configuration space $\Conf_2(M)\times_M\Conf_2(M)$, in which $x_1$ and $x_3$ may coincide.

In spaces, the individual restrictions determine these simultaneous restrictions (Corollary~\ref{lem:cartesian-coalgebras}).
But the category of spectra is not cartesian, so the stable equivalence $\alpha$ does not automatically respect simultaneous restrictions.
For disjoint subsets of sizes $a,b\geq2$ and for subsets sharing one vertex, respectively, we have extra structure maps
\begin{align*}
  \Sigma^\infty_{M^{a+b},+}\Conf_{a+b}(M)
  &\longrightarrow \Sigma^\infty_{M^a,+}\Conf_a(M)\boxtimes \Sigma^\infty_{M^b,+}\Conf_b(M),
  \\
  \Sigma^\infty_{M^{a+b-1},+}\Conf_{a+b-1}(M)
  &\longrightarrow
  \rho^*(\Sigma^\infty_{M^a,+}\Conf_a(M) \boxtimes \Sigma^\infty_{M^b,+}\Conf_b(M)),
\end{align*}
where $\boxtimes$ is the external smash product and $\rho$ repeats the shared coordinate.
The hyperforest operad records these restrictions and their composites (Section~\ref{sec:configuration-coalgebras}).
This gives us more structure than just the co-FI-space data, which would not be enough to perform the induction step (Remark~\ref{rem:role-of-homotopy}).
At each step we construct an equivalence $g_{\leq r}$ over the maps $f^S$ and a homotopy $h_{\leq r}\colon\Sigma^\infty_+g_{\leq r}\simeq\alpha_{\leq r}$ respecting the augmentations and all these restrictions up to arity $r$ (Definition~\ref{def:full-marked-cones}).

We start the induction with Schultz's two-point equivalence~\cite{Schultz}.
Proposition~\ref{prop:two-point-marking} gives an equivalence $g_2$ over $f^2$ with a homotopy from its fiberwise stabilization to $\alpha$ in arity two.

Now suppose we have constructed the equivalence and homotopy for fewer than $r$ points.
We form a diagram of graphical configuration spaces on $\finset r$ by gluing configurations of fewer points along shared vertices and taking products for disjoint pieces.
The homotopy limit of this diagram is the \emph{matching object} $\Conf_r^{\blk}(M)$, and restriction gives the map $p_r^{\blk}:\Conf_r(M)\to\Conf_r^{\blk}(M)$.
If we stabilize each term over $M^r$ before taking the homotopy limit, we get the \emph{stable matching object} $\Conf_r^{\blk,\st}(M)$.
The \emph{extension target} (Definition~\ref{def:extension-target}) is the homotopy pullback
\[
  T_r(M)\coloneqq\Omega^\infty_{M^r,1}\Sigma^\infty_{M^r,+}\Conf_r(M)
  \times^h_{\Omega^\infty_{M^r,1}\Conf_r^{\blk,\st}(M)}
  \Conf_r^{\blk}(M).
\]
Stabilization and restriction give the block map $u_{r,M}:\Conf_r(M)\longrightarrow T_r(M)$.
Since the homotopy in lower arities respects simultaneous restrictions, the induction hypothesis and $\alpha$ give an equivariant equivalence $T_r(M)\simeq T_r(N)$ over $f^r$ (Proposition~\ref{prop:block-clique-model}).
It remains to find a $\frakS_r$-equivariant map over $f^r$ for which the following square commutes up to equivariant homotopy over $f^r$:
\begin{equation}
  \tag{$\ast$}
  \label{eq:extension-lifting}
  \begin{tikzcd}[column sep=large]
    \Conf_r(M)\ar[r,dashed,"g_r"]\ar[d,"u_{r,M}"']&
    \Conf_r(N)\ar[d,"u_{r,N}"]\\
    T_r(M)\ar[r,"\simeq"']&T_r(N).
  \end{tikzcd}
\end{equation}
The connectivity of $u_{r,M}$ and the homotopy dimension of $\Conf_r(M)$ control the obstructions; for $r\geq3$,
\begin{align*}
  \conn(u_{r,M})\geq\ell_r&\coloneqq r(d-2)+1,
  & \hdim(\Conf_r(M))\leq D_r&\coloneqq rd-c-r+1,
  & D_r-\ell_r=r-c.
\end{align*}
Klein--Williams construct an equivariant obstruction from the cone of the ordinary matching map and obtain an $\ell_r$-connected map on the fiber at a configuration~\cite[\S7.5 and Theorem~C]{KW}.
Including the stabilized configuration space in $T_r(M)$ improves the connectivity bound by $d-2$ over the bound for $p_r^{\blk}$ (Lemma~\ref{lem:matching-connectivity}).
Over a disk, the first nonzero homotopy group of the fiber of $p_r^{\blk}$ has a basis of iterated Whitehead products in which each of the $r-1$ meridians occurs once.
Using the graph complex of Babson--Björner--Linusson--Shareshian--Welker~\cite{BBLSW}, we show that the map on fibers induced by $u_{r,\R^d}$ sends these generators to an integral basis in the same degree.
Products with a repeated meridian first occur $d-2$ degrees later, giving the bound for the block map on a disk, which Section~\ref{sec:block-connectivity} extends to $M$.
For $r,d\geq3$, Corollary~\ref{cor:arone-krushkal} gives the Euclidean obstruction square conjectured by Arone--Krushkal and known in arity three~\cite[Conjecture~7.14, Proposition~2.13 and Remark~2.14]{AroneKrushkal}.
The sphere in the target is the one-point compactification of $d$ copies of the reduced permutation representation, and the square is $\ell_r$-cartesian on underlying spaces.
When $3\leq r\leq c$, we have $D_r\leq\ell_r$, so Proposition~\ref{prop:equivariant-lifting} yields the equivariant lift in \eqref{eq:extension-lifting}.

When $r=c+1$, we have $D_r-\ell_r=1$, so for the first time a primary obstruction can occur.
For $c\geq1$ and $r,d\geq3$, the map on fibers of the block map induced by the inclusion of a disk is $(\ell_r+c-1)$-connected and induces equivariant maps on homotopy groups (Theorem~\ref{thm:original-disk-locality}).
Thus for $c\geq2$ the coefficient group $\pi_{\ell_r}\hofib(u_{r,N})$ of the primary obstruction can be computed over a disk.
In Part~II~\cite{IdrissiII}, we compute the obstruction group and describe how the obstruction class depends on the choices made in smaller arities.
This calculation gives stronger invariance results for $\Conf_3$ and $\Conf_4$.

For a simply connected closed smooth $d$-manifold with $d\geq3$ and an integer $q\geq2$, replace the $(q+1)$-point configuration spaces by their extension targets and take homotopy limits over subsets of size at most $q+1$.
Proposition~\ref{prop:postnikov-model-connectivity} shows that the map from configurations to the resulting model induces an equivalence on the $(q+1)(d-2)$-Postnikov truncations in every arity.
Theorem~\ref{thm:postnikov-comparisons} follows with $q=\max(2,c)$, using Proposition~\ref{prop:two-point-marking} for $c\leq2$ and the induction above for $c\geq3$.

The equivalences in Theorem~\ref{thm:A} also apply to configurations in which we allow some of the points to coincide.
For a finite simple graph $\Gamma=(V,E)$, the graphical configuration space $\Conf_\Gamma(M)\subset M^V$ consists of the tuples in which the points at the ends of each edge are distinct.
Theorem~\ref{thm:chordal-invariance} gives invariance for chordal graphs with clique number at most $c$, with no bound on the total number of vertices.
The equivalences respect graph automorphisms and induce equivalences on homotopy orbits.

\addtocontents{toc}{\SkipTocEntry}
\subsection*{Choices and families}

The induction leaves a choice of lift at each step.
The connectivity of the space of choices determines a range in which the construction also works for families of homotopy equivalences between two fixed manifolds.
For $2\leq r\leq c$, the space of FI equivalences over $f$ realizing the fixed stable equivalence $\alpha$ up to arity $r$ is $(c-r-1)$-connected (Proposition~\ref{prop:marked-comparison-connectivity}).
In particular, this space is nonempty at $r=c$ and path-connected for $r<c$.

For the same manifolds $M$ and $N$, fix $2\leq q\leq c$ and let $(B,B_0)$ be a finite CW pair with $\dim B\leq c-q$.
Let $f:B\to\hEq(M,N)$ be a family in the space of homotopy equivalences from $M$ to $N$.
Any family over $B_0$ of FI equivalences realizing $\alpha_\bullet(f_b)$ up to arity $q$ extends over $B$.
Each such extension gives a family over $B$ of equivalences of the $(q+1)(d-2)$-Postnikov truncations in every arity, natural for all injections of finite sets (Corollary~\ref{cor:families-marked-equivalences}).
Here the manifolds are fixed and the homotopy equivalence varies.
Invariance can fail for manifold bundles.
In Section~\ref{sec:families} we construct a fiber-homotopy trivial smooth $S^3$-bundle over $S^4$ whose fiberwise three-point configuration bundle is not fiber-homotopy trivial, even in the Postnikov range of Theorem~\ref{thm:postnikov-comparisons} for simply connected manifolds.

\addtocontents{toc}{\SkipTocEntry}
\subsection*{Scope and related work}

For a $c$-connected closed $d$-manifold, we must have $c \leq d-1$ by Poincaré duality.
Moreover, if the manifold is not a homotopy sphere, Poincaré duality implies $d\geq2c+2$.
Homotopy spheres are homeomorphic to $S^d$ by the solution of the Poincaré conjecture.
In arity $r\leq c$, Theorem~\ref{thm:A} is thus nontrivial only for $d\geq2r+2$.
Our proof uses smoothness via Schultz's equivariant splitting and product $h$-cobordism, tubular neighborhoods and general position; extending the proof to non-smooth manifolds would require new arguments at these steps.

For a broad survey of the homotopy invariance conjecture, see~\cite{KnudsenSurvey,Kallel}.
Longoni--Salvatore exhibited homotopy-equivalent lens spaces with non-equivalent $\Conf_2$~\cite{LS}.
Levitt proved $\Conf_2$ invariance for $2$-connected closed PL manifolds and invariance of the underlying based loop spaces in every arity~\cite{Levitt}; the latter equivalences need not preserve the loop-space structure~\cite{Basu}.
For simply connected closed smooth manifolds of dimension $d\geq3$, Schultz's equivariant equivalence of two-point configurations lies over $f^2$~\cite[proof of Theorem~2.1 and Corollary~2.2]{Schultz}.
Together with the Goodwillie--Weiss embedding tower for a finite set~\cite[Corollary~2.5]{GoodwillieWeiss}, this gives invariance through Postnikov degree $2(d-2)$ in every arity, including for subgroup quotients.
More generally, an equivalence of configuration diagrams up to arity $q\geq2$ gives degree $q(d-2)$ by the same argument.
Using the marked equivalence up to arity $q=\max(2,c)$ and the stable diagram in arity $q+1$, Theorem~\ref{thm:postnikov-comparisons} gains a further $d-2$ degrees.
Aouina--Klein established invariance after suspending a number of times that depends on arity, dimension and connectivity~\cite{AK}.
Given a two-point equivalence over $f^2$, Jourdan proved invariance of $\Conf_r(M\times\R)$ in every arity and of $\Sigma^{r-2}\Conf_r(M)$ for $r\geq2$, in particular after one suspension for three points~\cite[Theorems~A and~B]{Jourdan}.
Raptis proved invariance in every arity for proper cell-like maps between manifolds~\cite{Raptis}.
Raptis--Salvatore obtained further two-point results involving products and covering spaces~\cite{RaptisSalvatore}.

Knudsen and Malin proved equivariant invariance of the suspension spectra in every arity~\cite{Knudsen,Malin}.
It follows that the integral homology of $\Conf_r(M)/G$ is a homotopy invariant of $M$ for every $G\leq\frakS_r$.
For framed manifolds the homological Lie operad action is invariant~\cite{MalinTower}.
Earlier homological results include~\cite{BCT,BG}.
For closed orientable manifolds, the rational cohomology ring determines the rational Betti numbers of unordered configurations~\cite{FelixThomas,KnudsenBetti}.
The $E_\infty$-algebra of compactly supported cochains determines the compactly supported cohomology of generalized configurations~\cite{Petersen}.
The equivariant stable types and rational compactly supported cohomology of graphical configuration spaces have corresponding invariance results due to Malin~\cite{Malin} and Khoroshkin--Lyskov~\cite{KhoroshkinLyskov}.

A rational version of the invariance question appears in~\cite[\S39, Problem~8, p.~518]{FHT}.
Kriz and Totaro constructed rational models and cohomology descriptions for configuration spaces of smooth complex projective varieties~\cite{Kriz,Totaro}.
The author and Campos--Willwacher proved real homotopy invariance in all arities for simply connected closed manifolds~\cite{Idrissi,CamposWillwacher}.
Willwacher refined this to rational models for parallelized manifolds~\cite{Willwacher}; real models for manifolds with boundary were constructed by Campos--I.--Lambrechts--Willwacher~\cite{CILW}.
Over an arbitrary field, I.--Roca i Lucio obtained chain models for parallelizable manifolds of finite type and conjectured a homotopy refinement for simply connected manifolds in this class~\cite[Theorem~A and Conjecture~B]{IdrissiRoca}.
Cirici--Horel constructed tame models for configuration spaces of smooth Tate-type varieties from cohomological data, giving results that overlap with our Postnikov theorem~\cite{CiriciHorel}.
While the condition on the manifold is restrictive, their methods determine e.g. the full $p$-complete homotopy type of $\Conf_r(\mathbb{CP}^m)$ for $m\geq2$ and fixed $r\geq3$ at sufficiently large primes $p$, whereas our results give only equivalences of Postnikov truncations in this case.

\addtocontents{toc}{\SkipTocEntry}
\subsection*{Outline}

Section~\ref{sec:comparison} formulates the inductive step for configuration diagrams over $f$.
Sections~\ref{sec:graph-configurations}--\ref{sec:block-target} index the restrictions of an $r$-point configuration by proper block graphs, built from complete graphs on fewer than $r$ vertices by disjoint unions and successive gluings along single vertices, to construct the matching object $\Conf_r^{\blk}(M)$, the extension target $T_r(M)$ and the block map $u_{r,M}$.
Section~\ref{sec:configuration-coalgebras} records how restrictions to disjoint unions and single-vertex gluings give a coalgebra structure on configuration spaces and on their fiberwise suspension spectra.
In Section~\ref{sec:normalized-duality}, fiberwise duality between unions of diagonals and their complements gives the stable coalgebra equivalence $\alpha$, refining the proof of \cite{Malin}.
Section~\ref{sec:gluing} shows that extending an equivalence and its coherent stabilization homotopy to arity $r$ amounts to finding an equivariant lift in~\eqref{eq:extension-lifting}.
Section~\ref{sec:dimension} uses the Fadell--Neuwirth fibrations to prove the homotopy-dimension bound $D_r$ for $\Conf_r(M)$ and compute its degree-$D_r$ cohomology, from which Section~\ref{sec:obstruction} deduces the equivariant lifting criterion and primary obstruction group.

Section~\ref{sec:unit} proves for $r\geq3$ that $u_{r,M}$ is $\ell_r$-connected, where $\ell_r=k_r+d-2$ and $k_r=(r-1)(d-2)+1$.
To study the map induced by $u_{r,M}$ on homotopy fibers over $\Conf_r^{\blk}(M)$, Section~\ref{sec:diagonal-cofiber} expresses the fiber of $T_r(M)\to\Conf_r^{\blk}(M)$ using the Thom spectrum of the normal bundle of the small diagonal and the complex of non-$2$-connected graphs.
Over a disk, Section~\ref{sec:unstable-euclidean-fiber} models the fiber of $p_r^{\blk}$ by a cube of wedges of meridian spheres; both fibers over $\Conf_r^{\blk}(\R^d)$ are $(k_r-1)$-connected with $\pi_{k_r}\cong\Z^{(r-2)!}$.
Sections~\ref{sec:meridian-spheres}--\ref{sec:bottom-disk} show that $u_{r,\R^d}$ sends a basis of multilinear iterated Whitehead products of the meridians to a basis in degree $k_r$, proving $\ell_r$-connectivity over a disk.
Section~\ref{sec:block-connectivity} extends this bound to $M$.
Section~\ref{sec:disk-locality} proves Theorem~\ref{thm:original-disk-locality} on disk inclusion; for $2$-connected manifolds, the resulting $\frakS_r$-equivariant isomorphism on $\pi_{\ell_r}\hofib(u_{r,N})$ reduces the primary obstruction coefficients in Part~II~\cite{IdrissiII} to a disk calculation.

Section~\ref{sec:uniform-applications} equips Schultz's two-point equivalence with a stabilization homotopy to $\alpha$ and uses the connectivity bound to prove Theorem~\ref{thm:A}.
For $q\geq2$, Section~\ref{sec:postnikov} explains how configurations up to arity $q$ and compatible stable data up to arity $q+1$ determine a Postnikov truncation in every arity.
This proves Theorem~\ref{thm:postnikov-comparisons}.
For a chordal graph, reconstruction from its cliques gives invariance of the full configuration space when the clique sizes lie in the range of Theorem~\ref{thm:A}.

Section~\ref{sec:choices-families} studies how much choice remains in the induction.
For two fixed manifolds, the connectivity of the space of choices gives a dimension bound for extending a prescribed family of equivalences.
The section ends with a fiber-homotopy trivial sphere bundle whose three-point configuration bundle is nontrivial up to fiber homotopy even after Postnikov truncation.

Let $\OI$ be the category of finite totally ordered sets and order-preserving injections~\cite[\S7.1]{SamSnowden}.
Every FI equivalence restricts to an OI equivalence.
Part~II~\cite{IdrissiII} uses the ordered variants of our results to extend prescribed equivalences in OI when an FI extension can be obstructed.

\addtocontents{toc}{\SkipTocEntry}
\subsection*{Notation and conventions}

Manifolds are smooth and closed unless stated otherwise.
An embedded disk $D\subset M$ used in the configuration-space constructions means an open disk, diffeomorphic to $\R^d$.

As above, $\Spaces$ denotes the $\infty$-category of spaces, and $\Fun(\calC,\Spaces)$ denotes the $\infty$-category of functors from a small category $\calC$ to spaces.
Let $\Sp$ be the $\infty$-category of spectra and $\Sph$ be the sphere spectrum.
An equivariant equivalence means an equivalence in the category $\Fun(BG,\Spaces)$ of spaces with homotopy-coherent $G$-actions.
All functor categories, limits, colimits, fibers, and mapping spaces are derived.

We write $\FI$ for the category of finite sets and injections and $\OI$ for the category of finite ordered sets and order-preserving injections.
Let $\XI$ denote either $\FI$ or $\OI$.
A subscript $\leq c$ indicates the full subcategory of sets of cardinality at most $c$.

For $G\curvearrowright X$, the homotopy orbit space is $X_{hG}\coloneqq EG\times_GX$, where $EG$ is a contractible free $G$-space.
The permutation actions on $\Conf_r(M)$ are free, so $\Conf_r(M)_{hG}\simeq\Conf_r(M)/G$ for $G\leq\frakS_r$.

Unspecified homology and cohomology coefficients are $\Z$, and coefficient groups are constant unless a local system is specified.
For a chain complex $C$ and an integer $N$, let $s^NC$ denote its $N$-fold suspension, so that $(s^NC)_n=C_{n-N}$.
In particular, $s^N\Z$ has one copy of $\Z$ in degree $N$ and zero differential.
Tensor products of abelian groups are over $\Z$ unless specified, and we write tensor products with $\Q$ explicitly for rational representations.
Graded permutations use Koszul signs.
Group modules are left modules, and tensor products carry diagonal actions.

\addtocontents{toc}{\SkipTocEntry}
\subsection*{Acknowledgments}

This work grew out of an investigation into the possible consequences of \cite[Conjecture~B]{IdrissiRoca}, before taking a different direction.
I thank Victor Roca i Lucio for helpful discussions on the questions that originally motivated the project and for his comments.
I would also like to thank Adrien Brochier, Ricardo Campos, Danica Kosanovi\'{c}, and Thomas Willwacher for their comments.

\section{The extension problem}
\label{sec:comparison}

Fix a homotopy equivalence $f:M\simeq N$ of simply connected closed smooth $d$-manifolds, with $d\geq3$.
Suppose we have constructed equivalences of configurations of fewer than $r$ points over the product maps induced by $f$, together with coherent homotopies from their stabilizations to the prescribed stable equivalences.
To add one point, we must extend both the equivalences and these homotopies.

The restrictions to smaller configurations and the stabilization in arity $r$ determine the target of a single lifting problem.
We use graphs to describe the restrictions, and duality for complements of diagonals to construct the stable equivalence with the required compatibilities.
An extension then amounts to an equivariant lift along the block map.
Equivariant obstruction theory gives a criterion for the existence of a lift in terms of the homotopy dimension of the ordered configuration space and the connectivity of the block map.

The constructions and lemmas in Sections~\ref{sec:graph-configurations} and~\ref{sec:block-target} also apply to any connected smooth $d$-manifold without boundary, including $\R^d$.

For a finite set $S$, a map $\Conf_S(M) \to \Conf_S(N)$ over $f^S$ consists of a map $g$ of spaces and a chosen homotopy between two maps $\Conf_S(M)\to N^S$.
The first includes the configuration in the ambient product and applies $f^S$, and the second applies $g$ and then the inclusion.
Equivalently, a map over $f^S$ is a map over $M^S$ to the homotopy pullback of $\Conf_S(N)$ along $f^S$.
Since $f^S$ is an equivalence, pullback along it, written $(f^S)^*$, is an equivalence from spaces over $N^S$ to spaces over $M^S$, and likewise for parametrized spectra.
We use this pullback throughout to view objects over $N^S$ as objects over $M^S$.

\subsection{Graph configurations and matching limits}
\label{sec:graph-configurations}

For a finite set of points, forgetting points gives a diagram of configuration spaces indexed by its proper subsets.
We describe the homotopy limit of this diagram in two ways.
Graphs record how smaller configurations fit together along shared vertices, while subsets let us compute the homotopy fiber of the map to this limit using punctured manifolds.

All graphs considered here are finite, simple and undirected.
Let $\Gr_V$ be the poset of graphs on a finite vertex set $V$, with an arrow $\Gamma\to\Gamma'$ when $E(\Gamma')\subseteq E(\Gamma)$.
All subposets of $\Gr_V$ below are full subposets with this order.
Let $E_V$ and $K_V$ be the edgeless and complete graphs on $V$.
For posets indexed by finite vertex sets, a subscript $r$ means the vertex set $\finset{r}$; in particular, let $\Gr_r\coloneqq\Gr_{\finset{r}}$ and $K_r\coloneqq K_{\finset{r}}$.

Let $P_\Gamma(M)$ and the graphical configuration space $\Conf_\Gamma(M)$ be given by
\[
  P_\Gamma(M)\coloneqq\bigcup_{ij\in E(\Gamma)}\Delta_{ij}\subset M^V,
  \qquad \Conf_\Gamma(M)\coloneqq M^V\setminus P_\Gamma(M),
\]
where $\Delta_{ij}\coloneqq\{(x_v)_{v\in V} \mid x_i=x_j\}$.
Thus $\Conf_{K_V}(M)=\Conf_V(M)$ and $\Conf_{E_V}(M)=M^V$.
The inclusions $\Conf_\Gamma(M)\hookrightarrow\Conf_{\Gamma'}(M)$ define a diagram on $\Gr_V$.

\begin{lemma}[{\cite[Lemma~1.1 and proof of Theorem~1]{BirmanOnBraidGroups}}]
  \label{lem:submanifold-complement-connectivity}
  Let $B$ be a smooth manifold without boundary and let $A\subseteq B$ be a finite union of closed embedded submanifolds of codimension at least $a\geq2$.
  The inclusion $B\setminus A\hookrightarrow B$ is $(a-1)$-connected.
\end{lemma}

\begin{corollary}
  \label{cor:configuration-inclusion-connectivity}
  Let $M$ be a smooth $d$-manifold without boundary, with $d\geq3$, and let $\Gamma\to\Gamma'$ be a morphism in $\Gr_V$.
  The inclusion $\Conf_\Gamma(M)\hookrightarrow\Conf_{\Gamma'}(M)$ is $(d-1)$-connected.
\end{corollary}

This applies in particular to the inclusion $\Conf_\Gamma(M)\hookrightarrow M^V = \Conf_{E_V}(M)$ for any graph $\Gamma$ on $V$.
Since $d\geq3$, it follows that $\Conf_\Gamma(M)$ is simply connected when $M$ is.

Recall that a \emph{cut vertex} is a vertex whose deletion increases the number of connected components.
A \emph{bridge} is an edge whose deletion increases the number of connected components.

\begin{definition}
  \label{def:block-graphs}
  A graph is \emph{$2$-connected} if it has at least three vertices, is connected, and remains connected after deleting any single vertex and its incident edges.
  A \emph{block} is either a maximal $2$-connected subgraph, a bridge together with its endpoints, or an isolated vertex.
  A block is \emph{nontrivial} if it has at least two vertices.
  A \emph{block graph} is a graph in which every block is complete \cite[Theorems~1--2]{HararyBlockGraphs}.

  Let $\calB_V^+\subseteq\Gr_V$ consist of all block graphs, and let $\calB_V\coloneqq\calB_V^+\setminus\{K_V\}$.
  The initial object of $\calB_V^+$ is $K_V$; if $|V|\geq2$, both posets have terminal object $E_V$.
  For $|V|\geq3$, let $\Gr^{\mathrm{2c}}_V$ and $\Gr^{\ntc}_V$ be the subposets of $\Gr_V$ consisting of $2$-connected and non-$2$-connected graphs, respectively.
  Let $\Gr^{\ntc,+}_V\coloneqq\Gr^{\ntc}_V\cup\{K_V\}$.
  Thus $\calB_V\subseteq\Gr^{\ntc}_V$ and $\calB_V^+\subseteq\Gr^{\ntc,+}_V$.
\end{definition}

\begin{example}
  The objects of $\calB_4$ are the forests on $\finset{4}$ and the graphs consisting of a triangle with the remaining vertex either isolated or joined to one vertex of the triangle.
  For example, the triangle on $\{1,2,3\}$ with the extra edge $34$ gives the space
  \[
    \{(x_1,x_2,x_3,x_4)\in M^4 \mid
    x_1,x_2,x_3\text{ are pairwise distinct},\ x_3\ne x_4\}.
  \]
\end{example}

\begin{lemma}
  \label{lem:block-graphs-homotopy-initial}
  For $r\geq3$, the inclusion $\calB_r\to\Gr^{\ntc}_r$ is homotopy initial.
\end{lemma}

\begin{proof}
  Completing each block of a graph to a clique defines an idempotent operation $C$ on $\Gr^{\ntc}_r$ whose image is $\calB_r$ \cite[Lemma~5.2]{BBLSW}.
  Since every $2$-connected subgraph of $\Gamma$ remains $2$-connected in any supergraph $B\in\calB_r$ and therefore lies in a single complete block of $B$, we have $E(C(\Gamma))\subseteq E(B)$ whenever $E(\Gamma)\subseteq E(B)$.
  For each $\Gamma\in\Gr^{\ntc}_r$, the category of block graphs mapping to $\Gamma$ therefore has terminal object $C(\Gamma)$.
\end{proof}

\begin{remark}
  \label{rem:collision-cactus}
  In their compactification of $\Conf_\Gamma(M)$, Kuperberg--Thurston blow up the diagonals associated to edges and $2$-connected subgraphs of $\Gamma$~\cite[\S4.3]{KuperbergThurston}.
  When the vertices of a connected subgraph collide, they call its decomposition into blocks a \emph{cactus} and its blocks \emph{lobes}.
  The operation $C$ completes each lobe to a clique.
\end{remark}

For a graph $\Gamma$, let $\Sub(\Gamma)$ be the poset of nonempty subsets of $E(\Gamma)$, with an arrow $F\to F'$ when $F'\subseteq F$ (used in Section~\ref{sec:normalized-duality}).
We identify $F\in\Sub(\Gamma)$ with the graph $(V(\Gamma),F)$, so $\Sub(\Gamma)$ is a subposet of $\Gr_{V(\Gamma)}$.

\begin{definition}
  A \emph{clique} of $\Gamma$ is a set of vertices spanning a complete subgraph.
  Let $\calC(\Gamma)$ be the poset of nonempty cliques, including singletons, ordered by reverse inclusion.
  Let
  \begin{equation}
    \Conf^{\clq}_\Gamma(M)\coloneqq
    \holim_{S\in\calC(\Gamma)}\Conf_S(M).
    \label{eq:clique-model}
  \end{equation}
\end{definition}

Projections to singleton cliques give a map $\Conf^{\clq}_\Gamma(M) \to M^{V(\Gamma)}$.
If $\Gamma$ is complete and has at least one vertex, then $V(\Gamma)$ is initial in $\calC(\Gamma)$, so $\Conf^{\clq}_\Gamma(M)\simeq\Conf_{V(\Gamma)}(M)$.
If $V(\Gamma)=\varnothing$, the clique diagram is empty so $\Conf^{\clq}_\varnothing(M) = \Conf_\varnothing(M)=\{*\}$.

\begin{figure}[htbp]
  \setlength{\captionindent}{0pt}
  \begin{minipage}[t]{0.48\textwidth}
    \centering
    \begin{tikzpicture}[line width=0.6pt]
      \foreach \name/\x/\y in {c/0/0,ul/-1.65/0.9,ll/-1.65/-0.9,ur/1.65/0.9,lr/1.65/-0.9} {
        \begin{scope}[shift={(\x,\y)}]
          \coordinate (\name-a) at (-0.36,-0.22);
          \coordinate (\name-b) at (0.36,-0.22);
          \coordinate (\name-c) at (0,0.40);
          \coordinate (\name-d) at (0,-0.01);
        \end{scope}
      }
      \draw (ul-b)--(c-a)--(ll-c);
      \draw (ur-a)--(c-b);
      \draw (ur-b)--(lr-c);
      \foreach \name in {c,ul,ll,ur,lr} {
        \draw (\name-a)--(\name-b)--(\name-c)--cycle;
        \draw (\name-a)--(\name-d)--(\name-b);
        \draw (\name-c)--(\name-d);
        \foreach \v in {a,b,c,d}
        \fill (\name-\v) circle[radius=1.7pt];
      }
    \end{tikzpicture}
    \caption{Five copies of $K_4$ joined by bridges form a block graph.}
    \label{fig:block-graph}
  \end{minipage}\hfill
  \begin{minipage}[t]{0.48\textwidth}
    \centering
    \begin{tikzpicture}[line width=0.6pt]
      \coordinate (a) at (-1.2,0);
      \coordinate (b) at (0,0.85);
      \coordinate (c) at (1.2,0);
      \coordinate (d) at (0,-0.85);
      \draw (a)--(b)--(c)--(d)--cycle;
      \draw (b)--(d);
      \foreach \v in {a,b,c,d}
      \fill (\v) circle[radius=1.7pt];
    \end{tikzpicture}
    \caption{Deleting one edge from $K_4$ gives a chordal graph whose only block is incomplete.}
    \label{fig:non-block-graph}
  \end{minipage}
\end{figure}

A graph is \emph{chordal} if every simple cycle of length at least four has an edge joining two nonconsecutive vertices of the cycle.
Every cycle in a block graph belongs to one of its complete blocks, so block graphs are chordal.
A vertex is \emph{simplicial} if its neighbors form a clique.
Cohen--Falk use clique gluings to describe configurations of chordal graphs in the complex plane~\cite[\S4]{CohenFalk}.
For configurations in a manifold, Khoroshkin--Lyskov show that forgetting a simplicial vertex gives a fibration~\cite[Proposition~4.6]{KhoroshkinLyskov}.
Using similar ideas, we prove that:

\begin{lemma}
  \label{lem:clique-reconstruction}
  For a finite chordal graph $\Gamma$, coordinate restriction induces an equivalence over $M^{V(\Gamma)}$
  \begin{equation}\label{eq:clique-limit}
    \Conf_\Gamma(M)\xrightarrow{\simeq}
    \Conf^{\clq}_\Gamma(M).
  \end{equation}
  These maps are natural under injections of vertex sets that carry edges to edges.
\end{lemma}

\begin{proof}
  We induct on the number of vertices.
  For the empty graph both spaces are points.
  Choose a simplicial vertex $v$ with neighbor set $S$ and let $K=S\cup\{v\}$.
  Restriction gives the pullback
  \[
    \Conf_\Gamma(M)=\Conf_{\Gamma-v}(M)\times_{\Conf_S(M)}\Conf_K(M).
  \]
  This is a homotopy pullback because $\Conf_K(M)\to\Conf_S(M)$ is a Fadell--Neuwirth fibration~\cite[\S II]{FadellNeuwirth} (with base a point if $S=\varnothing$).

  Every chain of nonempty cliques in $\Gamma$ lies in $\Gamma-v$ or in $K$, according as its largest clique omits or contains $v$.
  The chains common to both are exactly the chains in $S$.
  Hence the homotopy limit over $\calC(\Gamma)$ is the homotopy pullback of the corresponding limits for $\Gamma-v$ and $K$ over that for $S$.
  For the complete graphs on $K$ and $S$ these limits are $\Conf_K(M)$ and $\Conf_S(M)$, with the empty clique diagram giving a point when $S=\varnothing$.
  Induction now gives \eqref{eq:clique-limit}.
  For an edge-preserving injection $i:V(\Gamma)\hookrightarrow V(\Gamma')$, each clique $C$ maps to a clique $i(C)$, and both composites in the naturality square restrict $x\in\Conf_{\Gamma'}(M)$ to $(x\circ i|_C)_{C\in\calC(\Gamma)}$.
\end{proof}

\begin{definition}
  \label{def:matching-object}
  For a finite set $V$ with $|V|\geq2$, let the \emph{matching object} be
  \[
    \Conf_V^{\blk}(M)\coloneqq
    \holim_{\Gamma\in\calB_V}\Conf_\Gamma(M).
  \]
  The inclusions of graphical configuration spaces define the \emph{matching map}
  \begin{equation}\label{eq:block-matching-map}
    p_V^{\blk}:\Conf_V(M)\longrightarrow\Conf_V^{\blk}(M),\qquad x\longmapsto\bar{x}.
  \end{equation}
  We write $p_{V,M}^{\blk}$ when we need to specify the manifold.
  Projection to the edgeless graph defines the coordinate map $\Conf_V^{\blk}(M)\to M^V$.
\end{definition}

\begin{definition}[{\cite[\S\S7.2--7.3]{KW}}]
  \label{def:subset-matching-object}
  For a finite set $V$ with $|V|\geq2$, let the \emph{subset matching object} be
  \[
    \Conf_V^{\sub}(M)\coloneqq\holim_{S\subsetneq V}\Conf_S(M),
  \]
  where the proper subsets are ordered by reverse inclusion.
  Coordinate restriction induces the \emph{subset matching map} $p_V^{\sub}:\Conf_V(M)\to\Conf_V^{\sub}(M)$.
  Projections to the singleton terms give the coordinate map $\Conf_V^{\sub}(M)\to M^V$.
\end{definition}

\begin{lemma}
  \label{lem:matching-fibre}
  For every finite set $V$ with $|V|\geq2$, there is an equivalence
  \begin{equation}
    \Conf_V^{\blk}(M)\simeq \Conf_V^{\sub}(M),
    \label{eq:block-matching-limit}
  \end{equation}
  natural in bijections of $V$ and smooth embeddings of manifolds.
  The equivalence commutes with the matching maps up to homotopy, and with the coordinate maps to $M^V$.
\end{lemma}

\begin{proof}
  Let $\calP_V$ be the poset of proper subsets of $V$, ordered by reverse inclusion.
  Let $\calJ_V$ contain $\calB_V$ and $\calP_V$ as full subcategories, with an additional arrow $\Gamma\to S$ if and only if $S$ is a clique of $\Gamma$ or $S=\varnothing$.
  Let $i$ and $j$ be the respective inclusions, and let $F(S)=\Conf_S(M)$.
  The right Kan extension $\Ran_j F$ at $\Gamma$ is the limit over these cliques, including the empty set with value $*$.
  Lemma~\ref{lem:clique-reconstruction} therefore gives an equivalence from the graph diagram to $i^*\Ran_j F$.

  For a graph $\Gamma$, $(i\downarrow\Gamma)$ has terminal object $\id_\Gamma$.
  For a proper subset $S$, $(i\downarrow S)$ has terminal object the clique on $S$ with all other vertices isolated.
  Thus $i$ is homotopy initial, so
  \[
    \Conf_V^{\blk}(M)\simeq\holim_{\calJ_V}\Ran_j F
    \simeq\holim_{\calP_V}F=\Conf_V^{\sub}(M).
  \]
  The equivalence preserves the cone from the full configuration and its singleton projections since both are given by coordinate restrictions.
\end{proof}

Fix $r\geq2$ and $x=(x_1,\ldots,x_r)\in\Conf_r(M)$, and take all homotopy fibers at the images of $x$.
\begin{definition}
  Let the \emph{matching fiber} at $x$ be
  \begin{equation}
    \calK_r(M)\coloneqq\hofib_{\bar{x}}(p_r^{\blk}\colon\Conf_r(M)\to\Conf_r^{\blk}(M)).
    \label{eq:block-fiber}
  \end{equation}
\end{definition}

For a based cube $A_\bullet$ indexed by the subsets of a finite set $V$ in reverse inclusion order, its \emph{total homotopy fiber} is
\[
  \tfib A_\bullet=\tfib_{S}A_S
  \coloneqq\hofib\Bigl(A_V\longrightarrow\holim_{S\subsetneq V}A_S\Bigr)
\]
at the basepoint of the homotopy limit~\cite[\S1, description~1.1a]{Goodwillie}.
The \emph{configuration cube} is the $r$-cube $S\mapsto\Conf_S(M)$, $S\subseteq\finset r$, with coordinate restrictions as arrows, based at the restrictions of $x$.
By Lemma~\ref{lem:matching-fibre}, $\calK_r(M)$ is equivalent to $\tfib_S\Conf_S(M)$, the \emph{FI-cohomology} of the configuration cube in Guès's terminology~\cite{Gues}.

Let $\Punct_\bullet(M,x)$ be the \emph{puncture cube} with vertices
\[
  \Punct_T(M,x)\coloneqq M\setminus\{x_i\mid i\in T\},\qquad T\subseteq\finset{r-1},
\]
based at $x_r$ and with maps $\Punct_T(M,x)\hookrightarrow\Punct_S(M,x)$ for $S\subseteq T$ given by filling punctures.

\begin{lemma}
  \label{lem:puncture-reduction}
  There is a homotopy equivalence $\calK_r(M)\simeq\tfib\Punct_\bullet(M,x)$.
  Under this equivalence, the projection $\calK_r(M)\to\Conf_r(M)$ is homotopic to the projection $\tfib \Punct_\bullet(M,x) \to \Punct_{\finset{r-1}}(M,x)$ followed by the fiber inclusion
  \[
    \Punct_{\finset{r-1}}(M,x) = M\setminus\{x_1,\ldots,x_{r-1}\}\longrightarrow\Conf_r(M),
    \qquad y\longmapsto(x_1,\ldots,x_{r-1},y).
  \]
  The equivalence is natural with respect to open embeddings $e\colon D\hookrightarrow M$ of connected smooth $d$-manifolds without boundary, when $x\in\Conf_r(D)$ and $e(x)$ is the basepoint for $M$.
\end{lemma}

\begin{proof}
  By Lemma~\ref{lem:matching-fibre}, $\calK_r(M)$ is equivalent to the total fiber of the configuration cube.
  Following the puncture reduction of \cite[Lemma~5.2]{GoodwillieWeiss} (see also \cite[proof of Lemma~7.1 and Definition~8.8]{KW}), we take fibers first along the maps forgetting $x_r$.
  This applies in every dimension $d\geq3$ (not only $d\geq4$) since these maps are fibrations and homotopy fibers commute with homotopy limits.
  Over $(x_i)_{i\in T}$ the actual fiber is $\Punct_T(M,x)$ based at $x_r$.
  Restriction to $S\subseteq T$ induces the inclusion that fills the punctures indexed by $T\setminus S$.
  The inclusion of the full-set fiber into the total space gives the projection from the lemma.
  All coordinate restrictions and fiber inclusions commute with $e$.
\end{proof}
\subsection{The extension target}
\label{sec:block-target}

The matching object records how a configuration restricts to proper block graphs.
An extension must agree with the equivalences already chosen on these restrictions and must realize the prescribed stable equivalence in the new arity.
We combine the two requirements in a homotopy pullback, the extension target, to which the configuration space maps by restriction and stabilization.

We use augmented spectra, so that stable maps corresponds under adjunction to unbased maps.
For a space $B$, we work throughout in the $\infty$-category $\Sp_B\coloneqq\Fun(B,\Sp)$ of parametrized spectra over $B$, viewing $B$ as its fundamental $\infty$-groupoid.
Tensor products $\otimes_B$ in $\Sp_B$ are fiberwise smash products, and the unit $\Sph_B$ is the constant family with value the sphere spectrum.
The equivalence with May--Sigurdsson's model preserves the symmetric monoidal structure, pullbacks, pushforwards, and their adjunctions \cite[Theorems~1.1, B.2 and B.4]{ABG}.
We use the parametrized suspension and infinite-loop adjunction of \cite[Chapters~11--13 and Proposition~12.6.2]{MS}.

\begin{definition}
  \label{def:augmented-stabilization}
  Let $\Sp_B^{\aug}\coloneqq(\Sp_B)_{/\Sph_B}$ be the category of augmented spectra over $B$.
  Under the straightening equivalence $\Spaces_{/B}\simeq\Fun(B,\Spaces)$, a map $X\to B$ corresponds to its family of homotopy fibers $b\mapsto X_b$, and the fiberwise suspension-plus spectrum $\Sigma^\infty_{B,+}X$ has fiber $\Sigma^\infty_+X_b$ at $b$.
  The maps $X_b\to *$ give the augmentation.
  This construction is the left adjoint in
  \[
    \Sigma^\infty_{B,+}:\Spaces_{/B}\rightleftarrows
    \Sp_B^{\aug}:\Omega^\infty_{B,1}.
  \]
  Let $\Omega^\infty_B$ denote the ordinary fiberwise infinite-loop functor and take the section $B\to\Omega^\infty_B\Sph_B$ given in each fiber by $1\in\Omega^\infty\Sph$.
  Pulling back along this section gives the right adjoint
  \[
    \Omega^\infty_{B,1}E\coloneqq
    B\times^h_{\Omega^\infty_B\Sph_B}\Omega^\infty_BE.
  \]
  Let $\calQ_B\coloneqq\Omega^\infty_{B,1}\Sigma^\infty_{B,+}$ be the associated monad.
\end{definition}

Choosing $x_b\in X_b$ splits the augmentation as $\Sigma^\infty_+X_b\simeq\Sph\oplus\Sigma^\infty(X_b,x_b)$.
Under this splitting, the augmentation projects onto the first summand, so the fiber $(\calQ_BX)_b$ over $1\in\Omega^\infty\Sph$, based at the image of $x_b$ under the unit, is equivalent to $Q(X_b,x_b)\coloneqq\Omega^\infty\Sigma^\infty(X_b,x_b)$.

\begin{definition}
  \label{def:stable-matching-object}
  For $r\geq2$, let the \emph{stable matching object} and the \emph{stable fiber} be
  \begin{align}
    \Conf_r^{\blk,\st}(M)&\coloneqq\holim_{\Gamma\in\calB_r}
    \Sigma^\infty_{M^r,+}\Conf_\Gamma(M)
    \in\Sp_{M^r},
    \label{eq:block-limits}\\
    \calK_r^{\st}(M)&\coloneqq\fib\bigl(\Sigma^\infty_{M^r,+}\Conf_r(M)
    \longrightarrow\Conf_r^{\blk,\st}(M)\bigr)
    \in\Sp_{M^r}.
    \label{eq:block-stable-fiber}
  \end{align}
  The limit has an augmentation given by its projection to the edgeless term $\Sigma^\infty_{M^r,+}M^r=\Sph_{M^r}$, and the map whose fiber is $\calK_r^{\st}(M)$ preserves augmentations.
\end{definition}

Suspending the stable fiber gives the cofiber that we will use later:
\begin{equation}
  \Sigma\calK_r^{\st}(M)\simeq
  \cofib\bigl(\Sigma^\infty_{M^r,+}\Conf_r(M)
  \longrightarrow\Conf_r^{\blk,\st}(M)\bigr).
  \label{eq:block-cofiber}
\end{equation}

\begin{remark}
  \label{rem:euclidean-stable-fiber}
  Since $(\R^d)^r$ is contractible, evaluation at $x$ gives an equivalence $\Sp_{(\R^d)^r}\simeq\Sp$.
  The natural homotopy equivalences $\hofib_x(\Conf_\Gamma(\R^d)\to(\R^d)^r)\simeq\Conf_\Gamma(\R^d)$ give
  \[
    (\calK_r^{\st}(\R^d))_x\simeq
    \fib\Bigl(\Sigma^\infty_+\Conf_r(\R^d)\longrightarrow
    \holim_{\Gamma\in\calB_r}\Sigma^\infty_+\Conf_\Gamma(\R^d)\Bigr).
  \]
  By abuse of notation, let $\calK_r^{\st}(\R^d)$ also denote this (non-parametrized) spectrum.
\end{remark}

\begin{remark}\label{rem:stable-subset-matching}
  The stable analogue of Lemma~\ref{lem:matching-fibre} fails already for $r=3$ and $M=\R^d$: the limit $\holim_{\Gamma\in\calB_3}\Sigma^\infty_+\Conf_\Gamma(\R^d)$ is not equivalent to $\holim_{S\subsetneq\finset{3}}\Sigma^\infty_+\Conf_S(\R^d)$.
  Let $\Gamma\in\calB_3$ be the path with edges $12$ and $23$.
  Sending $(x_1,x_2,x_3)\in\Conf_\Gamma(\R^d)$ to the unit vectors from $x_2$ to $x_1$ and $x_3$ gives a homotopy equivalence $\Conf_\Gamma(\R^d)\simeq S^{d-1}\times S^{d-1}$ under which deleting an edge forgets the corresponding factor.
  Thus $\Sigma^\infty_+\Conf_\Gamma(\R^d)$ has a summand $\Sph^{2d-2}$ that maps to zero under either edge deletion.
  Since $K_3\notin\calB_3$, no other graph in $\calB_3$ maps to $\Gamma$, so each of the three two-edge paths contributes a summand $\Sph^{2d-2}$ to the limit over $\calB_3$.
  By contrast, the limit over $S\subsetneq\finset{3}$ is $\Sph\vee\bigvee_{1\leq i<j\leq3}\Sph^{d-1}$ (with $d-1<2d-2$), since only the pairs have noncontractible configuration spaces.
\end{remark}

\begin{definition}
  \label{def:extension-target}
  For $r\geq2$, since the right adjoint $\Omega^\infty_{M^r,1}$ preserves homotopy limits, the units of stabilization for the diagram on $\calB_r$ give a map $\Conf_r^{\blk}(M)\to\Omega^\infty_{M^r,1}\Conf_r^{\blk,\st}(M)$.
  There is also a map $\calQ_{M^r}\Conf_r(M)\to\Omega^\infty_{M^r,1}\Conf_r^{\blk,\st}(M)$ induced by restriction to every proper block graph $\Gamma\in\calB_r$.
  Let their homotopy pullback be
  \begin{equation}\label{eq:block-target}
    T_r(M)\coloneqq\calQ_{M^r}\Conf_r(M)
    \times^h_{\Omega^\infty_{M^r,1}\Conf_r^{\blk,\st}(M)}
    \Conf_r^{\blk}(M).
  \end{equation}
  By naturality of stabilization, the unit and $p_r^{\blk}$ give a map into this pullback, called the \emph{block map}
  \begin{equation}\label{eq:block-unit}
    u_{r,M}:\Conf_r(M)\longrightarrow T_r(M).
  \end{equation}
\end{definition}

Replacing $\finset{r}$ by any finite set $V$ with $|V|\geq2$ defines $\Conf_V^{\blk,\st}(M)$, $\calK_V^{\st}(M)$, $T_V(M)$ and $u_{V,M}$.
\subsection{Configuration coalgebras}
\label{sec:configuration-coalgebras}

The hyperforest operad records how to build a block graph from complete graphs by disjoint unions and successive gluings along single vertices.
For a disjoint union of graphs $G\sqcup H$, restriction to $G$ and $H$ gives a homeomorphism $\Conf_{G\sqcup H}(M)\cong\Conf_G(M)\times\Conf_H(M)$.
If $G$ and $H$ meet in a single vertex $v$, a pair of configurations glues precisely when both assign the same point of $M$ to $v$, so restriction gives $\Conf_{G\cup H}(M)\cong\Conf_G(M)\times_M\Conf_H(M)$.

Let $\Gamma$ be a block graph on $S$ whose nontrivial blocks have vertex sets $A_1,\ldots,A_m$.
The inclusion $\Conf_S(M)\hookrightarrow\Conf_\Gamma(M)$ followed by restriction to the blocks gives the coalgebra structure map $x\mapsto(x|_{A_j})_j$ with values in $\prod_j\Conf_{A_j}(M)$.
A map of configuration diagrams must respect these restrictions and their composites.
We use the matching object to describe the space of extensions of a coalgebra map by one arity, both for configuration spaces and for their fiberwise suspension spectra.

\begin{figure}[htbp]
  \centering
  \begin{tikzpicture}[
      line width=0.6pt,font=\footnotesize,
      vertex/.style={draw,circle,minimum size=5mm,inner sep=0pt},
      input/.style={draw,rectangle,minimum size=5mm,inner sep=0pt}
    ]
    \foreach \s/\x in {1/0,2/1.1,3/2.2,4/3.3,5/4.4,6/5.5}
    \node[vertex] (s\s) at (\x,0) {$\s$};
    \node[input] (d1) at (1.1,-1.1) {$D_1$};
    \node[input] (d2) at (2.8,-1.1) {$D_2$};
    \node[input] (d3) at (4.8,-1.1) {$D_3$};
    \foreach \s in {1,3} \draw (d1)--(s\s);
    \foreach \s in {3,4} \draw (d2)--(s\s);
    \foreach \s in {5,6} \draw (d3)--(s\s);
  \end{tikzpicture}
  \caption{The incidence graph of the inclusions $D_1=\{1,3\}$, $D_2=\{3,4\}$ and $D_3=\{5,6\}$ into $S=\finset{6}$.}
  \label{fig:incidence-graph}
\end{figure}
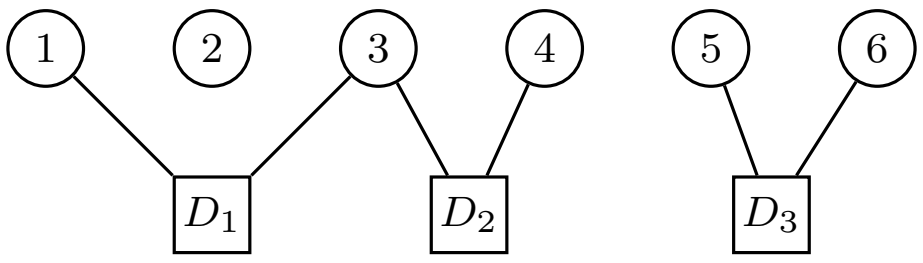

Recall that $\XI$ denotes either $\FI$ or $\OI$.
For a family of set maps $(\varphi_j:D_j\to S)_{1\leq j\leq m}$, its \emph{incidence graph} is the bipartite graph on $S\sqcup \finset{m}$ with an edge between $s$ and $j$ if and only if $s\in\varphi_j(D_j)$.
See Figure~\ref{fig:incidence-graph} for an example.

\begin{definition}
  \label{def:block-operad}
  The \emph{hyperforest operad} $\HF^{\XI}$ is a colored operad in sets whose colors are the objects of $\XI$ with at least two elements.
  An operation $\varphi = (\varphi_j)_{1 \leq j \leq m} \in \HF^\XI(D_1, \dots, D_m; S)$ is a family of injections $\varphi_j \in \Hom_{\XI}(D_j, S)$ whose incidence graph is a forest.
  The images $\varphi_j(D_j)$ are the hyperedges of a \emph{hyperforest} on $S$.
  Operadic composition is composition of injections.
  Let $\HF^{\XI}_{\leq q}$ be the full suboperad on colors with at most $q$ elements.
\end{definition}

\begin{remark}
  The operations on disjoint subsets give an $\HF^{\XI}$-algebra $A$ in vector spaces the structure of a twisted commutative algebra for $\XI=\FI$, or a commutative shuffle algebra for $\XI=\OI$, restricted to arities at least two \cite[\S\S2.9--2.14]{Petersen}.
  For $\XI=\FI$, gluing at a common vertex gives a twisted commutative multiplication on the derivative $S\mapsto A(S\sqcup\{*\})$ for $S\ne\varnothing$, by identifying the two distinguished vertices.
  Disjoint multiplication makes this derivative an $A$-module, and the new multiplication is $A$-bilinear.
  Gluing successively at different vertices gives the same operation in either order.
  For $\OI$, the analogous products also depend on the position of the common vertex in each ordered input.
\end{remark}

Associate to $\varphi \in \HF^\XI(D_1, \dots, D_m; S)$ the graph
\[
  \Gamma_\varphi \coloneqq \bigcup_{j=1}^mK_{\varphi_j(D_j)} \subseteq K_S.
\]

\begin{definition}
  \label{def:operation-category}
  For a color $S \in \XI$, let $\calW_S$ be the poset of unordered collections $\varphi=\{A_1,\ldots,A_m\}$ of subsets of $S$ of size at least two (each with the induced total order when $\XI=\OI$) such that $(A_j \hookrightarrow S)_{1\leq j\leq m}$ is an operation of $\HF^\XI$.
  We let $\varphi\leq\varphi'$ if and only if every subset in $\varphi'$ is contained in a subset in $\varphi$.
\end{definition}

\begin{lemma}
  \label{lem:operations-block-graphs}
  The map $\varphi\mapsto\Gamma_\varphi$ is a poset isomorphism $\calW_S\cong\calB_S^+$.
\end{lemma}

\begin{proof}
  Since the incidence graph of $\varphi$ is a forest, the cliques $K_{\varphi_j(D_j)}$ attach along at most one vertex at a time, so they are the nontrivial blocks of $\Gamma_\varphi$.
  Conversely, let $A_1,\ldots,A_m$ be the vertex sets of the nontrivial blocks of a block graph on $S$.
  Any cycle in the incidence graph of the inclusions $A_j\hookrightarrow S$ would alternate between blocks and cut vertices, contradicting the block decomposition theorem~\cite[Proposition~5.1]{BBLSW}.
  These inclusions therefore define an operation in $\HF^\XI$.
  A block subgraph determines a unique refinement of the resulting collection of subsets, since each nontrivial block of the subgraph lies in a unique block of the original graph.
\end{proof}

For any $\varphi=(\varphi_j\colon D_j\hookrightarrow S)_{1\leq j\leq m}$ in $\HF^\XI$, each $\varphi_j$ is an isomorphism in $\XI$ onto its image $A_j\coloneqq\varphi_j(D_j)$.
The images $A_j$ are pairwise distinct because $|D_j|\geq2$ and two inputs meeting in two vertices would form a $4$-cycle in the incidence graph.
Thus $\{A_1,\ldots,A_m\}\in\calW_S$ depends only on the orbit of $\varphi$ under input isomorphisms and symmetric-group permutations, with a free action by input permutations.

The poset $\calB_S^+$ is the opposite of the hyperforest poset of \cite[Definitions~1.1--1.2]{McCammondHypertrees}.
The connected graphs in $\calB_S^+$ form the hypertree poset of \cite[\S2]{McCammondMeier}, where refinements are obtained independently within each hyperedge.

\begin{remark}
  \label{rem:cactus-intersection}
  Every hypertree $\varphi\in\calW_S$ can be represented by a spineless cactus of Kaufmann, a rooted planar configuration of parametrized circles~\cite[Definitions~2.3.1 and~2.4.1]{KaufmannCacti}.
  The circles are indexed by $S$, and the hyperedges are the sets $A_p$ of circles through the intersection points $p$.
  Thus the intersection graph of the circles is the block graph $\Gamma_\varphi=\bigcup_p K_{A_p}$ of Lemma~\ref{lem:operations-block-graphs}.
  For a connected graph $\Gamma$ on $S$, this is $C(\Gamma)$ if and only if the $A_p$ are the vertex sets of its nontrivial blocks (the lobes in Remark~\ref{rem:collision-cactus}).
  Contracting an arc between distinct intersection points $p$ and $q$ merges $A_p$ and $A_q$ into the single hyperedge $A_p\cup A_q$~\cite[\S\S2.3.10--2.3.11]{KaufmannCacti}.
  The arrow in $\calW_S$ goes from the merged collection to the original one, since $A_p$ and $A_q$ are both contained in $A_p\cup A_q$.
\end{remark}

For an operation $\varphi = (\varphi_j) \in \HF^\XI(D_1, \dots, D_m; S)$, let
\[
  \res_\varphi:M^S\to\prod_{j=1}^mM^{D_j}, \qquad x\mapsto(x\circ\varphi_j)_j.
\]
The next lemma expresses the graphical configuration space as the strict pullback of the product of the block configuration spaces along $\res_\varphi$ and shows that this is a homotopy pullback.

\begin{lemma}
  \label{lem:one-vertex-gluing}
  For every operation $\varphi \in \HF^\XI(D_1, \dots, D_m; S)$, the square
  \[
    \begin{tikzcd}
      \Conf_{\Gamma_\varphi}(M)\ar[r,"\res_\varphi"]\ar[d,hook]&
      \prod_j\Conf_{D_j}(M)\ar[d,hook]\\
      M^S\ar[r,"\res_\varphi"']&\prod_jM^{D_j}
    \end{tikzcd}
  \]
  is cartesian and homotopy cartesian and natural in $\varphi$.
\end{lemma}

\begin{proof}
  Since $\Gamma_{\varphi}$ is the union of the cliques on the $\varphi_j(D_j) \subseteq S$, a map $x\colon S\to M$ belongs to $\Conf_{\Gamma_\varphi}(M)$ if and only if each restriction $x\circ\varphi_j$ is injective.
  Thus the square is a pullback.
  For any graph $H$, evaluation at a vertex is a bundle on both $\Conf_H(M)$ and the pair $(M^{V(H)},P_H(M))$.
  Indeed, the local ambient diffeomorphisms moving that vertex as in \cite[\S II]{FadellNeuwirth} preserve every coordinate equality.

  For two pieces $H_i$ meeting only at $v$, let $X_i=\Conf_{H_i}(M)$ and $B_i=M^{V(H_i)}$.
  Agreement at $v$ gives $X_1\times_M X_2$ for the configuration space and $B_1\times_M B_2$ for the ambient product.
  Both compute homotopy pullbacks along the diagonal of $M$, by the evaluation bundles.
  Pasting gives
  \[
    (B_1\times_M B_2)\times^h_{B_1\times B_2}(X_1\times X_2)
    \simeq M\times^h_{M\times M}(X_1\times X_2)
    \simeq X_1\times_M X_2.
  \]
  Since the incidence graph of $\varphi$ is a forest, we can order the blocks so that each meets the union of its predecessors in at most one vertex.
  We can therefore iterate this square, taking a product whenever the next block is disjoint from the preceding ones.
  Unused vertices contribute free factors of $M$, including for the empty operation.
  Under operadic composition, each new block restricts coordinates of its unique containing block, and these restrictions compose strictly.
\end{proof}

\begin{remark}
  When $\Gamma_\varphi$ is connected, the gluing of its block vertex sets in Lemma~\ref{lem:one-vertex-gluing} is an instance of the cactus product of Dotsenko--Griffin~\cite[Remark~3.6, equation~(3.2.1)]{DotsenkoGriffin}.
  After choosing a root block, we recover $S$ from the disjoint union of the block vertex sets by identifying each child's attachment vertex with its copy in the parent.
  Applied to circles, the same construction gives the underlying space of a normalized spineless cactus of Remark~\ref{rem:cactus-intersection} after forgetting its planar structure~\cite[equation~(3.5.1)]{DotsenkoGriffin}.
\end{remark}

\subsubsection{Coalgebras and block diagrams}

Let $\Spaces_\bullet$ be the arrow $\infty$-category of $\Spaces$, whose objects are maps $X\to B$ of spaces (viewed as spaces over a base), with its cartesian monoidal structure.
Let $\Sp^{\aug}_\bullet$ be the $\infty$-category of pairs $(B, E)$ where $B \in \Spaces$ and $E \to \Sph_B$ is an augmented parametrized spectrum; a morphism $(B,E)\to(B',E')$ is a map $h:B\to B'$ together with an augmented map $E\to h^*E'$.
For spectra $E$ over $Y_1$ and $F$ over $Y_2$, let $E\boxtimes F\coloneqq\pr_1^*E\otimes_{Y_1\times Y_2}\pr_2^*F$ be their external smash product.
External smash products make this category symmetric monoidal with unit $(*,\Sph)$, and fiberwise augmented stabilization $\Sigma^\infty_{\bullet,+}:\Spaces_\bullet\to\Sp^{\aug}_\bullet$ is symmetric monoidal \cite[Theorems~1.1 and~B.4]{ABG}.
For a symmetric monoidal $\infty$-category $\calC$, let $\CoAlg_{\HF^{\XI}}(\calC)\coloneqq\mathrm{Alg}_{\HF^{\XI}}(\calC^{\op})^{\op}$, using the $\infty$-category of operadic algebras of \cite[\S2.1.3]{HA}.
A coalgebra consists of objects $Y_S$, maps $Y_S\to\bigotimes_jY_{D_j}$ for the operations, and coherent compatibilities with composition and permutations.
In the cartesian monoidal $\infty$-category $\Spaces_\bullet$, the coherent diagram of unary restrictions determines an $\HF^{\XI}$-coalgebra up to equivalence.

\begin{corollary}[{\cite[Proposition~2.4.3.9]{HA}}]
  \label{lem:cartesian-coalgebras}
  Let $\XI_{\geq2}$ be the full subcategory of $\XI$ on sets with at least two elements.
  Restriction to unary operations gives an equivalence
  \[
    \CoAlg_{\HF^{\XI}}(\Spaces_\bullet)
    \simeq\Fun(\XI_{\geq2}^{\op},\Spaces_\bullet).
  \]
  The same holds after restricting to colors of size at most $q$, for every $q\geq2$.
  These equivalences commute with the projections to the diagrams of bases, and hence restrict to coalgebras over a fixed base coalgebra, such as the coalgebra $S\mapsto M^S$ defined below.
\end{corollary}

\begin{proof}
  The empty operation at every color is unique, also after truncation, and the unary category consists of the injections in $\XI$ between the admitted colors (sets of size at least two, and at most $q$ after truncation).
  Lurie's proposition therefore applies to $\Spaces_\bullet^{\op}$ with its coproduct monoidal structure.
  Taking opposites gives the asserted equivalence, which commutes with projection to bases by construction.
\end{proof}

For a coalgebra $Y$ in $\Spaces_\bullet$, the operation with inputs $\{1,2\}$ and $\{2,3\}$ gives the map $Y_{\{1,2,3\}}\to Y_{\{1,2\}}\times Y_{\{2,3\}}$ whose components are the two restrictions.
This operation is completely determined by the restriction to arity one, as we are working in the Cartesian category of spaces.
In spectra, this binary operation would not be determined by the unary restrictions.

The spaces $M^S$, with the maps $\res_\varphi$ defined above, form an $\HF^\XI$-coalgebra in spaces.
We consider coalgebras in $\Spaces_\bullet$ and $\Sp^{\aug}_\bullet$ over this base coalgebra, viewing objects over $N^S$ as objects over $M^S$ by pullback along $f^S$ as in Section~\ref{sec:comparison}.
All coalgebra mapping spaces below, such as $\Map_{\HF^{\XI}_{\leq q}}(Y,Z)$, are derived mapping spaces in the $\infty$-category of coalgebras over this fixed base coalgebra.

The configuration spaces $\Conf_S(M)\to M^S$ form an $\HF^{\XI}$-coalgebra $\Conf(M)$ in $\Spaces_\bullet$.
Its structure maps are the restrictions $\res_\varphi:\Conf_S(M)\to\prod_j\Conf_{D_j}(M)$.
Applying the symmetric monoidal functor $\Sigma^\infty_{\bullet,+}$ to the configuration coalgebra gives a coalgebra in $\Sp^{\aug}_\bullet$, and carries every unstable coalgebra map $g$ to a stable coalgebra map $\Sigma^\infty_+g$.

The following construction is a generalization of the construction of $\Conf_\Gamma(M)$ from the usual configuration spaces of $M$, when $\Gamma$ is a block graph.

\begin{definition}\label{def:glued-diagram}
  Let $Y$ be an $\HF^{\XI}$-coalgebra in $\Spaces_\bullet$ (resp. $\Sp^{\aug}_\bullet$), with base coalgebra $S\mapsto M^S$ and base structure maps $\res_\varphi$.
  For a color $S$, the \emph{glued diagram} of $Y$ is the functor $Y^{\gl}_S$ from $\calW_S$ to $\Spaces_{/M^S}$ (resp. $\Sp_{M^S}^{\aug}$), respectively, given on $\varphi=\{A_1,\ldots,A_m\}$ by
  \[
    Y^{\gl}_S(\varphi)\coloneqq\res_\varphi^*\Bigl(\bigotimes_jY_{A_j}\Bigr),
  \]
  where the tensor product is the product (resp. external smash product).
  For $\varphi\leq\varphi'$ and $A\in\varphi$, let $\{B_1,\ldots,B_k\}=\{B\in\varphi'\mid B\subseteq A\}\in\calW_A$.
  The coalgebra $Y$ assigns to the operation $(B_i\hookrightarrow A)_i\in\HF^\XI(B_1,\ldots,B_k;A)$ the map
  \[
    \Delta_A\colon Y_A\longrightarrow\bigotimes_{i=1}^kY_{B_i}.
  \]
  Pulling $\bigotimes_{A\in\varphi}\Delta_A$ back to $M^S$ gives the refinement map $Y^{\gl}_S(\varphi)\to Y^{\gl}_S(\varphi')$.
\end{definition}

By the poset isomorphism of Lemma~\ref{lem:operations-block-graphs}, we also write $Y^{\gl}_S(\Gamma_\varphi)\coloneqq Y^{\gl}_S(\varphi)$.
The construction is natural in $Y$, with $Y^{\gl}_S(K_S)=Y_S$ and $Y^{\gl}_S(E_S)=M^S$ (resp. $\Sph_{M^S}$).

\begin{lemma}
  \label{lem:glued-configurations}
  For every color $S$, the glued diagrams of $\Conf(M)$ and $\Sigma^\infty_{\bullet,+}\Conf(M)$ are respectively
  \[
    \Conf^\gl_S(M)\colon\Gamma\longmapsto\Conf_\Gamma(M),\qquad
    \Sigma^\infty_+\Conf^\gl_S(M)\colon\Gamma\longmapsto\Sigma^\infty_{M^S,+}\Conf_\Gamma(M).
  \]
\end{lemma}

\begin{proof}
  By Lemma~\ref{lem:one-vertex-gluing}, the defining pullback gives $\Conf_\Gamma(M)$, naturally in $\Gamma$.
  Stabilization commutes with base change and takes products of spaces to external smash products, giving the second statement.
\end{proof}

\subsubsection{Extending coalgebra maps}

Arone--Krushkal describe extensions of configuration diagrams with target $\Conf_\bullet(\R^d)$ by a homotopy pullback using $p_r^{\sub}$ in arity $r$ \cite[Definition~7.3 and Proposition~7.8]{AroneKrushkal}.
For general coalgebras we use the following matching objects.
For an $\HF^\XI$-coalgebra $Y$, consider
\begin{equation}
  \label{eq:matching-object}
  \lambda^Y_S:Y_S\to\matchM_S(Y)\coloneqq\holim_{\Gamma\in\calB_S}Y^{\gl}_S(\Gamma).
\end{equation}
A coalgebra map $\psi:Y\to Z$ defined in arities below $|S|$ induces a map $\matchM_S(\psi): \matchM_S(Y) \to \matchM_S(Z)$, since every nontrivial block in $\calB_S$ has fewer than $|S|$ vertices.

\begin{lemma}
  \label{lem:coalgebra-extension}
  Let $r\geq3$, let $G\coloneqq\Aut_{\XI}(\finset{r})$, and let $Y$ and $Z$ be $\HF^{\XI}_{\leq r}$-coalgebras in $\Spaces_\bullet$, or in $\Sp^{\aug}_\bullet$, over the base coalgebra $S\mapsto M^S$.
  Restriction gives a homotopy pullback square of mapping spaces
  \[
    \begin{tikzcd}[column sep=small]
      \Map_{\HF^{\XI}_{\leq r}}(Y,Z)\ar[r]\ar[d]&
      \Map^G(Y_{\finset{r}},Z_{\finset{r}})\ar[d,"\lambda^Z_{\finset{r}}\circ-"]\\
      \Map_{\HF^{\XI}_{\leq r-1}}(Y,Z)\ar[r]&
      \Map^G\bigl(Y_{\finset{r}},\matchM_{\finset{r}}(Z)\bigr),
    \end{tikzcd}
  \]
  in which the lower map sends $\psi$ to $\matchM_{\finset{r}}(\psi)\circ\lambda^Y_{\finset{r}}$.
  The mapping spaces on the right are $\Map^G(U,V)\coloneqq\Map_{M^r}(U,V)^{hG}$, the homotopy fixed points of the action of $G$ induced by its actions on $M^r$, $U$ and $V$.
\end{lemma}

\begin{proof}
  Fix $\psi\in\Map_{\HF^{\XI}_{\leq r-1}}(Y,Z)$ and a map $a:Y_{\finset{r}}\to Z_{\finset{r}}$ over $M^r$.
  To extend $\psi$ to arity $r$ with component $a$, we need compatibility data for the operations with output $\finset{r}$.
  In such an operation, an input of size $r$ maps onto $\finset{r}$, so a second input would share at least two vertices with it and create a $4$-cycle in the incidence graph.
  Thus every operation with output $\finset{r}$ other than a unary isomorphism has only inputs of size less than $r$.
  By Lemma~\ref{lem:operations-block-graphs}, up to isomorphisms and permutations of the inputs, these operations correspond to the proper block graphs in $\calB_r$.

  For each such operation $\varphi$, compatibility is a homotopy between two maps $Y_{\finset{r}}\to Z^{\gl}_{\finset{r}}(\Gamma_\varphi)$.
  The first applies $a$ and then the refinement map for $Z$.
  The second applies the refinement map for $Y$ and then the map induced by $\psi$.
  For composites of operations, these homotopies are related by higher homotopies.
  By Lemma~\ref{lem:operations-block-graphs}, successive operadic compositions correspond to chains in $\calB_r$: composing two consecutive operations omits a graph from the chain, and inserting an identity repeats one.
  For substitutions into two separate inputs, omitting the intermediate graph in either order gives the same refinement, corresponding to the tensor product of the two operations.
  Parallel operations are tensor products, so their compatibility follows from compatibility for each output.
  Together, these compatibility data form a homotopy between the cones from $Y_{\finset{r}}$ to $Z^{\gl}_{\finset{r}}|_{\calB_r}$ that $a$ and $\psi$ induce, that is, a path from $\lambda^Z_{\finset{r}}a$ to $\matchM_{\finset{r}}(\psi)\lambda^Y_{\finset{r}}$ in
  \[
    \holim_{\Gamma\in\calB_r}\Map_{M^r}
    \bigl(Y_{\finset{r}},Z^{\gl}_{\finset{r}}(\Gamma)\bigr)
    \simeq\Map_{M^r}\bigl(Y_{\finset{r}},\matchM_{\finset{r}}(Z)\bigr).
  \]

  Taking homotopy fixed points for $G$ once, on $a$ and these compatibility data together, accounts for the isomorphisms in arity $r$.
  The same description for families of such data parametrized by simplices proves that the square of mapping spaces is a homotopy pullback.
\end{proof}
\subsection{Stable equivalence of configuration spaces}
\label{sec:normalized-duality}

Applying $f$ to each coordinate preserves every equality that defines a diagonal, although it can send distinct points to the same point.
We use duality over the ambient product to pass from the resulting maps of pairs to stable equivalences of the complements.
Compatibility with products and with gluing along a shared vertex will give the coalgebra map needed for the induction.
Malin proves equivariant stable homotopy invariance for complements of unions of diagonals, including $\Conf_\Gamma$~\cite[Theorems~5.7 and~6.8]{Malin}, and uses duality for fat diagonals to prove invariance of the entire cube of stabilized forgetful maps~\cite[Theorem~12.12]{MalinTower}.
For the complete graph at fixed arity, Aouina--Klein obtain an equivalence of the complements over the ambient product after sufficiently many fiberwise suspensions~\cite[\S\S5--6]{AK}.
We carry out Malin's duality argument in parametrized spectra, keeping the augmentations over the ambient product maps $f^V:M^V\to N^V$.

For a finite spectrum $E$, let $DE\coloneqq\Map(E,\Sph)$ denote its ordinary Spanier--Whitehead dual, the function spectrum from $E$ to $\Sph$.

If a finite group $G$ acts on a space $B$, spectra with coherent $G$-action over $B$ form the category $\Fun(B_{hG},\Sp)$, equivalently the limit of the action diagram of $\Sp_B$ \cite[Theorem~5.10]{ABG}.
Natural constructions and their homotopies therefore preserve the action, including in the slice category over the unit $\Sph_B$.

For a connected closed smooth manifold $B$, choose a basepoint and a well-based topological group $G_B$ modeling $\Omega B$, and let $A_B\coloneqq\Sigma^\infty_+G_B$.
To compute duality in $\Sp_B$, we use its equivalent description as left $A_B$-modules \cite[Theorem~1.1]{LindMalkiewich}.
A \emph{perfect} module $Z$ is a retract of a finite cell $A_B$-module.
In this description, the Costenoble--Waner dual of $Z$ \cite[\S\S18.1--18.2]{MS} is $D_B Z\coloneqq\RHom_{A_B}(Z,A_B)$.
For $p:B\to*$, tensor--Hom duality gives the natural equivalence, for perfect $Z$ and arbitrary $E$,
\begin{equation}
  \Map_{\Sp_B}(D_B Z,E)
  \simeq\Map_{\Sp}\bigl(\Sph,p_!(Z\otimes_BE)\bigr).
  \label{eq:duality-mates}
\end{equation}

Let $\Sph_B^\xi$ be the fiberwise one-point-compactification spectrum of a vector bundle $\xi$, extended to virtual bundles by $\Sph_B^{\xi-\eta}\coloneqq\Sph_B^\xi\otimes_B(\Sph_B^\eta)^{-1}$, and let $I_B\coloneqq D_B \Sph$.
Klein's dualizing-spectrum theorem gives an equivalence $I_B\simeq\Sph_B^{-TB}$ in $\Sp_B$ \cite[Theorem~A and Corollary~5.1]{Klein}, so $I_B$ is invertible with respect to $\otimes_B$.
The \emph{normalized dual}
\begin{equation}
  \frakD_B Z\coloneqq I_B^{-1}\otimes_B D_B Z
  \label{eq:normalized-duality}
\end{equation}
removes the ambient dualizing twist and gives $\frakD_B\Sph_B\simeq\Sph_B$.

Let $P\subset B$ be a compact Euclidean neighborhood retract (ENR), meaning a retract of an open neighborhood in some Euclidean space, and assume the inclusion is a cofibration.
By compact ENR duality, the relative cofiber
\[
  \calU_B(P)\coloneqq\cofib
  \bigl(\Sigma^\infty_{B,+}P\longrightarrow\Sph_B\bigr)
\]
is a perfect $A_B$-module \cite[Theorems~18.2.2 and~18.5.2]{MS}.

\begin{lemma}
  \label{lem:relative-complement-duality}
  Let $B$ be a connected closed smooth manifold, and let $P\subset B$ be a compact ENR whose inclusion is a cofibration.
  Dualizing $\Sph_B=\calU_B(\varnothing)\to\calU_B(P)$ gives an augmentation $\frakD_B\calU_B(P)\to\frakD_B\Sph_B\simeq\Sph_B$.
  There is then an equivalence in $\Sp_B^{\aug}$, natural in inclusions $P\subseteq P'$,
  \begin{equation}
    \Sigma^\infty_{B,+}(B\setminus P)\simeq\frakD_B \calU_B(P).
    \label{eq:relative-complement-duality}
  \end{equation}
\end{lemma}

\begin{proof}
  Let $q:N\to B$ be a tubular neighborhood of an embedding $B\hookrightarrow W$ in a Euclidean space, with normal bundle $\nu$.
  May--Sigurdsson's relative duality theorem~\cite[Theorem~18.5.1]{MS} gives $D_B\calU_B(P)$ as the relative suspension spectrum of $(N\setminus P,N\setminus B)$ over $B$, desuspended by $W$.
  Excision for the open cover $N\setminus P=(N\setminus B)\cup q^{-1}(B\setminus P)$ reduces this pair to the normal bundle over $B\setminus P$ relative to its punctured bundle, so $\nu-W=-TB$ gives
  \[
    D_B\calU_B(P)\simeq\Sph_B^{-TB}\otimes_B\Sigma^\infty_{B,+}(B\setminus P).
  \]
  At $P=\varnothing$ this equivalence identifies $I_B$ with $\Sph_B^{-TB}$ by the absolute Pontryagin--Thom coevaluation~\cite[\S18.8]{MS}, so tensoring with $I_B^{-1}$ gives~\eqref{eq:relative-complement-duality}.
  For $P\subseteq P'$, the quotient map $\calU_B(P)\to\calU_B(P')$ is dual to the inclusion $N\setminus P'\hookrightarrow N\setminus P$, since on a common tube both composites use the same path and difference vector in the evaluation~\cite[(18.8.2)]{MS}.
  The inclusions compose before excision, giving naturality on diagrams and, at $\varnothing\subseteq P$, compatibility with augmentation.
\end{proof}

When two blocks share a vertex, its coordinate parametrizes both pairs.

\begin{lemma}
  \label{lem:normalized-duality-products}
  Let $B,Y$ be connected closed smooth manifolds and let $P\subset B\times Y$ with $P_b=\{y\in Y\mid (b,y)\in P\}$.
  Assume each $P_b$ is a compact ENR and its inclusion in $Y$ is a cofibration.
  Assume also that each $b\in B$ has a neighborhood $U$ on which a homeomorphism of $U\times Y$ preserving the first coordinate carries $P\cap(U\times Y)$ onto $U\times P_b$.
  There is a natural equivalence of augmented spectra over $B\times Y$,
  \[
    \frakD_{B\times Y}\calU_{B\times Y}(P)\simeq\bigl(b\mapsto\frakD_Y\calU_Y(P_b)\bigr).
  \]
  Under~\eqref{eq:relative-complement-duality} this equivalence comes from the fact that $(B\times Y)\setminus P$ has fiber $Y\setminus P_b$ over $b$.
  Products of fiber pairs give external smash products of their dualities.
\end{lemma}

\begin{proof}
  Before normalization, we have
  \begin{equation}
    D_{B\times Y}\calU_{B\times Y}(P)\simeq\bigl(b\mapsto (I_B)_b\otimes D_Y\calU_Y(P_b)\bigr).
    \label{eq:normalized-fubini}
  \end{equation}
  Indeed, for any spectrum $E$ over $B\times Y$, maps from the right-hand side to $E$ correspond by~\eqref{eq:duality-mates} in the fibers to maps from $I_B$ to the pushforward of $\calU_{B\times Y}(P)\otimes_{B\times Y}E$ along $B\times Y\to B$.
  Duality for the unit on $B$ gives maps from $\Sph$ to the pushforward of the same spectrum to a point, as required by~\eqref{eq:duality-mates} over $B\times Y$.
  Both adjunctions are natural for diagrams of pair maps over product homotopy equivalences.
  Taking $P=\varnothing$ gives $I_{B\times Y}\simeq I_B\boxtimes I_Y$, so normalization cancels the base twist.

  Use product embeddings in May--Sigurdsson's relative evaluation~\cite[(18.8.2)]{MS}.
  For $(b,y)\in(B\times Y)\setminus P$ and $(b',y')\in B\times Y$, move $b'$ to $b$ along the reverse projected base path near the diagonal, cutting off the homotopy outside a larger tube.
  Pulling the bundle of pairs back along this homotopy moves the excluded fiber from $P_{b'}$ to $P_b$ on the smaller tube.
  For $n$ in the normal fiber over $(b,y)$, the difference vector $n-(b',y')$ vanishes only at $n=(b',y')=(b,y)$, where the base path is constant and $y\notin P_b$.
  Thus the formula gives a map of pairs throughout the homotopy.
  After excision to that tube, the path and difference vector split coordinatewise, giving the absolute diagonal collapse on $B$~\cite[p.~33]{Hu} and the relative evaluation for $(Y,P_b)$.
  The composite duality thus uses the base coevaluation once, followed by the fiber coevaluation~\cite[Theorem~16.5.1]{MS}.
  For products of pairs the same formula gives the external smash of evaluations by the product formula for relative quotients~\cite[Proposition~18.4.6]{MS}.
  Naturality for $\varnothing\subseteq P$ gives the augmentation.
\end{proof}

For a graph $\Gamma$ on $V$, let
\[\calV_\Gamma(M)\coloneqq\calU_{M^V}(P_\Gamma(M)).\]

\begin{lemma}
  \label{lem:iterated-gluing-duality}
  Let $\varphi \in \HF^\XI(D_1, \dots, D_m; S)$ and let $\Gamma=\Gamma_\varphi$.
  Gluing preserves the relative evaluation and coevaluation and gives the following equivalences under and over $\Sph_{M^S}$, respectively:
  \begin{align*}
    \res_\varphi^*\Bigl(\boxtimes_j\calV_{K_{D_j}}(M)\Bigr)
    &\simeq\calV_\Gamma(M),
    &\res_\varphi^*\Bigl(\boxtimes_j\frakD_{M^{D_j}}\calV_{K_{D_j}}(M)\Bigr)
    &\simeq\frakD_{M^S}\calV_\Gamma(M).
  \end{align*}
  Both equivalences are natural under refinements of $\varphi$ in $\calW_S$ and for the maps of pairs over $f^S$.
  They are coherent under changes of gluing order, permutations and operadic composition.
\end{lemma}

\begin{proof}
  First let $H_1,H_2$ be graphs on $V_1,V_2$ with $V_1\cap V_2=\{v\}$.
  Use $x_v=b\in M$ as the parameter, let $Y_i\coloneqq M^{V_i\setminus\{v\}}$, and let $P_i(b)\subset Y_i$ be the excluded set for $H_i$ with $x_v=b$.
  The isotopies in Lemma~\ref{lem:one-vertex-gluing} give local trivializations over $M$ of both families of compact ENR cofibration pairs $(Y_i,P_i(b))$, also when $v$ is isolated in $H_i$.
  The excluded set for $H_1\cup H_2$ in the fiber over $b$ is
  \[
    \bigl(P_1(b)\times Y_2\bigr)\cup\bigl(Y_1\times P_2(b)\bigr).
  \]
  The external smash of relative quotients is equivalent to the quotient by this union \cite[Proposition~18.4.6]{MS}.
  Here the union is a homotopy pushout along the intersection because the inclusions are cofibrations.
  Since external smash preserves colimits in each variable, the derived cofiber for the union is $\calU_{Y_1}(P_1(b))\boxtimes\calU_{Y_2}(P_2(b))$.
  By Lemma~\ref{lem:normalized-duality-products} with $B=M$, composing this product duality in the fibers with the absolute duality on $M$ gives the relative duality of the total pair.
  Since the incidence graph of $\varphi$ is a forest, we can order the input images so that each meets the preceding union in at most one vertex.
  Gluing the cliques in this order gives the two equivalences for $\Gamma_\varphi$, with external products for disjoint inputs and the unit for unused vertices.

  Let $K=M^S$, choose an embedding $M\hookrightarrow W$ into a Euclidean space, and use the product embedding $K\hookrightarrow W^S$, with one normal space for each vertex of $S$.
  For $P=P_\Gamma(M)$ and $O=K\setminus P$, every gluing order gives the same inclusion of pairs over $O$,
  \[
    (O\times K,O\times P)\longrightarrow
    (O\times K,(O\times K)\setminus\Delta_O).
  \]
  Indeed $x\in O$ if and only if $x\circ\varphi_j$ is injective for every $j$, and the local pair at $x$ is excised on a product of balls indexed by the distinct vertices.
  Successive gluings use the base collapse once at each shared coordinate, as in Lemma~\ref{lem:normalized-duality-products}.

  Let $\pi:K\to *$, $U_P=\calU_K(P)$ and $Q_P=I_K\otimes_K\Sigma^\infty_{K,+}(K\setminus P)$.
  For $P\subseteq P'$ let $u:U_P\to U_{P'}$ be the quotient map and $v:Q_{P'}\to Q_P$ the map induced by inclusion of complements.
  Over $K\setminus P'$ the inclusion $P\subseteq K\setminus\{x\}$ factors through $P'$, so under relative complement duality $v$ is dual to $u$.
  Their coevaluation mates give the commutative square
  \[
    \begin{tikzcd}
      \Sph\ar[r,"\eta_P"]\ar[d,"\eta_{P'}"']&
      \pi_!(U_P\otimes_K Q_P)\ar[d,"\pi_!(u\otimes 1)"]\\
      \pi_!(U_{P'}\otimes_K Q_{P'})\ar[r,"\pi_!(1\otimes v)"']&
      \pi_!(U_{P'}\otimes_K Q_P).
    \end{tikzcd}
  \]
  A refinement $\varphi\leq\psi$ in $\calW_S$ gives $P=P_{\Gamma_\psi}(M)\subseteq P_{\Gamma_\varphi}(M)=P'$.
  Gluing first within each input of $\varphi$ gives this same inclusion, since each input image of $\psi$ lies in a unique input image of $\varphi$.
  For a chain of refinements the inclusions compose before excision and taking mates, so the squares agree on every face, including the face omitting the first operation, where the initial blocks may split.
  Repeated graphs give identities, and the same inclusions for the global pair give the homotopies for reassociation and operadic composition of blocks.
  Permuting vertices permutes the factors of the product neighborhood.
  The empty excluded set gives the augmentation, and naturality under $f$ follows by transporting the duals of the maps of pairs along the base equivalence.
\end{proof}

For the relative cofiber calculations in Section~\ref{sec:diagonal-cofiber}, we first express a union of diagonals in terms of their intersections.
For a graph $\Gamma$ on $V$ and nonempty $J\subseteq E(\Gamma)$, let
\[
  \Delta_J(M)\coloneqq\bigcap_{ij\in J}\Delta_{ij}
  \cong M^{\pi_0(V,J)},
\]
with one coordinate per connected component of $(V,J)$ \cite[\S2.1]{BaranovskySazdanovic}.
The inclusions $\Delta_J(M)\hookrightarrow\Delta_{J'}(M)$ define a diagram on $\Sub(\Gamma)$ (Section~\ref{sec:graph-configurations}).
In product charts around the distinct coordinate values, each pair $(\Delta_J(M),\bigcup_{J'\supsetneq J}\Delta_{J'}(M))$ is locally a linear subspace together with a finite union of subspaces, so the union inclusion is a closed cofibration.
The projection lemma thus applies to the intersection diagram, whose colimit of topological spaces is $P_\Gamma(M)$.
The resulting resolution is the space-level counterpart of~\cite[Proposition~9.1]{LSModel}.
Arone uses the complements of the same partial diagonals to express the suspension spectrum of an ordered configuration space, and that of its homotopy fiber over the ambient product, as homotopy limits~\cite[Proposition~5.4 and Lemmas~5.6--5.8]{AroneEmbedding}.

\begin{lemma}[{\cite[Proposition~3.1]{WZZHocolim}}]
  \label{lem:diagonal-intersection-resolution}
  For every finite graph $\Gamma$ on $V$, the inclusions of the diagonal intersections induce an equivalence
  \begin{equation}
    \hocolim_{J\in\Sub(\Gamma)}\Delta_J(M)
    \xrightarrow{\simeq}P_\Gamma(M).
    \label{eq:diagonal-intersection-resolution}
  \end{equation}
\end{lemma}

We now refine Malin's stable equivalences~\cite[Theorems~5.7 and~6.8]{Malin} to augmented, parametrized coalgebra equivalences by applying normalized duality to the relative diagonal cofibers.

\begin{proposition}
  \label{prop:stable-comparison-diagram}
  Every homotopy equivalence $f:M\simeq N$ induces an equivalence of augmented $\HF^{\XI}$-coalgebras
  \[
    \alpha_\bullet(f):\Sigma^\infty_+\Conf_\bullet(M)\xrightarrow{\simeq}(f^\bullet)^*\Sigma^\infty_+\Conf_\bullet(N)
  \]
  over the base coalgebra $S\mapsto M^S$.
  The construction is functorial on the $\infty$-groupoid of the manifolds under consideration and their homotopy equivalences, including families of such equivalences.
  For a diffeomorphism $f$, there is a homotopy $\alpha_\bullet(f)\simeq\Sigma^\infty_+\Conf_\bullet(f)$ of augmented coalgebra maps.

  These equivalences extend to augmented equivalences for every graph $\Gamma$ on a finite set $V$:
  \begin{equation}
    \alpha_\Gamma(f):
    \Sigma^\infty_{M^V,+}\Conf_\Gamma(M)
    \xrightarrow{\simeq}
    (f^V)^*\Sigma^\infty_{N^V,+}\Conf_\Gamma(N).
    \label{eq:stable-graph-comparison}
  \end{equation}
  The maps $\alpha_\Gamma(f)$ form an equivalence of diagrams on $\Gr_V$, natural under bijections of vertex sets.
  Moreover, for $|V|\geq2$, if $\Gamma = K_V$ then $\alpha_{K_V}(f) = \alpha_V(f)$, and if $\Gamma \in \calB_V^+$ then $\alpha_\Gamma(f) = (\alpha^{\gl}_V(f))_\Gamma$ (Definition~\ref{def:glued-diagram} and Lemma~\ref{lem:glued-configurations}).
\end{proposition}

When $f$ is fixed, let $\alpha=\alpha(f)$.

\begin{proof}
  Applying $f$, a homotopy inverse and their homotopies coordinatewise preserves every diagonal equality, as in \cite[proof of Lemma~6.4]{Malin}.
  The resulting equivalences of pairs induce
  \[
    \theta_\Gamma:\calV_\Gamma(M)\xrightarrow{\simeq}(f^V)^*\calV_\Gamma(N),
  \]
  naturally for edge restrictions and vertex bijections.
  Pullback along $f^V$ carries the dualizer over $N^V$ to the dualizer over $M^V$ and hence commutes with normalized duality.
  Let $E_\Gamma(M)=\Sigma^\infty_{M^V,+}\Conf_\Gamma(M)$ and let $\alpha_\Gamma$ be the inverse of the augmented equivalence $(f^V)^*E_\Gamma(N)\simeq E_\Gamma(M)$ obtained by dualizing $\theta_\Gamma$ in Lemma~\ref{lem:relative-complement-duality}.

  Choose an embedding $M\hookrightarrow W$ into a Euclidean space, as in the proof of Lemma~\ref{lem:iterated-gluing-duality}, and embed the pair $(M^V,P_\Gamma(M))$ in $W^V$ by taking products.
  The stabilizer of $\Gamma$ permutes the factors of this representation, and every vertex permutation transports the embedded pair to that for the permuted graph.
  Malin uses this action for the ordinary equivariant pairing~\cite[Theorems~5.6 and~6.7]{Malin}.
  Permuting the factors of the normal neighborhood permutes the coordinates of the difference vector and path in the relative evaluation~\cite[(18.8.2)]{MS}, also for $P=\varnothing$.
  After desuspension, fix the geometric coevaluation given by the Pontryagin--Thom collapse onto this product normal neighborhood on the resulting augmented diagram.
  The space of equivalences with the intrinsic dual, each equipped with a homotopy carrying its unit to the fixed geometric coevaluation, is the homotopy fiber of \eqref{eq:duality-mates} at that coevaluation, hence contractible.
  Taking the limit over the action diagram preserves this equivalence of mapping spaces, and taking inverses with their inverse homotopies preserves these coherences.
  This gives the edge and permutation homotopies for $\alpha_\Gamma$, with the full $\frakS_V$-action when $\Gamma=K_V$.

  For an operation $\varphi\in\HF^\XI(D_1,\dots,D_m;S)$ with graph $\Gamma=\Gamma_\varphi$, the inclusion $P_\Gamma(M)\subseteq P_{K_S}(M)$ gives
  \[
    \res_\varphi^*\Bigl(\boxtimes_j\calV_{K_{D_j}}(M)\Bigr)
    \simeq\calV_\Gamma(M)\longrightarrow\calV_{K_S}(M).
  \]
  Under the equivalences of Lemma~\ref{lem:iterated-gluing-duality}, its normalized dual is the configuration restriction, and the dual of the empty operation is the augmentation.
  Writing $\epsilon_M$ and $\epsilon_N$ for the augmentations, we obtain
  \begin{equation}\label{eq:augmented-stable-gluing}
    \begin{tikzcd}[column sep=large]
      E_{K_S}(M)\ar[r,"\alpha_{K_S}","\simeq"']\ar[d]&
      (f^S)^*E_{K_S}(N)\ar[d]\\
      E_\Gamma(M)\ar[r,"\alpha_\Gamma","\simeq"']\ar[d,"\epsilon_M"']&
      (f^S)^*E_\Gamma(N)\ar[d,"(f^S)^*\epsilon_N"]\\
      \Sph_{M^S}\ar[r,equal]&\Sph_{M^S}.
    \end{tikzcd}
  \end{equation}
  The middle row is the pullback of the external product of the $\alpha_{K_{D_j}}$, since $\res_{\varphi,N}f^S=(\prod_j f^{D_j})\res_{\varphi,M}$.
  The products $f^S$ commute with the pair inclusions on every refinement simplex.
  These simplices index substitutions by Lemma~\ref{lem:operations-block-graphs}, so Lemma~\ref{lem:iterated-gluing-duality} gives both squares compatibly with composition, units and permutations.
  Thus the dual maps form a coalgebra equivalence whose inverse has components $\alpha_{K_S}$ and glued values $\alpha_\Gamma$.

  For a simplex of homotopy equivalences $f_t$, the maps $f_t^S$ form a simplex of pair maps.
  Relative cofibers, normalized duality and inversion carry it to a simplex of augmented coalgebra maps compatibly with faces, degeneracies and composition.
  For a diffeomorphism, transport of normal neighborhoods along $f^V$ carries the collapse coevaluation for $M$ to the pullback of that for $N$.
  Taking mates therefore gives a homotopy from $\alpha_\Gamma$ to the fiberwise stabilization of $\Conf_\Gamma(f)$ on these same diagrams.
\end{proof}
\subsection{Coherence and extension with fixed stabilization}
\label{sec:gluing}

Along with an equivalence of configuration diagrams over the maps $f^S$, the induction requires a homotopy from its stabilization to the coalgebra equivalence $\alpha$ of Proposition~\ref{prop:stable-comparison-diagram}.
This homotopy must respect augmentations, restrictions, products and successive decompositions.
We show that the space of extensions of these data by one arity is equivalent to the space of equivariant lifts along the block map.

\begin{definition}
  \label{def:full-marked-cones}
  Let $q\geq2$.
  An \emph{equivalence realizing $\alpha$ up to arity $q$} over $f$ in $\XI$ is a pair $m=(g,h)$ with the following data.
  \begin{enumerate}[label=\textup{(\roman*)},ref=\roman*]
    \item\label{itm:full-marked-equivalence} an equivalence $g:\Conf_\bullet(M)\simeq\Conf_\bullet(N)$ in $\Fun(\XI_{\leq q}^{\op},\Spaces)$ over the maps $f^S$;
    \item\label{itm:full-marked-graphs} a homotopy $h:\Sigma^\infty_+g\simeq\alpha$ of maps of $\HF^{\XI}_{\leq q}$-coalgebras in $\Sp^{\aug}_\bullet$ over the base coalgebra $S\mapsto M^S$.
  \end{enumerate}
  We call the equivalence \emph{ordered} when $\XI=\OI$ (and add no adjective when $\XI=\FI$).
\end{definition}

The space of equivalences in~\textup{(\ref{itm:full-marked-equivalence})} is
\[
  \calE_q^{\XI}(f)\coloneqq
  \operatorname{Eq}_{\Fun(\XI_{\leq q}^{\op},\Spaces)_{/M^\bullet}}
  \bigl(\Conf_\bullet(M),(f^\bullet)^*\Conf_\bullet(N)\bigr),
\]
where $\operatorname{Eq}$ denotes the space of equivalences.
At the empty set and at singletons the configuration inclusions are identities, so the corresponding components are $\id_*$ and $f$ up to contractible choice.
By Corollary~\ref{lem:cartesian-coalgebras}, the restricted equivalences are coalgebra equivalences in $\Spaces_\bullet$ over $M^\bullet$, and the map $\Sigma^\infty_+$ below stabilizes them, using that fiberwise stabilization commutes with base change along $f^S$.
The pairs $m=(g,h)$ are the points of the homotopy fiber
\[
  \scrM_q^{\XI}(f)\coloneqq
  \hofib_\alpha\Bigl(\calE_q^{\XI}(f)\xrightarrow{\Sigma^\infty_+}
    \Map_{\HF^{\XI}_{\leq q}}\bigl(\Sigma^\infty_+\Conf(M),(f^\bullet)^*\Sigma^\infty_+\Conf(N)\bigr)
  \Bigr).
\]

\begin{remark}\label{rem:role-of-homotopy}
  To see the role of the homotopy $h$, suppose $M$ and $N$ are $c$-connected and consider extending a given equivalence from arity $q-1$ to arity $q$, where $3\leq q\leq c$.
  Prescribing only its restrictions gives a lifting problem along $p_q^{\blk}$, which is $k_q=(q-1)(d-2)+1$-connected (Lemma~\ref{lem:matching-connectivity}).
  The quotient $\Conf_q(M)/\Aut_{\XI}(\finset q)$ has cohomological dimension at most $D_q=qd-c-q+1$, so the dimension argument for the space of lifts gives $k_q-D_q-1=c-q-d+1$.
  Since $c\leq d-1$, this bound is too low to guarantee a lift.
\end{remark}

\begin{remark}
  \label{rem:prescribed-marking}
  The arity induction step in the proof of Theorem~\ref{thm:A} works with any augmented coalgebra equivalence instead of $\alpha$, as long as the start of the induction in arity $2$ is provided.
\end{remark}

The operations of $\HF^{\XI}_{\leq2}$ are the isomorphisms and the nullary operations, and the nullary structure maps are the augmentations.
In arity two, let $m_2=(g_2,h_2)\in\scrM_2^{\XI}(f)$ denote such a pair.
The equivalence $g_2:\Conf_2(M)\simeq\Conf_2(N)$ is over $f^2$ and $h_2:\Sigma^\infty_+g_2\simeq\alpha_{K_2}$ is an augmented homotopy, both $\frakS_2$-equivariant for $\XI=\FI$.

\begin{example}\label{ex:marked-path}
  The graph of the operation with inputs $\{1,2\}$ and $\{2,3\}$ is the path with edges $12$ and $23$.
  Deleting its edges gives the square
  \[
    \begin{tikzcd}[column sep=large]
      \Conf_{\{1,2\}}(M)\times_M\Conf_{\{2,3\}}(M)
      \ar[r,"\text{delete }23"]\ar[d,"\text{delete }12"']&
      \Conf_{\{1,2\}}(M)\times M\ar[d]\\
      M\times\Conf_{\{2,3\}}(M)\ar[r]&M^3.
    \end{tikzcd}
  \]
  The upper left corner is the graphical configuration space of this path, with the pullback over coordinate $2$.
  The binary components of an equivalence $g$ of configuration diagrams induce an equivalence between these squares for $M$ and $N$.
  For $m=(g,h)\in\scrM_2^{\XI}(f)$, the homotopy $h$ joins the stabilized map of squares to the map defined by the $\alpha_\Gamma$, compatibly with edge deletion.
  The three such path squares also give explicit three-point incidence models, developed in Part~II~\cite{IdrissiII}.
\end{example}

\begin{proposition}
  \label{prop:block-clique-model}
  Let $r\geq3$.
  A point $m=(g,h)\in\scrM_{r-1}^{\XI}(f)$ induces an $\Aut_{\XI}(\finset{r})$-equivariant equivalence
  \[
    t_r(m):T_r(M)\xrightarrow{\simeq}(f^r)^*T_r(N).
  \]
  For each $r$-element set $V$, the corresponding map $t_V(m)$ and the maps $g_S$ for $S\subsetneq V$ give an equivalence of the restriction cones $T_V(M)\to\Conf_S(M)$ and $T_V(N)\to\Conf_S(N)$ over the maps $f^S$.
\end{proposition}

\begin{proof}
  Consider the span defining $T_r$ in \eqref{eq:block-target}, pulling the span for $N$ back along $f^r$.
  By Proposition~\ref{prop:stable-comparison-diagram}, $\alpha$ respects restriction from $K_r$ to the proper block graphs, so $\Omega^\infty_1\alpha$ respects the first arrow.
  Since every block of a proper block graph has fewer than $r$ vertices, the glued maps $g_\Gamma$ induce the equivalence $\Conf_r^{\blk}(g)$ on the unstable matching object by \eqref{eq:matching-object}.
  Applying the glued-diagram construction to $h$ gives a homotopy from $\Sigma^\infty_+g_\Gamma$ to $\alpha_\Gamma$ on the whole proper-block diagram (Lemma~\ref{lem:glued-configurations}).
  Passing to limits and using naturality of the stabilization units gives the homotopy for the other arrow of the span.
  Taking homotopy pullbacks gives $t_r(m)$, equivariantly since the construction is natural in bijections in $\XI$.

  For $S\subsetneq V$, the cone projection of Lemma~\ref{lem:matching-fibre} evaluates at the graph complete on $S$ with all other vertices isolated and then forgets those vertices.
  On these graphs the glued maps act by $g_S$ on $S$ and by $f$ on the other coordinates, compatibly with restriction in $S$.
\end{proof}

\begin{lemma}
  \label{lem:marked-equivalence}
  For $r\geq2$, let $g:\Conf_r(M)\to\Conf_r(N)$ be a map over $f^r$ equipped with a homotopy $\Sigma^\infty_{M^r,+}g \simeq \alpha_{K_r}$.
  Then $g$ is a homotopy equivalence.
\end{lemma}

\begin{proof}
  Since $\alpha_{K_r}$ is an equivalence, taking homotopy colimits over $M^r$ gives an equivalence $\Sigma^\infty_+g$, using that suspension spectra preserve homotopy colimits and $f^r$ is an equivalence.
  Smashing with $H\Z$ shows that $g$ induces an integral homology isomorphism.
  Both configuration spaces are simply connected and of CW type, so the homology Whitehead theorem applies~\cite[Corollary~4.33]{Hatcher}.
\end{proof}

Fix $r\geq3$ and $m=(g,h)\in\scrM_{r-1}^{\XI}(f)$.
Proposition~\ref{prop:block-clique-model} gives the bottom equivalence in the following square over $M^r$.
To extend $m$ to arity $r$, we seek the dashed map $g_r$ together with a homotopy over $M^r$ making the square commute.
\[
  \begin{tikzcd}[column sep=large]
    \Conf_r(M)\ar[r,dashed,"g_r"]\ar[d,"u_{r,M}"']&
    (f^r)^*\Conf_r(N)\ar[d,"(f^r)^*u_{r,N}"]\\
    T_r(M)\ar[r,"t_r(m)"']&(f^r)^*T_r(N).
  \end{tikzcd}
\]

\begin{lemma}
  \label{lem:marked-extension}
  The space of such pairs, with both $g_r$ and the homotopy coherently $\Aut_{\XI}(\finset{r})$-equivariant, is naturally equivalent to
  \[
    \hofib_m\bigl(\scrM_r^{\XI}(f)\longrightarrow
    \scrM_{r-1}^{\XI}(f)\bigr).
  \]
\end{lemma}

\begin{proof}
  After pullback along $f^r$, apply the universal property of \eqref{eq:block-target} and the augmented adjunction of Definition~\ref{def:augmented-stabilization} in the category of $\Aut_{\XI}(\finset{r})$-equivariant objects over $M^r$.
  The map $g_r$ and the homotopy in the square then amount to the following equivariant data.
  \begin{enumerate}
    \item a map $g_r$;
    \item a homotopy $(f^r)^*p_{r,N}^{\blk}\circ g_r\simeq\Conf_r^{\blk}(g)\circ p_{r,M}^{\blk}$;
    \item an augmented homotopy $h_r:\Sigma^\infty_{M^r,+}g_r\simeq\alpha_{K_r}$;
    \item a homotopy between the two homotopies of maps into $(f^r)^*\Conf_r^{\blk,\st}(N)$ displayed below.
  \end{enumerate}
  Let $\lambda^{\st}_M:\Sigma^\infty_{M^r,+}\Conf_r(M)\to\Conf_r^{\blk,\st}(M)$ be the map of \eqref{eq:block-stable-fiber}, and similarly for $N$.
  The two homotopies in \textup{(iv)} are the composites
  \[
    \begin{aligned}
      (f^r)^*\lambda^{\st}_N\circ\Sigma^\infty_{M^r,+}g_r
      &\simeq\Bigl(\holim_{\Gamma\in\calB_r}\Sigma^\infty_{M^r,+}g_\Gamma\Bigr)\circ\lambda^{\st}_M
      \simeq\Conf_r^{\blk,\st}(\alpha)\circ\lambda^{\st}_M,\\
      (f^r)^*\lambda^{\st}_N\circ\Sigma^\infty_{M^r,+}g_r
      &\simeq(f^r)^*\lambda^{\st}_N\circ\alpha_{K_r}
      \simeq\Conf_r^{\blk,\st}(\alpha)\circ\lambda^{\st}_M.
    \end{aligned}
  \]
  In the first, the two homotopies are the stabilization of \textup{(ii)}, followed by the canonical map from the stabilized matching object to the stable matching object, and the homotopy induced by $h$.
  In the second, they are induced by $h_r$ and by the compatibility of $\alpha$ with $\lambda^{\st}_M$ and $\lambda^{\st}_N$, respectively.
  By Lemma~\ref{lem:coalgebra-extension} in $\Spaces_\bullet$, \textup{(i)} and \textup{(ii)} give an extension of $g$.
  Its arity-$r$ component is an equivalence by Lemma~\ref{lem:marked-equivalence}.
  Applying Lemma~\ref{lem:coalgebra-extension} to paths in the augmented stable mapping spaces shows that \textup{(iii)} and \textup{(iv)} give an extension of $h$.
  These are precisely the data of a pair $m'=(g',h')\in\scrM_r^{\XI}(f)$ with a path $m'|_{\finset{r-1}}\simeq m$.
\end{proof}

For a subgroup $H\leq\Aut_{\XI}(\finset{r})$, an \emph{$H$-equivariant extension of $m$ in arity $r$} consists of a map $g_r$ and a homotopy making the square above commute, both coherently $H$-equivariant over $M^r$.
For trivial $H$ we call this an ordinary extension.
When $\XI=\FI$, restricting $m$ to order-preserving injections then gives an $\OI$ extension.
\subsection{Dimension and top cohomology}
\label{sec:dimension}

To determine which obstructions to lifting can occur, we first bound the homotopy dimension of the ordered configuration space and compute its cohomology in the highest possible degree with arbitrary abelian coefficients.
The fibers of the successive Fadell--Neuwirth fibrations are punctured manifolds.
The first fiber has only one puncture, and its smaller homological dimension improves the bound.

For $r\geq2$ ordered points on the sphere $S^d$ with $d\geq3$, Basabe--González--Rudyak--Tamaki~\cite[Remark~5.3]{BasabeGonzalezRudyakTamaki} give the homotopy dimension of the configuration space as $(d-1)(r-1)+1$, using the cohomology calculation of Feichtner--Ziegler~\cite[\S5]{FeichtnerZiegler}.
The same numerical bound as in the proposition below occurs in Kallel's theorem for unordered configurations with orientation coefficients \cite[Theorem~1.1]{KallelDimension}.
For $r$ ordered points on an elliptic curve, the braid arrangement has rank $r-1$ in the $r$-fold product, so Pagaria's bound gives integral cohomological vanishing above $r+1$ \cite[Theorem~1.7 and \S2]{PagariaElliptic}.

\begin{proposition}\label{prop:homotopy-dimension}
  Let $M$ be a $c$-connected closed smooth $d$-manifold, where $d\geq3$ and $c\geq1$.
  For $r\geq2$, let $D_r\coloneqq rd-c-r+1$.
  Then for every abelian group $A$,
  \[
    \hdim (\Conf_r(M))\leq D_r,\qquad
    H^{D_r}(\Conf_r(M);A)\cong
    \bigl(H_{c+1}(M;\Z)\otimes A\bigr)^{\oplus(r-2)!}.
  \]
\end{proposition}

In \cite{IdrissiII} we compute the $\frakS_r$-action on this top cohomology group for $r\geq3$ with $c\geq r-2$.

\begin{proof}
  Choose an orientation and let $F_t=M\setminus\{p_1,\ldots,p_t\}$ for distinct $p_i$.
  Poincaré--Lefschetz duality for the complement of disjoint open disks \cite[Theorem~3.43]{Hatcher} identifies $H^j(F_t;A)$ with the relative homology $H_{d-j}(M,\{p_1,\ldots,p_t\};A)$.
  For one puncture this vanishes above $q=d-c-1$, and $H^q(F_1;A)\cong H_{c+1}(M;\Z)\otimes A$ by the universal coefficient theorem.
  For $t\geq2$, since $M$ is simply connected, we have $H_1(M;A)=0$, so the highest possible degree is $d-1$, where the group is the kernel of $A^t\to A$, hence $A^{t-1}$.
  The dual calculation in integral homology uses $H^1(M;\Z)=0$ and gives the same bounds, with free top groups $H^{c+1}(M;\Z)$ for $t=1$ and $\Z^{t-1}$ for $t\geq2$.
  Here $H_c(M;\Z)=0$ gives freeness for one puncture, including $q=0$ when $M$ is a homotopy sphere.

  In the Fadell--Neuwirth bundle $F_{s-1}\to\Conf_s(M)\to\Conf_{s-1}(M)$ \cite[\S II]{FadellNeuwirth}, the base is simply connected, so the Serre spectral sequences have constant coefficients.
  In top total degree the only possible term lies in the top base and fiber degrees, and no differential can enter or leave it.
  In cohomology this term is $H^d(M;H^q(F_1;A))\cong H^q(F_1;A)$ for $s=2$.
  Each subsequent step adds $d-1$ to the degree bound and multiplies the number of summands by $s-2$.
  Thus
  \begin{equation}\label{eq:dimension-bound}
    \begin{split}
      D_r&=d+(d-c-1)+(r-2)(d-1)=rd-c-r+1,\\
      H^j(\Conf_r(M);A)&=0\quad(j>D_r),\\
      H^{D_r}(\Conf_r(M);A)&\cong
      \bigl(H_{c+1}(M;\Z)\otimes A\bigr)^{\oplus(r-2)!}.
    \end{split}
  \end{equation}
  The homology spectral sequence likewise gives vanishing above $D_r$ and free integral homology in degree $D_r$ by induction on $r$.

  Since $D_r\geq3$, Wall's criterion \cite[condition $D_n$ and Theorem~E]{Wall} gives the dimension bound for the simply connected space $\Conf_r(M)$ of finite CW type (Lemma~\ref{lem:finite-free-model}).
  Nonzero $H_{c+1}(M;\Z)$ gives equality by \eqref{eq:dimension-bound} with $A=\Z$.
  Otherwise $c\leq d-2$ since $H_d(M;\Z)=\Z$, and Hurewicz gives $(c+1)$-connectivity, so the bound just proved with $c+1$ gives dimension at most $D_r-1$.
\end{proof}
\subsection{Equivariant obstruction theory}
\label{sec:obstruction}

An equivariant lift amounts to a section of a fibration over the quotient of the ordered configuration space by the group of permutations under consideration.
The dimension bound for ordered configurations also bounds the cohomology of this quotient with local coefficients.
We deduce a range in which lifts exist and describe the first possible obstruction beyond this range using coinvariants and the norm map.

Applying the equivariant deformation retract of González--González to a finite triangulation of $M$, and restricting the action to a subgroup $G\leq\frakS_r$, gives the following model.
This finite model is independent of the dimension bound in Section~\ref{sec:dimension}.

\begin{lemma}[{\cite[Theorem~1.1]{GonzalezGonzalez}}]\label{lem:finite-free-model}
  For every subgroup $G\leq\frakS_r$, the space $\Conf_r(M)$ has the $G$-equivariant homotopy type of a finite free $G$-CW complex.
\end{lemma}

The cohomological dimension bound also controls local coefficients on a finite quotient.
For a finite group $G$ and a $G$-module $V$, let $V_G\coloneqq V/\langle gv-v:g\in G,\ v\in V\rangle$ be the module of coinvariants of $V$.
The norm map of $V$ is the homomorphism
\begin{equation}\label{eq:top-norm}
  N_G:V_G\longrightarrow V,\qquad [v]\longmapsto N_Gv\coloneqq\sum_{g\in G}gv.
\end{equation}

When both a space $X$ and a module $A$ have $G$-actions, the action on $C^*(X;A)$ is $(g\phi)(c)\coloneqq g\phi(g^{-1}c)$.
In top degree, restriction to the cover has the following description.

\begin{lemma}[{\cite[Proposition~1.2 and Lemma~1.6]{BrownKahn}}]\label{lem:cochain-norm}
  Let a finite group $G$ act freely on a simply connected space $X$ of finite free $G$-CW type.
  Let $R=\Z$ or $\Z_{(p)}$ for a prime $p$, and suppose that $H^j(X;R)=0$ for $j>D$.
  For a left $R[G]$-module $A$, let $\scrA$ be its associated local system on $X/G$.
  Then $H^j(X/G;\scrA)=0$ for $j>D$, and the transfer $\tr_1^G$ induces an isomorphism
  \begin{equation}\label{eq:quotient-cohomology}
    H^D(X;A)_G\xrightarrow{\ \cong\ }H^D(X/G;\scrA).
  \end{equation}
  Under this isomorphism, restriction to $X$ is the norm map~\eqref{eq:top-norm}.
\end{lemma}

\begin{proof}
  The universal coefficient theorem, applied to the finite free cellular cochain complex over the PID $R$, gives $H^j(X;A)=0$ for $j>D$ \cite[Theorem~2.34]{DavisKirk}.
  Brown--Kahn's finite-cover theorem now gives the vanishing, the transfer isomorphism and the restriction formula for $X\to X/G$, since $X/G$ has finite CW type.
\end{proof}

For an intermediate cover, the same calculation gives the relative norm used in~\cite{IdrissiII}.

\begin{lemma}\label{lem:relative-top-norm}
  In the setting of Lemma~\ref{lem:cochain-norm}, let $H\leq G$ and $V\coloneqq H^D(X;A)$.
  Under the transfer isomorphisms with coinvariants, the restriction map $H^D(X/G; \scrA) \to H^D(X/H;\scrA)$ is
  \[
    V_G\longrightarrow V_H,\qquad
    [v]_G\longmapsto\left[\sum_{t\in H\backslash G}tv\right]_H,
  \]
  where the sum uses representatives of the cosets in $H\backslash G$.
\end{lemma}

\begin{proof}
  Grouping the lifts in the cochain transfer \cite[proof of Lemma~1.6]{BrownKahn} into $H$-orbits gives
  \[
    \res_H^G\tr_1^G(v)=\tr_1^H\left(\sum_{t\in H\backslash G}tv\right).
  \]
  Changing $t$ to $ht$ leaves its summand unchanged in $V_H$, and replacing $v$ by $gv$ permutes the cosets.
  The transfer isomorphisms of Lemma~\ref{lem:cochain-norm} therefore give the stated formula.
\end{proof}

\begin{proposition}\label{prop:equivariant-lifting}
  Let $G$, $X$, $R$ and $D$ be as in Lemma~\ref{lem:cochain-norm}.
  Let $u:E\to Z$ be an $\ell$-connected map in $\Fun(BG,\Spaces)$ with $\ell\geq2$, and let $\beta:X\to Z$ be a map in $\Fun(BG,\Spaces)$.
  A \emph{$G$-equivariant homotopy lift} of $\beta$ is a map $\tilde\beta:X\to E$ in $\Fun(BG,\Spaces)$ together with a homotopy $u\tilde\beta\simeq\beta$ in $\Fun(BG,\Spaces)$.
  Choose $x_0\in X$ and let $F\coloneqq\hofib_{\beta(x_0)}(u)$.
  If $R=\Z_{(p)}$, assume also that $\pi_jF$ is an $R$-module for every $j\geq\ell$.
  Then:
  \begin{enumerate}
    \item If $D\leq\ell$, a $G$-equivariant homotopy lift exists.
    \item If $D=\ell+1$, the only possible obstruction to such a lift is
      \begin{equation}\label{eq:equivariant-obstruction}
        o_G(\beta)\in H^{\ell+1}(X/G;\scrA)
        \cong H^{\ell+1}(X;A)_G,
        \qquad A\coloneqq\pi_\ell F,
      \end{equation}
      where $\scrA$ is the local system with fiber $A$ induced by $u$ and $\beta$, and $A$ carries the resulting monodromy action of $G\cong\pi_1(X/G,[x_0])$; thus a $G$-equivariant homotopy lift exists if and only if $o_G(\beta)=0$.
      Restriction to $X$ sends $o_G(\beta)$ to the ordinary first obstruction, that is, the first obstruction after forgetting the action, by the norm $N_G$ of~\eqref{eq:top-norm}.
      In particular, if $N_G$ vanishes on $H^{\ell+1}(X;A)$, an ordinary homotopy lift exists.
  \end{enumerate}
\end{proposition}

\begin{proof}
  Pulling a fibration replacement of $u_{hG}$ back along $\beta_{hG}$ gives a fibration over $X_{hG}\simeq X/G$ with fiber $F$ whose sections are the equivariant lifts.
  Since $\pi_1(X/G)=G$, monodromy gives the local systems $\pi_jF$ in the obstruction groups $H^{j+1}(X/G;\pi_jF)$ for $j\geq\ell$ \cite[\S7.10, Theorem~7.37]{DavisKirk}.
  By Lemma~\ref{lem:cochain-norm}, the obstruction groups vanish above $D$, and for $D=\ell+1$ the transfer isomorphism gives the stated coinvariant description of the primary obstruction group.
  By naturality the ordinary primary obstruction is the norm image of $o_G(\beta)$, and the same bound on $X$ eliminates higher ordinary obstructions.
\end{proof}
\section{Connectivity of the block map}
\label{sec:unit}

It remains to bound the connectivity of the block map $u_{r,M}$ of~\eqref{eq:block-unit}, from the configuration space to the extension target.
Both spaces map to the same matching object, so we study the induced map between their fibers.
The main calculation takes place over a disk, where meridians around the individual points allow us to describe this map explicitly in the first nonzero degree.
We then pass from the disk to the manifold.

Throughout this section, $M$ is a simply connected closed smooth $d$-manifold as in Section~\ref{sec:comparison}, unless $M=\R^d$ or an open disk is specified.
We fix $r\geq3$ and $d\geq3$.

Fix a configuration $x\in\Conf_r(M)\subseteq M^r$, and let $\bar x=p_r^{\blk}(x)\in\Conf_r^{\blk}(M)$.
The block map $u_{r,M}$ induces a map on homotopy fibers over $\bar x$.
Its source is the matching fiber $\calK_r(M)=\hofib_{\bar x}(p_r^{\blk})$, based at $x$, as in~\eqref{eq:block-fiber}.
Its target is the homotopy fiber of $T_r(M)\to\Conf_r^{\blk}(M)$, based at $u_{r,M}(x)$.

Let $\calZ_r(M)\coloneqq\Omega^\infty\bigl(\calK_r^{\st}(M)_x\bigr)$.
The map $\kappa_M$ induced by $u_{r,M}$ on homotopy fibers appears in the homotopy commutative diagram
\begin{equation}\label{eq:fibre-comparison}
  \begin{tikzcd}
    \calK_r(M)\ar[r]\ar[d,"\kappa_M"'] & \Conf_r(M)\ar[r,"p_r^{\blk}"]\ar[d,"u_{r,M}"'] & \Conf_r^{\blk}(M)\ar[d,equal]\\
    \calZ_r(M)\ar[r]\ar[d,equal] & T_r(M)\ar[r]\ar[d]\ar[dr,phantom,"\lrcorner"] & \Conf_r^{\blk}(M)\ar[d]\\
    \calZ_r(M)\ar[r] & \calQ_{M^r}\Conf_r(M)\ar[r] & \Omega^\infty_{M^r,1}\Conf_r^{\blk,\st}(M).
  \end{tikzcd}
\end{equation}
The first two rows are homotopy fiber sequences over $\bar x$, and the lower right square is the homotopy pullback~\eqref{eq:block-target}.
By the augmentation splitting after Definition~\ref{def:augmented-stabilization} and the stable fiber formula~\eqref{eq:block-stable-fiber}, the homotopy fiber in the bottom row over the stabilization of $\bar x$ is equivalent to $\calZ_r(M)$.

Let
\begin{equation}
  k_r\coloneqq(r-1)(d-2)+1,\qquad \ell_r\coloneqq k_{r+1}=k_r+d-2=r(d-2)+1.
  \label{eq:unit-degrees}
\end{equation}
The target of $\kappa_M$ is $(k_r-1)$-connected (Corollary~\ref{cor:block-thom-fiber}).
In the proof of Proposition~\ref{prop:block-connectivity}, we show that $\kappa_M$ is $\ell_r$-connected.

For the stable fiber we use the Thom spectrum of the small diagonal (Section~\ref{sec:diagonal-cofiber}).
For the unstable fiber over a disk we use the sphere cube of Rognes~\cite[\S13]{RognesRank} and Kosanović~\cite[\S3d]{Kosanovic} (Section~\ref{sec:unstable-euclidean-fiber}).
Over a disk the images of certain Whitehead products determine the map $\kappa_{\R^d}$ in degree $k_r$.
We represent these products in a diagram of meridian spheres and disks, compute their stable classes in a bar complex, and use complement duality to prove that their images form a basis (Sections~\ref{sec:meridian-spheres}--\ref{sec:bottom-disk}).
The resulting isomorphism gives $\ell_r$-connectivity over a disk, and Section~\ref{sec:block-connectivity} gives the same bound for $M$.
For $c$-connected $M$ with $c\geq2$, disk inclusion also induces an isomorphism on the degree-$\ell_r$ homotopy group of the block-map fiber (Section~\ref{sec:disk-locality}), as used in Part~II~\cite{IdrissiII}.

\subsection{The stable fiber as a Thom spectrum}
\label{sec:diagonal-cofiber}

For the stable fiber, the relevant part of the arrangement of diagonals is the small diagonal, where all the points coincide.
We express the suspension of the stable fiber over the ambient product in terms of two spectra, the Thom spectrum of the normal bundle of the small diagonal and a finite spectrum determined by the graphs in the matching diagram.
This description also gives the map on stable fibers induced by the inclusion of a disk.

Recall the poset $\Gr^{\ntc}_r$ of non-$2$-connected graphs and its complement $\Gr^{\mathrm{2c}}_r$ (Definition~\ref{def:block-graphs}).

\begin{definition}[{\cite[Section~2]{BBLSW}}]\label{def:not-2-connected}
  Let $\Delta_r$ be the simplex whose vertices are the edges of $K_r$, that is, the unordered pairs of distinct elements of $\finset{r}$.
  Let $\Delta_r^{\ntc}\subseteq\Delta_r$ be the subcomplex in which $F\subseteq E(K_r)$ is a face if and only if $(\finset{r},F) \in \Gr^{\ntc}_r$.
  We call $\Delta_r^{\ntc}$ the complex of \emph{not $2$-connected graphs}.
\end{definition}

We often use the same notation for a complex and its geometric realization.
By \cite[Theorem~3.1]{BBLSW}, there is a homotopy equivalence
\begin{equation}
  \label{eq:graph-complex-spheres}
  \Delta^{\ntc}_r \simeq \bigvee_{(r-2)!} S^{2r-5}.
\end{equation}
The relative simplicial chains of $(\Delta_r,\Delta_r^{\ntc})$ form Vassiliev's complex~\cite[Section~2]{VassilievTwoConnected}.

\begin{example}[{\cite[Section~2, Examples~1--2]{VassilievTwoConnected}}]
  For $r=3$, the complex $\Delta_3^{\ntc}$ is the boundary of a triangle with vertices indexed by $12$, $13$ and $23$.
  Indeed, every proper subset of these edges is a face, whereas the full set gives the $2$-connected graph $K_3$.
  For $r=4$, the complex has six vertices, one for each edge of $K_4$, and contains every edge and every triangular face.
  Its twelve maximal simplices are tetrahedra, corresponding to the twelve graphs on $\finset{4}$ consisting of a triangle with a pendant edge.
\end{example}

To express the stable fiber in terms of this complex, we first use duality to turn a homotopy limit into a homotopy colimit.
We can then compute the cofiber from the graphs that index the diagram.

\begin{lemma}
  \label{lem:duality-relative-cofibers}
  Let $B$ be a connected closed smooth manifold, and let $I$ be a finite poset with contractible nerve.
  Let $I^+$ be obtained from $I$ by adjoining a terminal object $*$.
  Let $A_\bullet:I^+\to\Sp_B$ be a diagram of perfect augmented spectra, and let $U_i\coloneqq\cofib(A_i\to\Sph_B)$ for $i\in I^+$.
  There is a natural equivalence
  \[
    \cofib\Bigl(\frakD_B U_*\longrightarrow
    \holim_{i\in I^{\op}}\frakD_B U_i\Bigr)
    \simeq
    \frakD_B\cofib\Bigl(\hocolim_{i\in I}A_i\longrightarrow A_*\Bigr).
  \]
\end{lemma}

\begin{proof}
  Let $A\coloneqq\hocolim_I A_i$ and $U\coloneqq\hocolim_I U_i$.
  Since the nerve of $I$ is contractible, taking homotopy colimits gives a map from the cofiber sequence $A\to\Sph_B\to U$ to $A_*\to\Sph_B\to U_*$ whose middle map is the identity.
  Taking vertical fibers gives $\fib(U\to U_*)\simeq\Sigma\fib(A\to A_*)\simeq\cofib(A\to A_*)$ by stability~\cite[Proposition~1.1.3.4]{HA}.
  All spectra here are perfect by finiteness of the poset $I$, so normalized duality takes $U$ to $\holim_{I^{\op}}\frakD_B U_i$ and this fiber to the asserted cofiber, naturally in the augmented diagram.
\end{proof}

Recall from Section~\ref{sec:graph-configurations} that for a graph $\Gamma$, $\Sub(\Gamma)$ is the poset of nonempty subsets of $E(\Gamma)$, ordered by reverse inclusion.
For a space $B$ and a diagram $X:\Sub(K_r)\to\Sp_B$, let
\[
  R_\Gamma(X)\coloneqq\hocolim_{F\in\Sub(\Gamma)}X_F
\]
for each graph $\Gamma$ on $\finset{r}$.
The inclusions $\Sub(\Gamma)\hookrightarrow\Sub(\Gamma')$ define a diagram $R(X)$ on $\Gr_r^{\op}$.

For an $\frakS_r$-space $B$, a coherent permutation action on $X:\Sub(K_r)\to\Sp_B$ consists of equivalences $X_F\simeq\sigma^*X_{\sigma F}$ for $\sigma\in\frakS_r$, natural in $F$ and satisfying the group-action identities up to coherent homotopy.

\begin{lemma}
  \label{lem:relative-graph-resolution}
  Let $r\geq3$, let $B$ be a space, and let $X:\Sub(K_r)\to\Sp_B$ be a diagram.
  Let $Z\in\Sp_B$, and let $\vartheta:X|_{\Gr_r^{\mathrm{2c}}}\simeq\operatorname{cst}_Z$ be a natural equivalence to the constant diagram at $Z$.
  Then there is an equivalence
  \[
    \cofib\Bigl(\hocolim_{\Gamma\in\Gr^{\ntc,\op}_r}R_\Gamma(X)
    \longrightarrow R_{K_r}(X)\Bigr)
    \simeq Z\otimes\Sigma^\infty(\Delta_r/\Delta_r^{\ntc}).
  \]
  The resulting equivalence is natural in $(X,\vartheta)$.
  If $X$ and $Z$ have coherent permutation actions over $B$ and $\vartheta$ respects them, this equivalence is $\frakS_r$-equivariant, with the diagonal action on the tensor product.
\end{lemma}

\begin{proof}
  To compute the homotopy colimit mapping to $R_{K_r}(X)$, consider the pairs $(\Gamma,F)$ with $\Gamma\in\Gr_r^{\ntc}$ and $\varnothing\ne F\subseteq E(\Gamma)$, ordered by inclusion in $\Gamma$ and reverse inclusion in $F$.
  Our homotopy colimit is equivalent to the iterated homotopy colimit with value $X_F$ at $(\Gamma,F)$.
  Since edge deletion preserves failure of $2$-connectivity, the projection $p:(\Gamma,F)\mapsto F$ takes values in the reverse face poset $\calF_r$ of nonempty faces of $\Delta_r^{\ntc}$.
  For $F_0\in\calF_r$, any object of $(F_0\downarrow p)$ satisfies $F\subseteq F_0$, so we have natural arrows
  \[
    (\Gamma,F)\longleftarrow(\Gamma\cap F_0,F)
    \longrightarrow(F_0,F)\longleftarrow(F_0,F_0),
  \]
  where each edge set denotes a graph on $\finset r$.
  Cofinality~\cite[Theorem~6.7]{DuggerHocolim} thus gives an equivalence from this homotopy colimit to $\hocolim_{F\in\calF_r}X_F$.

  In the simplicial replacement for $\hocolim_{\Sub(K_r)}X_F$, a chain $F_0\supseteq\cdots\supseteq F_q$ is mapped to $X_{F_0}$~\cite[Remark~4.2, formula~(4.3)]{DuggerHocolim}.
  Taking the cofiber before realization kills precisely the chains with $F_0\in\calF_r$.
  On the remaining chains $\vartheta_{F_0}$ identifies the coefficient with $Z$.
  Deleting $F_0$ induces the identity under $\vartheta$ or maps to a collapsed chain, and the other faces and degeneracies preserve the coefficient.
  Realizing gives $Z$ tensored with the suspension spectrum of the quotient of the barycentric subdivisions of $\Delta_r$ and $\Delta_r^{\ntc}$.
  The equivalence obtained by realization is natural in $(X,\vartheta)$.
  Pullback along each permutation preserves the homotopy colimits and cofibers, permutes the indexing chains and acts on their coefficients through the given coherent action on $Z$ under $\vartheta$.
  Subdivision commutes with permutations, giving the diagonal action.
\end{proof}

\begin{example}\label{ex:relative-graph-small-arities}
  For $r=3$, the complex $\Delta_3^{\ntc}$ is the boundary of the triangle $\Delta_3$, so $\Delta_3/\Delta_3^{\ntc}\cong S^2$.
  Thus the cofiber in Lemma~\ref{lem:relative-graph-resolution} is $\Sigma^2Z$.
  For $r=4$, \cite[Theorem~3.1]{BBLSW} gives $\Delta_4^{\ntc}\simeq S^3\vee S^3$.
  Since the ambient simplex is contractible, its quotient by this subcomplex is homotopy equivalent to $S^4\vee S^4$, and the cofiber is $\Sigma^4Z\vee\Sigma^4Z$.
  For $M=\R^d$, Corollary~\ref{cor:block-thom-fiber} gives the fiber equivalences $\calK_3^{\st}(\R^d)_x\simeq\Sph^{2d-3}$ and $\calK_4^{\st}(\R^d)_x\simeq\Sph^{3d-5}\vee\Sph^{3d-5}$.
  In arity three, let $V$ be the reduced real permutation representation of $\frakS_3$.
  The normal representation of the diagonal in $(\R^d)^3$ is $V^{\oplus d}$, and $\Delta_3/\partial\Delta_3\cong S^V$ equivariantly, since the edges of $K_3$ are permuted like the opposite vertices.
  Thus the infinite loop space of the suspended stable Euclidean fiber in Proposition~\ref{prop:block-thom-cofiber} is the target $\Omega^V\Omega^\infty\Sigma^\infty S^{V^{\oplus d}}$ of the obstruction map of Arone--Krushkal~\cite[Convention~2.12 and Proposition~2.13]{AroneKrushkal}, who credit the three-point square to Munson~\cite[Section~4.2, Lemma~32]{MunsonThreeFourths}.
  Example~\ref{ex:triple-bottom-map} describes the bottom generator in arity three by its image under projection to the puncture fiber, a Whitehead product.
\end{example}

For a smooth manifold $M$, let $\delta_r\colon M\to M^r$ be the small diagonal, $y\mapsto(y,\ldots,y)$, with normal bundle
\[
  \nu_r\coloneqq\delta_r^*T(M^r)/TM\cong (TM)^{\oplus(r-1)}.
\]
The isomorphism sends the class of $(v_1,\ldots,v_r)$ to $(v_1-v_r,\ldots,v_{r-1}-v_r)$.
Consider the parametrized Thom spectrum
\begin{equation*}
  \Th_{M^r}(\nu_r)\coloneqq\delta_{r,!}\Sph_M^{\nu_r}
\end{equation*}
whose fiber at $x\in M^r$ is the Thom spectrum of the pullback of $\nu_r$ to $\hofib_{x}(\delta_r)$.

The quotient $\Delta_r/\Delta_r^{\ntc}$ is equivariantly homotopy equivalent to the unreduced suspension of $\Delta_r^{\ntc}$, since the simplex contracts equivariantly to its barycenter.
Arone--Krushkal use this suspension as the source of the based mapping space in their conjecture on Euclidean configuration spaces~\cite[Definition~7.12 and Conjecture~7.14]{AroneKrushkal}.
We now combine relative complement duality with the block-closure construction and the calculation of the graph complex in \cite[Lemma~5.2 and Theorem~3.1]{BBLSW}.

\begin{proposition}
  \label{prop:block-thom-cofiber}
  Let $M$ be either a simply connected closed smooth $d$-manifold or $\R^d$.
  There is an equivalence of spectra over $M^r$, natural under diffeomorphisms and $\frakS_r$-equivariant,
  \begin{equation}
    \Sigma\calK_r^{\st}(M)\simeq
    \Th_{M^r}(\nu_r)\otimes
    D\Sigma^\infty(\Delta_r/\Delta_r^{\ntc}).
    \label{eq:block-thom-formula}
  \end{equation}
\end{proposition}

\begin{proof}
  Let $B=M^r$ and let $U_\Gamma(M)=B\setminus\delta_r(M)$ for graphs with at least one edge, with $U_\Gamma(M)=B$ for the edgeless graph.
  The inclusions $\Conf_\Gamma(M)\subseteq U_\Gamma(M)$ give a map from~\eqref{eq:block-cofiber} to the corresponding cofiber for $U_\Gamma(M)$, with matching limits over $\Gr_r^{\ntc}$ by Lemma~\ref{lem:block-graphs-homotopy-initial}.
  We first show that this map is an equivalence.

  For closed $M$, let $X_F=\Sigma^\infty_{B,+}\Delta_F$ for $\Delta_F=\bigcap_{ij\in F}\Delta_{ij}$, and let $Z=\Sigma^\infty_{B,+}\delta_r(M)$.
  The spectra $X_F$ are perfect since each $\Delta_F$ is a finite product of copies of $M$.
  Lemma~\ref{lem:diagonal-intersection-resolution} gives $\Sigma^\infty_{B,+}P_\Gamma\simeq R_\Gamma(X)$.
  By relative complement duality and Lemma~\ref{lem:duality-relative-cofibers}, the cofiber for $\Conf_\Gamma(M)$ is the normalized dual of
  \begin{equation}
    \cofib\Bigl(
      \hocolim_{\Gamma\in\Gr^{\ntc,\op}_r}
    R_\Gamma(X)\longrightarrow R_{K_r}(X)\Bigr).
    \label{eq:relative-diagonal-resolution}
  \end{equation}
  For $U_\Gamma(M)$ the same formula uses the constant diagram at $Z$, since $\Sub(\Gamma)$ has an initial object when $\Gamma$ has an edge and is empty otherwise.
  The inclusions $\delta_r(M)\hookrightarrow\Delta_F$ induce the map of relative resolutions.
  For $2$-connected $F$ these inclusions are equalities, so the map is an equivalence by Lemma~\ref{lem:relative-graph-resolution}.

  For $M=\R^d$, contract $V=(\R^d)^r$ equivariantly to the origin and let $L=\delta_r(\R^d)$.
  Simultaneous triangulation and the projection lemma~\cite[Proposition~3.1]{WZZHocolim} resolve the one-point compactification $P_\Gamma^+$ by the compactified intersections $\Delta_F^+$.
  Complement duality gives $D\Sigma^\infty_+\Conf_\Gamma(\R^d)\simeq\Sph^{-V}\otimes\Sigma^\infty(V^+/P_\Gamma^+)$ naturally in $\Gamma$.
  Cancelling the constant $\Sph^V$ terms as in Lemma~\ref{lem:duality-relative-cofibers} gives the same map of relative resolutions, with $X_F=\Sigma^\infty\Delta_F^+$ and $Z=\Sigma^\infty L^+$, tensored with $\Sph^{-V}$.
  The inclusions $L^+\hookrightarrow\Delta_F^+$ are equalities for $2$-connected $F$, so Lemma~\ref{lem:relative-graph-resolution} again applies.
  The complements have finite CW type, so duality detects the equivalence.

  In both cases, let $C_M=\cofib(\Sigma^\infty_{B,+}(B\setminus\delta_r(M))\to\Sph_B)$.
  For $U_\Gamma(M)$ the relative cofibers are constant at $C_M$ on nonempty graphs and zero at the terminal edgeless graph, so the diagram is right Kan extended from the nonempty graphs.
  Since the full matching poset has contractible nerve, the cofiber in~\eqref{eq:block-cofiber} for $U_\Gamma(M)$ is the fiber of the map from $C_M$ to that limit.
  This map assigns constant functions, and the nonempty matching graphs form the reverse face poset of $\Delta_r^{\ntc}$.
  Since $\Delta_r$ is contractible, the fiber is the cotensor of $C_M$ by the finite spectrum $\Sigma^\infty(\Delta_r/\Delta_r^{\ntc})$, hence is $C_M\otimes D\Sigma^\infty(\Delta_r/\Delta_r^{\ntc})$.
  Excision in a tubular neighborhood of $\delta_r(M)$ gives $C_M\simeq\delta_{r,!}\Sph_M^{\nu_r}$ by contracting the neighborhood radially to the diagonal in the map to $B$.
  Exponential maps for product metrics give permutation-invariant tubular neighborhoods and commute with diffeomorphisms that transport the metric.
  The space of metrics is contractible, and admissible radii have common shrinkings, so the excision equivalence respects diffeomorphisms and coordinate permutations.
\end{proof}

\begin{corollary}
  \label{cor:block-thom-fiber}
  Let $M$ be either a simply connected closed smooth $d$-manifold or $\R^d$.
  For every $x=(x_1,\ldots,x_r)\in M^r$, there exists an equivalence of spectra
  \begin{equation}
    \bigl(\Sigma\calK_r^{\st}(M)\bigr)_{x}\simeq
    \bigvee_{(r-2)!}\Sigma^{k_r+1}\Sigma^\infty_+(\Omega_{x_r}M)^{r-1}.
    \label{eq:block-thom-fiber}
  \end{equation}
\end{corollary}

\begin{figure}[htbp]
  \centering
  \begin{tikzpicture}[font=\small,baseline=(y)]
  \filldraw[fill=black!2,draw=black!20,line width=.6pt]
  (-2.85,-1.05)
  .. controls (-3.15,.1) and (-2.8,1.7) .. (-1.35,1.95)
  .. controls (-.25,2.2) and (2.4,2.05) .. (2.6,.85)
  .. controls (2.95,-.4) and (2.3,-1.8) .. (.9,-1.9)
  .. controls (-.7,-2.1) and (-2.5,-1.95) .. cycle;
  \node[text=figgray] at (-2.4,.85) {$M$};
  \coordinate (y) at (-.1,-.1);
  \coordinate (x1) at (-1.65,1.15);
  \coordinate (x2) at (1.45,1.2);
  \coordinate (x3) at (.95,-1.3);
  \draw[diagram arrow,draw=figblue] (y)
  .. controls (-1.15,-.05) and (-1.35,.55) .. (x1)
  node[pos=.52,above right,inner sep=3pt] {$\gamma_1$};
  \draw[diagram arrow,draw=figred] (y)
  .. controls (.35,.55) and (.6,1.2) .. (x2)
  node[pos=.53,above left,inner sep=2pt] {$\gamma_2$};
  \draw[diagram arrow,draw=figgray] (y)
  .. controls (.15,-.7) and (.7,-.65) .. (x3)
  node[pos=.57,right,inner sep=3pt] {$\gamma_3$};
  \draw[diagram arrow,draw=figblue,densely dashed] (x3)
  .. controls (-1.35,-1.9) and (-2.55,-.3) .. (x1)
  node[pos=.55,left,inner sep=3pt] {$\eta_1$};
  \draw[diagram arrow,draw=figred,densely dashed] (x3)
  .. controls (2.25,-.8) and (2.2,.65) .. (x2)
  node[pos=.53,right,inner sep=3pt] {$\eta_2$};
  \foreach \p in {y,x1,x2,x3}
  \node[diagram vertex] at (\p) {};
  \node[below left,inner sep=3pt] at (y) {$y$};
  \node[above,inner sep=4pt] at (x1) {$x_1$};
  \node[above,inner sep=4pt] at (x2) {$x_2$};
  \node[below,inner sep=4pt] at (x3) {$x_3$};
  \node at (0,-2.35) {$\hofib_x(\delta_3)$};
\end{tikzpicture}
$\longrightarrow$
\begin{tikzpicture}[font=\small,baseline=(base)]
  \coordinate (base) at (6.75,.05);
  \draw[diagram edge,draw=figblue] (base)
  .. controls (6.85,1.0) and (6.05,1.65) .. (5.6,1.3);
  \draw[diagram arrow,draw=figblue] (5.6,1.3)
  .. controls (5.15,1.05) and (4.95,.45) .. (5.25,.05);
  \draw[diagram edge,draw=figblue] (5.25,.05)
  .. controls (5.55,-.4) and (6.2,-.5) .. (base);
  \draw[diagram edge,draw=figred] (base)
  .. controls (6.65,1.0) and (7.45,1.65) .. (7.9,1.3);
  \draw[diagram arrow,draw=figred] (7.9,1.3)
  .. controls (8.35,1.05) and (8.55,.45) .. (8.25,.05);
  \draw[diagram edge,draw=figred] (8.25,.05)
  .. controls (7.95,-.4) and (7.3,-.5) .. (base);
  \node[diagram vertex] at (base) {};
  \node[below,inner sep=4pt] at (base) {$x_3$};
  \node[text=figblue] at (6.75,-1.05)
  {$\gamma_3^{-1}*\gamma_1*\eta_1^{-1}$};
  \node[text=figred] at (6.75,-1.6)
  {$\gamma_3^{-1}*\gamma_2*\eta_2^{-1}$};
  \node at (6.75,-2.35) {$(\Omega_{x_3}M)^2$};
\end{tikzpicture}
  \caption{The path-space equivalence $\hofib_x(\delta_r) \simeq (\Omega_{x_r}M)^{r-1}$ for $r=3$.}
  \label{fig:diagonal-paths}
\end{figure}
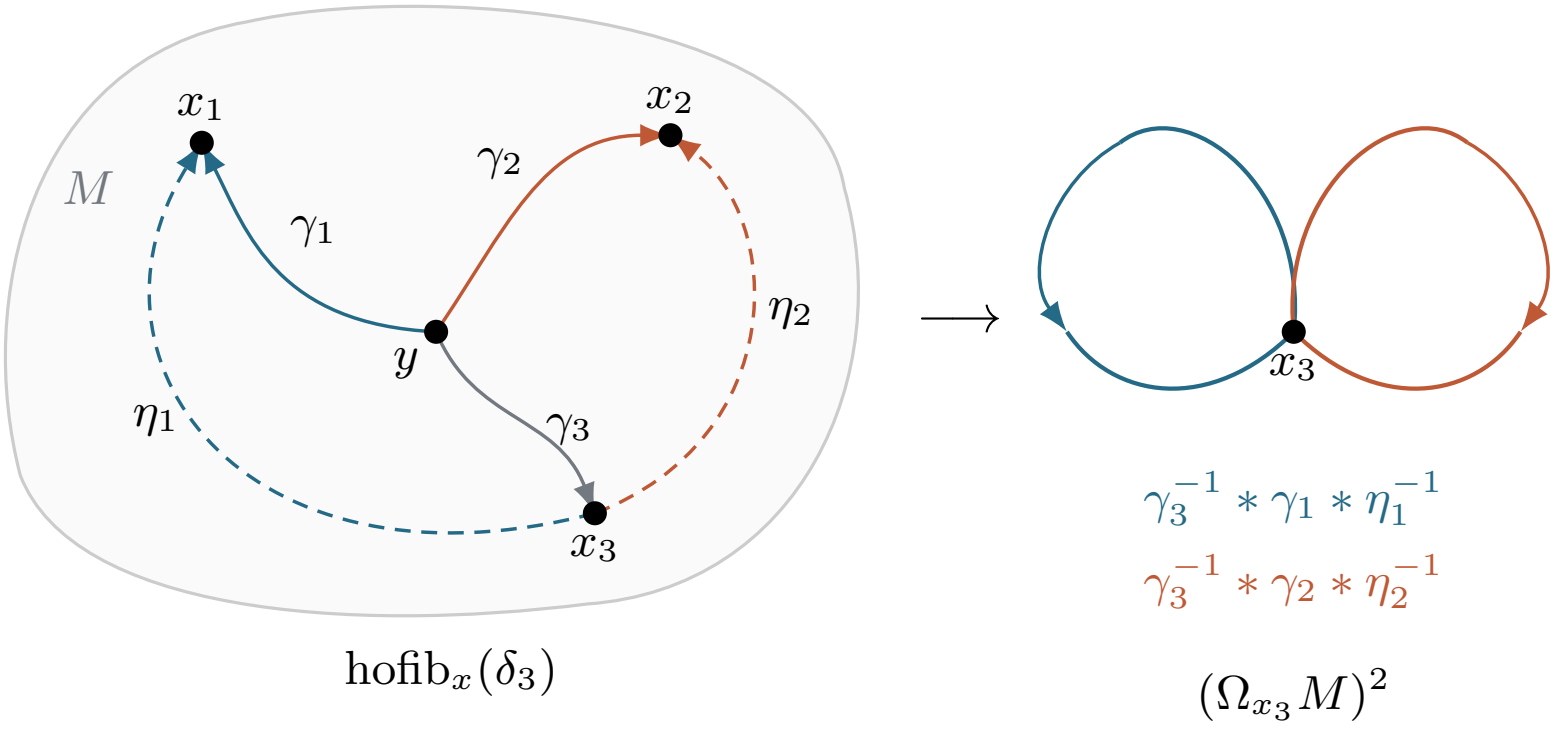

\begin{proof}
  A point of $F_x=\hofib_x(\delta_r)$ consists of $y\in M$ and paths $\gamma_i:y\to x_i$.
  The homotopy $(y,\gamma,t)\mapsto\gamma_r(t)$ deforms the projection to $M$ to the constant map at $x_r$.
  A frame at $x_r$ therefore trivializes the pulled-back normal bundle over $F_x$, so the fiber of the Thom factor in Proposition~\ref{prop:block-thom-cofiber} is equivalent to $\Sigma^{(r-1)d}\Sigma^\infty_+ F_x$.
  Choose paths $\eta_i:x_r\to x_i$ for $i<r$ and concatenate from left to right to obtain the equivalence
  \[
    F_x\longrightarrow(\Omega_{x_r}M)^{r-1},\qquad
    (y,\gamma)\longmapsto
    (\gamma_r^{-1}*\gamma_i*\eta_i^{-1})_{i<r}.
  \]
  Its homotopy inverse sends $(\ell_i)_{i<r}$ to $y=x_r$, constant $\gamma_r$ and $\gamma_i=\ell_i*\eta_i$ (Figure~\ref{fig:diagonal-paths}).
  By~\eqref{eq:graph-complex-spheres}, the dual graph factor is a wedge of $(r-2)!$ copies of $\Sph^{-(2r-4)}$.
  Tensoring gives~\eqref{eq:block-thom-fiber} since $(r-1)d-(2r-4)=k_r+1$.
\end{proof}

Since $\Omega_{x_r}M$ is connected, the first nonzero homotopy group of $(\Sigma\calK_r^{\st}(M))_x$ is $\Z^{(r-2)!}$ in degree $k_r+1$.
For $M=\R^d$, the loop space is contractible, so
\begin{equation}
  \Sigma\calK_r^{\st}(\R^d)\simeq(\Sigma\calK_r^{\st}(\R^d))_x\simeq\bigvee_{(r-2)!}\Sph^{k_r+1}.
  \label{eq:Rd-fiber}
\end{equation}

\begin{lemma}\label{lem:block-thom-disk-inclusion}
  Let $M$ be as in Corollary~\ref{cor:block-thom-fiber}, let $D\hookrightarrow M$ be an oriented open disk inclusion, and let $x\in D^r$.
  Under~\eqref{eq:block-thom-formula}, the map over $D^r$ induced by disk inclusion is the Thom map for the inclusion of small diagonals, tensored with the identity on the dual graph factor.
  The equivalences~\eqref{eq:block-thom-fiber} for $D$ and $M$ can be chosen so that the map $(\Sigma\calK_r^{\st}(D))_x\to(\Sigma\calK_r^{\st}(M))_x$ induced by the inclusion is, on each summand, induced by $(\Omega_{x_r}D)^{r-1}\hookrightarrow(\Omega_{x_r}M)^{r-1}$.
\end{lemma}

\begin{proof}
  Disk inclusion commutes with $\Conf_\Gamma(N)\subseteq U_\Gamma(N)$ for $N=D,M$ in the proof of Proposition~\ref{prop:block-thom-cofiber}.
  For the $U_\Gamma$ diagrams the induced map of matching cofibers is the identity on the dual graph factor tensored with the map of relative cofibers for $(D^r,D^r\setminus\delta_r(D))\hookrightarrow(M^r,M^r\setminus\delta_r(M))$.
  Choose the tubular neighborhood over $\delta_r(D)$ by shrinking the one for $M$ inside $D^r$.
  Normal excision then gives the stated Thom map.
  In the path model of Corollary~\ref{cor:block-thom-fiber}, this map views paths in $D$ as paths in $M$ and uses the restriction isomorphism of normal bundles.
  We use the same paths $\eta_i$ in $D$, the same frame at $x_r$ and the same splitting of the dual graph factor for the disk and the manifold.
  On each summand the map is then induced by the inclusion of loop spaces.
\end{proof}
\subsection{The unstable Euclidean fiber}
\label{sec:unstable-euclidean-fiber}

In Euclidean space we can study the unstable fiber by fixing all but one of the points and varying which of the fixed points the remaining point must avoid.
A small sphere around each puncture gives a meridian.
We recall a basis for the first nonzero homotopy group given by iterated Whitehead products in which each meridian occurs once.

We begin with a connectivity bound valid for any connected smooth manifold without boundary.
By Lemma~\ref{lem:matching-fibre}, $\Conf_r^{\blk}(M)\simeq\Conf_r^{\sub}(M)$.
Taking the fiber over the restrictions of $x$ gives $\calK_r(M)\simeq\tfib_S\Conf_S(M)$.
We can therefore apply the connectivity bound of Klein--Williams for $p_r^{\sub}$ to $p_r^{\blk}$; see also Guès~\cite[Proposition~3.1]{Gues} and, for $\R^d$, Arone--Krushkal~\cite[Proposition~7.10]{AroneKrushkal}.

\begin{lemma}[{\cite[Lemma~7.1]{KW}}]\label{lem:matching-connectivity}
  Let $M$ be a connected smooth $d$-manifold without boundary.
  The map $p_r^{\blk}:\Conf_r(M)\to\Conf_r^{\blk}(M)$ is $k_r$-connected, and $\calK_r(M)$ is $(k_r-1)$-connected.
\end{lemma}

\begin{definition}[{\cite[Definition~13.4]{RognesRank}, \cite[equation~(3.3)]{Kosanovic}}]\label{def:cube-collapse-diagram}
  Let $S^{d-1}_1,\ldots,S^{d-1}_{r-1}$ be copies of the standard oriented based $(d-1)$-sphere.
  Let the \emph{sphere cube} $W_\bullet$ have vertices
  \[
    W_T\coloneqq\bigvee_{i\in T}S^{d-1}_i,
    \qquad T\subseteq\finset{r-1},
  \]
  where $W_\varnothing\coloneqq*$ and each map $c_i:W_T\to W_{T\setminus\{i\}}$ collapses $S^{d-1}_i$ and fixes the other summands.
\end{definition}

The total fiber $\tfib W_\bullet$ is the homotopy cross-effect $\operatorname{cr}^{h}_{r-1}(\mathrm{Id})(S^{d-1},\ldots,S^{d-1})$~\cite[\S5a(i)]{Kosanovic}.

\begin{lemma}
  \label{lem:meridian-cube-identification}
  There is a homotopy equivalence $\calK_r(\R^d)\simeq\tfib W_\bullet$, with the sphere summands at the full vertex corresponding to the boundary-oriented meridians of the punctures.
\end{lemma}

\begin{figure}[htbp]
  \centering
  \begingroup
\newcommand{\intermediate}[1]{%
  \ifnum#1=1
  \fill[figred!20] (1.15,.45) circle (.65);
  \fi
  \draw[tether] (0,-1) to[out=155,in=-90] (-1.15,-.2);
  \draw[tether] (0,-1) to[out=25,in=-90] (1.15,-.2);
  \draw[circleone] (-1.15,.45) circle (.65);
  \draw[circletwo] (1.15,.45) circle (.65);
  \draw[circleone,-{Latex[length=2mm]}]
  (-.587,.775) arc[start angle=30,end angle=90,radius=.65];
  \ifnum#1=0
  \draw[circletwo,-{Latex[length=2mm]}]
  (1.713,.775) arc[start angle=30,end angle=90,radius=.65];
  \node[text=figred] at (1.15,1.43) {$S^1_2$};
  \else
  \fill[figred] (1.15,.45) circle (.035);
  \node[text=figred,below] at (1.15,.4) {$x_2$};
  \node[text=figred] at (1.15,1.43) {filled disk};
  \fi
  \node[text=figblue] at (-1.15,1.43) {$S^1_1$};
  \fill (0,-1) circle (.05);
  \node[below] at (0,-1.08) {$x_3$};
}

\newcommand{\wedgepair}{%
  \draw[circleone] (-.72,0) circle (.72);
  \draw[circletwo] (.72,0) circle (.72);
  \draw[circleone,-{Latex[length=2mm]}]
  (-.096,.36) arc[start angle=30,end angle=90,radius=.72];
  \draw[circletwo,-{Latex[length=2mm]}]
  (1.344,.36) arc[start angle=30,end angle=90,radius=.72];
  \node[text=figblue,above] at (-.72,.95) {$S^1_1$};
  \node[text=figred,above] at (.72,.95) {$S^1_2$};
  \fill (0,0) circle (.05);
  \node[below] at (0,-1.02) {$*$};
}
  \begin{tikzpicture}[font=\small]
  \begin{scope}[shift={(1.5,0)},scale=.65]
    \filldraw[fill=black!3,draw=black!20,rounded corners=3pt]
    (-2,-1.65) rectangle (2,1.8);
    \draw[figblue,line width=.8pt] (-1.22,.38)--(-1.08,.52)
    (-1.22,.52)--(-1.08,.38);
    \draw[figred,line width=.8pt] (1.08,.38)--(1.22,.52)
    (1.08,.52)--(1.22,.38);
    \node[above,text=figblue] at (-1.15,.6) {$x_1$};
    \node[above,text=figred] at (1.15,.6) {$x_2$};
    \fill (0,-1) circle (.05);
    \node[below] at (0,-1.08) {$x_3$};
  \end{scope}
  \begin{scope}[shift={(5.8,0)},scale=.65]
    \intermediate{0}
  \end{scope}
  \begin{scope}[shift={(9.9,0)},scale=.65]
    \wedgepair
  \end{scope}
  \draw[->] (4.45,0)--(3.05,0)
  node[midway,above=3pt,font=\scriptsize] {inclusion}
  node[midway,below=3pt] {$\simeq$};
  \draw[->] (7.15,0)--(8.7,0)
  node[midway,above=3pt,font=\scriptsize] {quotient}
  node[midway,below=3pt] {$\simeq$};
\end{tikzpicture}
  \endgroup
  \caption{The zigzag $\Punct_{\finset{2}}(\R^2,x)\gets A_{\finset{2}}\to W_{\finset{2}}$ for $d=2$ and $r=3$.}
  \label{fig:meridian-cube-zigzag}
\end{figure}
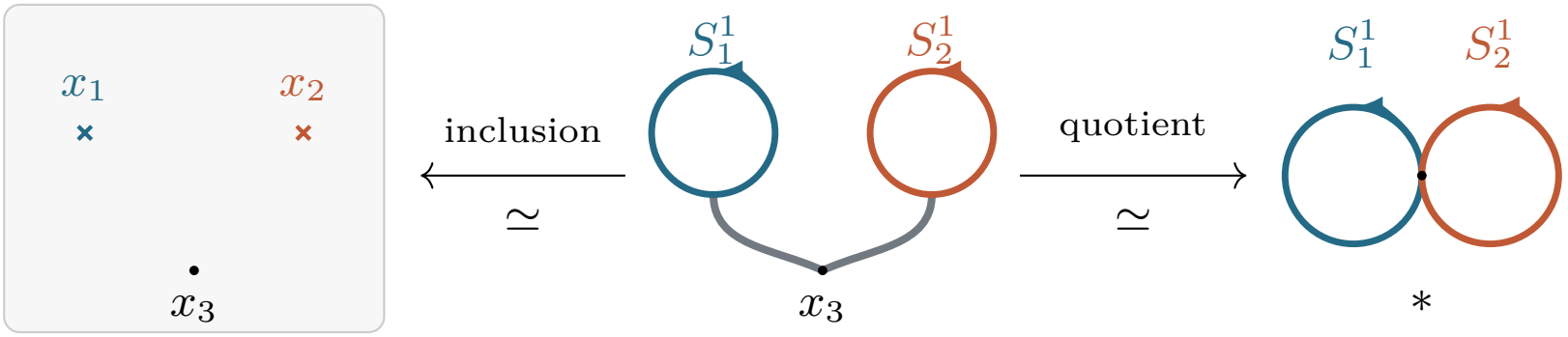

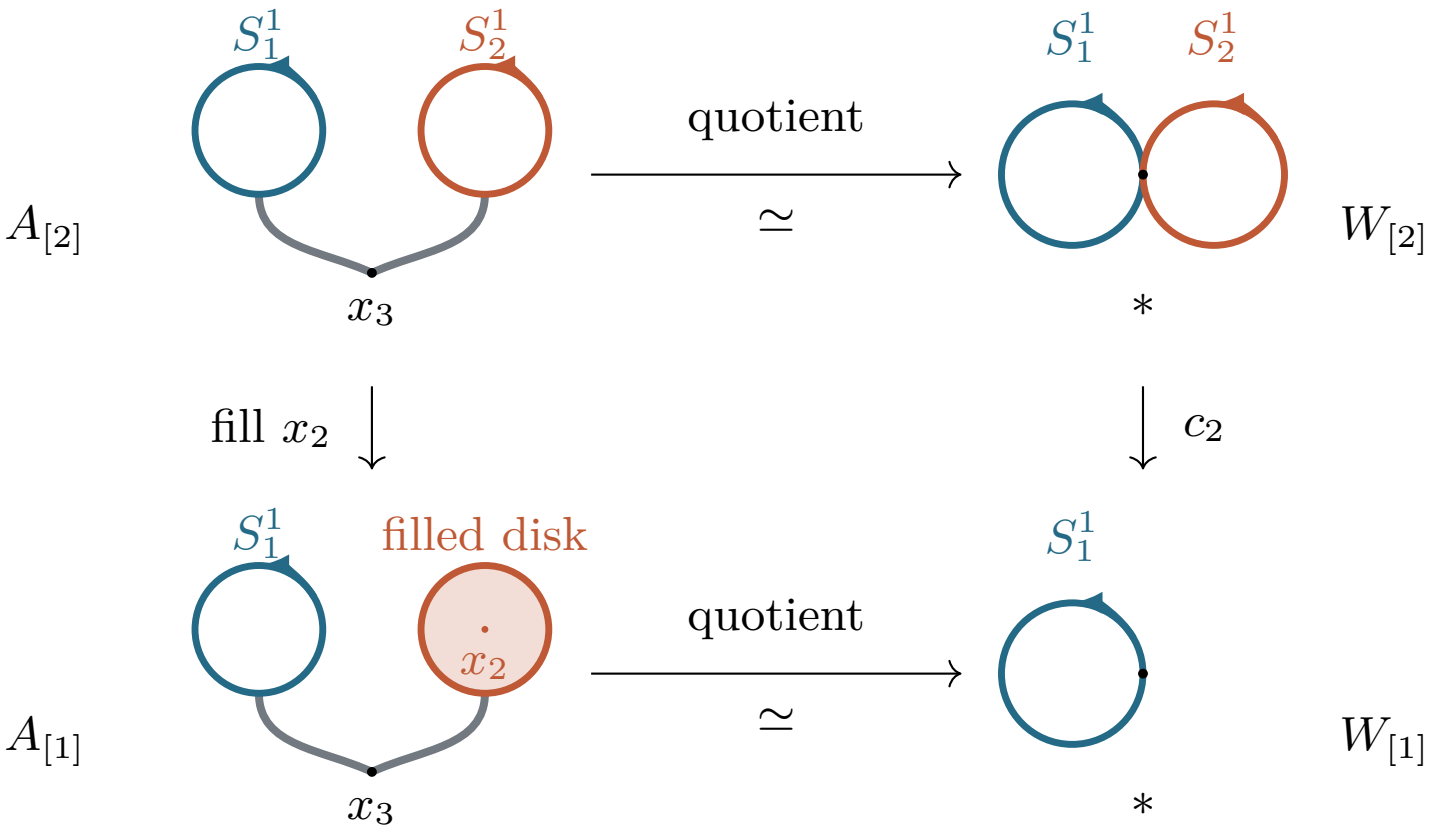
\begin{figure}[htbp]
  \centering
  \begingroup
\newcommand{\intermediate}[1]{%
  \ifnum#1=1
  \fill[figred!20] (1.15,.45) circle (.65);
  \fi
  \draw[tether] (0,-1) to[out=155,in=-90] (-1.15,-.2);
  \draw[tether] (0,-1) to[out=25,in=-90] (1.15,-.2);
  \draw[circleone] (-1.15,.45) circle (.65);
  \draw[circletwo] (1.15,.45) circle (.65);
  \draw[circleone,-{Latex[length=2mm]}]
  (-.587,.775) arc[start angle=30,end angle=90,radius=.65];
  \ifnum#1=0
  \draw[circletwo,-{Latex[length=2mm]}]
  (1.713,.775) arc[start angle=30,end angle=90,radius=.65];
  \node[text=figred] at (1.15,1.43) {$S^1_2$};
  \else
  \fill[figred] (1.15,.45) circle (.035);
  \node[text=figred,below] at (1.15,.4) {$x_2$};
  \node[text=figred] at (1.15,1.43) {filled disk};
  \fi
  \node[text=figblue] at (-1.15,1.43) {$S^1_1$};
  \fill (0,-1) circle (.05);
  \node[below] at (0,-1.08) {$x_3$};
}

\newcommand{\wedgepair}{%
  \draw[circleone] (-.72,0) circle (.72);
  \draw[circletwo] (.72,0) circle (.72);
  \draw[circleone,-{Latex[length=2mm]}]
  (-.096,.36) arc[start angle=30,end angle=90,radius=.72];
  \draw[circletwo,-{Latex[length=2mm]}]
  (1.344,.36) arc[start angle=30,end angle=90,radius=.72];
  \node[text=figblue,above] at (-.72,.95) {$S^1_1$};
  \node[text=figred,above] at (.72,.95) {$S^1_2$};
  \fill (0,0) circle (.05);
  \node[below] at (0,-1.02) {$*$};
}
  \begin{tikzpicture}[font=\small]
  \begin{scope}[shift={(1.5,1.7)},scale=.65]
    \intermediate{0}
  \end{scope}
  \node at (-.66,1.33) {$A_{\finset{2}}$};
  \begin{scope}[shift={(6.6,1.7)},scale=.65]
    \wedgepair
  \end{scope}
  \node at (8.2,1.33) {$W_{\finset{2}}$};
  \begin{scope}[shift={(1.5,-1.6)},scale=.65]
    \intermediate{1}
  \end{scope}
  \node at (-.66,-2.05) {$A_{\finset{1}}$};
  \begin{scope}[shift={(6.6,-1.6)},scale=.65]
    \draw[circleone] (-.72,0) circle (.72);
    \draw[circleone,-{Latex[length=2mm]}]
    (-.096,.36) arc[start angle=30,end angle=90,radius=.72];
    \node[text=figblue,above] at (-.72,.95) {$S^1_1$};
    \fill (0,0) circle (.05);
    \node[below] at (0,-1.02) {$*$};
  \end{scope}
  \node at (8.2,-2.05) {$W_{\finset{1}}$};
  \draw[->] (2.95,1.7)--(5.4,1.7)
  node[midway,above=3pt] {quotient}
  node[midway,below=3pt] {$\simeq$};
  \draw[->] (2.95,-1.6)--(5.4,-1.6)
  node[midway,above=3pt] {quotient}
  node[midway,below=3pt] {$\simeq$};
  \draw[->] (1.5,.3)--(1.5,-.25)
  node[midway,left=4pt] {fill $x_2$};
  \draw[->] (6.6,.3)--(6.6,-.25)
  node[midway,right=4pt] {$c_2$};
\end{tikzpicture}
  \endgroup
  \caption{Filling $x_2$ becomes the collapse $c_2$ of $S^1_2$ after the arcs and the filled disk are collapsed.}
  \label{fig:meridian-cube-square}
\end{figure}

\begin{proof}
  Apply the disk construction of Goodwillie--Weiss~\cite[proof of Corollary~5.3]{GoodwillieWeiss} to $\Punct_\bullet(\R^d,x)$, including $d=3$ as in~\cite[Lemma~4.14]{KosanovicGrope}.
  Join disjoint closed balls $B_i$ about $x_i$, $i<r$, to $x_r$ by arcs disjoint except at $x_r$ and otherwise outside the balls.
  Let $A_T$ be the union of these arcs, $\partial B_i$ for $i\in T$ and $B_i$ for $i\notin T$.
  Inclusion and collapse of the arcs and filled balls give the natural equivalences
  \[
    \Punct_T(\R^d,x)\longleftarrow A_T\longrightarrow W_T
  \]
  of Figures~\ref{fig:meridian-cube-zigzag} and~\ref{fig:meridian-cube-square}.
  Here $\partial B_i$ has its boundary orientation, and filling the puncture at $x_i$ induces $c_i$.
\end{proof}

By Rognes's calculation of the total fiber of $W_\bullet$, denoted $T_{r-1}(S^{d-1},\id)$ in~\cite[p.~838, following Lemma~13.5]{RognesRank}, projection to $W_{\finset{r-1}}$ induces an isomorphism for $q\geq2$,
\begin{equation}
  \pi_q\calK_r(\R^d)\xrightarrow{\ \cong\ }
  \bigcap_{i=1}^{r-1}\ker\left(
    \pi_q W_{\finset{r-1}}\xrightarrow{(c_i)_*}
  \pi_q W_{\finset{r-1}\setminus\{i\}}\right).
  \label{eq:euclidean-deletion-kernel}
\end{equation}
This intersection is the classical cross-effect $\operatorname{cr}_{r-1}(\pi_q)(S^{d-1},\ldots,S^{d-1})$~\cite[\S2, Proposition~2.9]{DjamentVespa}, also called the reduced homotopy group~\cite[equation~(14)]{KoschorkeMilnor}.

Hilton's theorem~\cite[Theorem~A]{Hilton} decomposes $\pi_q W_{\finset{r-1}} = \pi_q\bigl(\bigvee^{r-1}S^{d-1}\bigr)$ as a direct sum of homotopy groups of spheres.
The summands are indexed by the \emph{basic products}, certain iterated Whitehead products of the meridian inclusions.
A product is \emph{multilinear} if each meridian occurs exactly once.
Let $\Lie(n)$ be the arity-$n$ term of the Lie operad, the multilinear part of the free Lie ring on $n$ generators~\cite[Definition~13.6]{RognesRank}, and let $\sgn$ be the sign character.
For $\sigma\in\frakS_{r-2}$, let
\[
  w_\sigma(a_1,\ldots,a_{r-1})\coloneqq
  [a_{\sigma(1)},[a_{\sigma(2)},\ldots,[a_{\sigma(r-2)},a_{r-1}]\ldots]]
\]
be the right-nested bracket ending in $a_{r-1}$~\cite[equation~(2.2)]{Kosanovic}.
For the groups below degree $\ell_r$, see also Koschorke's generalized Hopf invariants~\cite[Theorem~3.1]{KoschorkeMilnor} and~\cite[\S4.4, equation~(4.12)]{KomendarczykKoytcheffVolic}.

\begin{proposition}[{\cite[Lemma~13.8]{RognesRank}, \cite[equation~(3.7) and Corollary~4.6]{Kosanovic}}]
  \label{prop:euclidean-hilton-decomposition}
  Composition with each of the $(r-2)!$ multilinear basic products in $W_{\finset{r-1}}$ takes values in the intersection of the deletion kernels.
  Summing these maps and composing with the inverse of \eqref{eq:euclidean-deletion-kernel}, we obtain an isomorphism
  \[
    \bigoplus_{(r-2)!}\pi_q(S^{k_r})
    \xrightarrow{\ \cong\ }\pi_q\calK_r(\R^d),
    \qquad 2\leq q<\ell_r.
  \]
  In degree $q=k_r<\ell_r$, the products $w_\sigma$ of the meridians form a basis giving the $\frakS_{r-1}$-module isomorphism $\pi_{k_r}\calK_r(\R^d)\cong\Lie(r-1)\otimes\sgn^{d-2}$ for the action permuting the first $r-1$ points.
  In degree $\ell_r$, the multilinear summands have a free abelian complement with basis the basic products in which one generator occurs twice and every other generator occurs once.
\end{proposition}

\begin{proof}
  By Lemma~\ref{lem:meridian-cube-identification}, \cite[equation~(3.7)]{Kosanovic} decomposes $\Omega\calK_r(\R^d)$ into factors indexed by the basic products involving every meridian.
  A basic product with $m$ meridian occurrences, counting repetitions, indexes a factor $\Omega S^{m(d-2)+1}$ in this splitting.
  Since all $r-1$ meridians occur, the first two sphere dimensions are $k_r$ for $m=r-1$ and $\ell_r$ for $m=r$.
  Realize $\tau\in\frakS_{r-1}$ by an ambient isotopy fixing $x_r$ and moving each puncture $x_i$ to $x_{\tau(i)}$.
  The endpoint map preserves orientation, so it sends the meridian class of $x_i$ to that of $x_{\tau(i)}$.
  By naturality of Whitehead products, $\tau$ acts on multilinear brackets by this substitution, giving the action of~\cite[Corollary~4.6]{Kosanovic}.
\end{proof}

On these groups, the external Samelson bracket for $W_\bullet$ on disjoint sets of inputs corresponds to grafting their Lie trees~\cite[Theorem~C and Remark~4.8]{Kosanovic}.
Since $\ell_r\leq2k_r-2$, the stabilization map induces an isomorphism $\pi_q(S^{k_r})\cong\pi_q(\Sph^{k_r})$ on each of the $(r-2)!$ multilinear summands for $2\leq q<\ell_r$, by Freudenthal's theorem~\cite[Corollary~4.24]{Hatcher}.
Thus Proposition~\ref{prop:euclidean-hilton-decomposition} and Corollary~\ref{cor:block-thom-fiber} give isomorphic homotopy groups for the unstable and stable Euclidean fibers in this range.

\subsubsection{Polynomial functors and FI-homology}

As noted by Kupers--Miller~\cite[\S5.3.2, Example~5.11]{KupersMiller}, Hilton's theorem shows that, in each fixed degree at least two, the homotopy groups of Euclidean configuration spaces form a finitely generated FI-module over $\Z$.
Fix $q\geq2$ and let $D=\lfloor(q-1)/(d-2)\rfloor$.
For $D+1$ finite wedges of $S^{d-1}$, each word in~\cite[equation~(3.7)]{Kosanovic} uses every input, so its factor is the loop space of a wedge of spheres of dimension at least $(D+1)(d-2)+1>q$.
Thus the $(D+1)$st cross-effect of $\pi_q$ vanishes, and $\pi_q$ is polynomial of degree at most $D$ in the sense of~\cite[Proposition~2.3]{DjamentVespa}.
By Hurewicz, reduced homology in degree $d-1$ gives an equivalence from the based homotopy category of these wedges to the category of finitely generated free abelian groups.
We may thus read the same polynomial degree bound in the homotopy category.

Let $\FI^\sharp$ be the category of finite sets and partial injections~\cite[Definition~4.1.1]{ChurchEllenbergFarb}.
Let $V_q(S)=\pi_q(\bigvee_{s\in S}S^{d-1})$ and $C_q(S)=\pi_q\Conf_S(\R^d)$.
These are $\FI^\sharp$-modules, that is, functors to abelian groups.
For $V_q$, partial injections act by including and collapsing sphere summands.
For $C_q$, they act by adding points near infinity and forgetting points~\cite[Proposition~6.4.2]{ChurchEllenbergFarb}.
The $\FI^\sharp$ classification~\cite[Theorem~4.1.5]{ChurchEllenbergFarb} identifies degree-zero FI-homology with the intersection of deletion kernels.
The last forgetful fibration and its restrictions after other deletions split, so on $\pi_q$ the fiber inclusions induce isomorphisms onto the last deletion kernels.
The remaining deletions act there by sphere collapses (Lemmas~\ref{lem:puncture-reduction} and~\ref{lem:meridian-cube-identification}), so~\eqref{eq:euclidean-deletion-kernel} gives
\[
  H_0^{\FI}(V_q)(\finset{r-1})
  \cong\pi_q\calK_r(\R^d)
  \cong H_0^{\FI}(C_q)(\finset r).
\]
Pirashvili proved the related cross-effect equivalence for finite pointed sets~\cite[Theorem~3.1]{Pirashvili}.
\subsection{Whitehead products of meridians in graph configuration spaces}
\label{sec:meridian-spheres}

To compute $\kappa_{\R^d}$ on the first nonzero homotopy group of the unstable fiber, we need representatives of a basis that are compatible with edge deletion.
We construct them by lifting iterated Whitehead products of the meridians to the matching fiber of a diagram of spheres and disks inside the graph configuration spaces.

Commutators of meridians also occur in the study of Brunnian string links, where deleting any component gives a link trivial up to link homotopy~\cite[\S2]{CohenKomendarczykShonkwiler}, and in generalized Milnor invariants~\cites[\S3]{KoschorkeMilnor}[\S4.4]{KomendarczykKoytcheffVolic}.

\begin{figure}[htbp]
  \centering
  \begingroup
  \definecolor{meridianfirst}{HTML}{246A86}
\definecolor{meridiansecond}{HTML}{BF5935}

\newcommand{\meridiangraph}[1]{%
  \ifnum#1=2\else
  \draw[black!60] (-.5,.45)--(.5,.45);
  \fi
  \ifnum#1=1\else
  \draw[black!60] (-.5,.45)--(0,-.45);
  \fi
  \draw[black!60] (.5,.45)--(0,-.45);
  \fill[meridianfirst] (-.5,.45) circle (.045);
  \fill[meridiansecond] (.5,.45) circle (.045);
  \fill (0,-.45) circle (.045);
  \node[above left,text=meridianfirst] at (-.5,.45) {$1$};
  \node[above right,text=meridiansecond] at (.5,.45) {$2$};
  \node[below] at (0,-.45) {$3$};
}

\newcommand{\meridianplane}[3]{%
  \ifnum#1>0
  \ifnum#1=2
  \fill[meridianfirst!15] (-.25,0) circle (.75);
  \fi
  \draw[meridianfirst,line width=1pt] (-.25,0) circle (.75);
  \filldraw[draw=meridianfirst,fill=white] (-1,0) circle (.035);
  \node[left,text=meridianfirst] at (-1,-.06) {$u_1$};
  \ifnum#3=0
  \ifnum#1=2
  \coordinate (movingone) at (-.3,.3);
  \else
  \coordinate (movingone) at ({-.25+.75*cos(115)},{.75*sin(115)});
  \fi
  \fill[meridianfirst] (movingone) circle (.045);
  \node[above left,inner sep=2pt,text=meridianfirst] at (movingone) {$y_1$};
  \fi
  \else
  \fill[meridianfirst] (-1,0) circle (.045);
  \node[below,text=meridianfirst] at (-1,-.06) {$y_1=u_1$};
  \fi
  \ifnum#2=1
  \draw[meridiansecond,line width=1pt] (.25,0) circle (.75);
  \filldraw[draw=meridiansecond,fill=white] (1,0) circle (.035);
  \node[right,text=meridiansecond] at (1,-.06) {$u_2$};
  \ifnum#3=0
  \coordinate (movingtwo) at ({.25+.75*cos(40)},{.75*sin(40)});
  \fill[meridiansecond] (movingtwo) circle (.045);
  \node[above right,inner sep=2pt,text=meridiansecond] at (movingtwo) {$y_2$};
  \fi
  \else
  \fill[meridiansecond] (1,0) circle (.045);
  \node[below,text=meridiansecond] at (1,-.06) {$y_2=u_2$};
  \fi
  \fill (0,0) circle (.04);
  \node[below,inner sep=3pt] at (0,0) {$y_3$};
  \ifnum#3=1
  \begin{scope}[shift={(0,{sqrt(.5)})}]
    \fill[meridianfirst] (0,0)--(0,.055) arc (90:270:.055)--cycle;
    \fill[meridiansecond] (0,0)--(0,-.055) arc (-90:90:.055)--cycle;
    \node[above,inner sep=4pt] at (0,0) {$y_1=y_2$};
  \end{scope}
  \fi
}

\small
\begin{tabular}{@{}c@{\qquad}ccc@{\qquad}c@{}}
  \toprule
  $\Gamma$ & \multicolumn{3}{c}{Configurations in $\R^2$} & $Y_\Gamma$ \\
  \midrule
  \begin{tikzpicture}[baseline=-.5ex]
    \meridiangraph{0}
  \end{tikzpicture}
  &
  \begin{tikzpicture}[baseline=-.5ex]
    \meridianplane{1}{0}{0}
  \end{tikzpicture}
  & or
  &
  \begin{tikzpicture}[baseline=-.5ex]
    \meridianplane{0}{1}{0}
  \end{tikzpicture}
  & $S_1\vee S_2$ \\
  \midrule
  \begin{tikzpicture}[baseline=-.5ex]
    \meridiangraph{1}
  \end{tikzpicture}
  &
  \begin{tikzpicture}[baseline=-.5ex]
    \meridianplane{2}{0}{0}
  \end{tikzpicture}
  & or
  &
  \begin{tikzpicture}[baseline=-.5ex]
    \meridianplane{0}{1}{0}
  \end{tikzpicture}
  & $D_1\vee S_2$ \\
  \midrule
  \begin{tikzpicture}[baseline=-.5ex]
    \meridiangraph{2}
  \end{tikzpicture}
  &
  \begin{tikzpicture}[baseline=-.5ex]
    \meridianplane{1}{1}{0}
  \end{tikzpicture}
  & e.g.
  &
  \begin{tikzpicture}[baseline=-.5ex]
    \meridianplane{1}{1}{1}
  \end{tikzpicture}
  & $S_1\times S_2$ \\
  \bottomrule
\end{tabular}
  \endgroup
  \caption{
    The image $\iota_\Gamma(Y_\Gamma) \subseteq \Conf_\Gamma(\R^d)$ for $d=2$ and $r=3$.
    The two subspaces in each of the first two rows meet at the configuration $(u_1,u_2,0)$.
  }
  \label{fig:meridian-subspaces}
\end{figure}
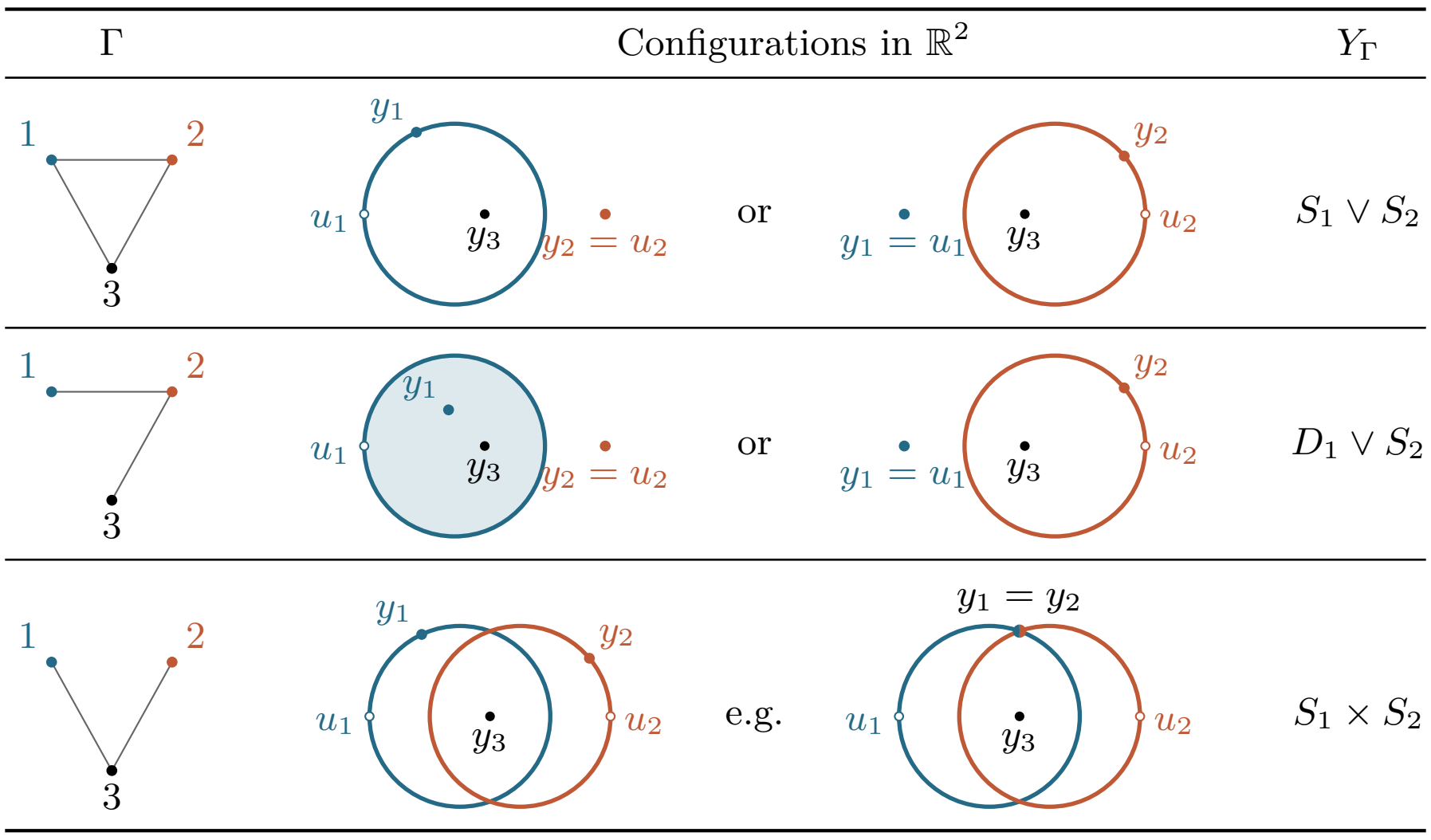

\begin{definition}
  \label{def:meridian-diagram}
  Choose distinct basepoints $u_1,\ldots,u_{r-1}$ on the unit sphere in $\R^d$.
  Let $D_i$ be the closed ball of radius $3/4$ centered at $u_i/4$, with $S_i\coloneqq\partial D_i$ based at $u_i$.
  Orient each $D_i$ by the standard orientation of $\R^d$ and $S_i$ by its boundary orientation.
  Let $V\coloneqq\prod_{i=1}^{r-1}D_i$, based at $(u_1,\ldots,u_{r-1})$.
  Let $x\coloneqq(u_1,\ldots,u_{r-1},0)$.
  Throughout, we base $\calK_r(\R^d)$ at $x$ and evaluate $\calK_r^{\st}(\R^d)$ there.

  For a graph $\Gamma$ on $\finset{r}$, let $\pi_0(\Gamma-r)$ be the partition into connected components after deleting vertex $r$, and let $N_\Gamma\coloneqq\{i\in\finset{r-1} \mid ir\in E(\Gamma)\}$.
  Let
  \begin{equation}
    Y_\Gamma \coloneqq \prod_{U\in\pi_0(\Gamma-r)}\bigvee_{i\in U}E_i(\Gamma)
    \ \subseteq V,
    \qquad
    E_i(\Gamma)\coloneqq
    \begin{cases}
      S_i,&i\in N_\Gamma,\\
      D_i,&i\notin N_\Gamma.
    \end{cases}
    \label{eq:meridian-diagram}
  \end{equation}
  We view the wedge as a subspace of $\prod_{i\in U}D_i$ by letting at most one coordinate vary from its basepoint.
  Appending the origin gives the inclusion
  \begin{equation}
    \iota_\Gamma\colon Y_\Gamma\to(\R^d)^r, \quad (y_1,\ldots,y_{r-1})\mapsto(y_1,\ldots,y_{r-1},0).
    \label{eq:iota-gamma}
  \end{equation}
  Collapsing each disk to its basepoint gives the map
  \begin{equation}
    q_\Gamma\colon Y_\Gamma\longrightarrow
    \bar{Y}_\Gamma \coloneqq \prod_{U\in\pi_0(\Gamma-r)}\bigvee_{i\in U\cap N_\Gamma}S_i.
    \label{eq:meridian-quotient}
  \end{equation}
  Figure~\ref{fig:meridian-subspaces} illustrates the construction and the effects of edge deletion.
\end{definition}

\begin{lemma}
  \label{lem:meridian-diagram}
  The spaces $Y_\Gamma$ form a diagram on $\Gr_r$, and the maps $\iota_\Gamma$ give a natural inclusion into the diagram $\Conf_\Gamma(\R^d)$.
  Moreover, $Y_{K_r}=\bigvee_{i=1}^{r-1}S_i$, and the maps $q_\Gamma\colon Y_\Gamma\to\bar{Y}_\Gamma$ form a natural objectwise homotopy equivalence.
\end{lemma}

\begin{proof}
  Each $D_i$ contains the origin in its interior and misses $u_j$ for $j\ne i$, since $|u_j-u_i/4|^2-(3/4)^2=\tfrac12(1-\langle u_i,u_j\rangle)>0$.
  Within each component of $\Gamma-r$ at most one point moves, and its disk misses the other basepoints.
  If $ir$ is an edge, point $i$ lies on $S_i$ and misses the origin, so $\iota_\Gamma$ lands in $\Conf_\Gamma(\R^d)$.
  When we delete an edge, we either fill a sphere, split a component or leave the factors unchanged.
  In each case $Y_\Gamma$ is a subspace of the new space.
  After the contractible disk summands are collapsed, these operations become sphere collapse, projection onto the wedges of the new components, or the identity, so the equivalences $q_\Gamma$ are natural.
\end{proof}

\begin{remark}
  On the graphs consisting of $K_{r-1}$ and the edges $ir$ for $i\in T$, the quotient diagram is the cube $W_T=\bigvee_{i\in T}S_i$ of Definition~\ref{def:cube-collapse-diagram}.
  Here point $i$ moves around the fixed point $r$, reversing the roles of the two points in Lemma~\ref{lem:meridian-cube-identification}.
\end{remark}

\begin{definition}
  \label{def:meridian-fibers}
  With the basepoints of Definition~\ref{def:meridian-diagram}, let
  \[
    \calL_r\coloneqq\hofib\bigl(Y_{K_r}\longrightarrow
    \holim_{\Gamma\in\calB_r}Y_\Gamma\bigr),
    \quad
    \calL_r^{\st}\coloneqq\fib\bigl(\Sigma^\infty_+Y_{K_r}\longrightarrow
    \holim_{\Gamma\in\calB_r}\Sigma^\infty_+Y_\Gamma\bigr).
  \]
\end{definition}

By Lemma~\ref{lem:meridian-diagram}, we obtain the homotopy-commutative square (see Remark~\ref{rem:euclidean-stable-fiber} for the bottom arrow)
\begin{equation}
  \begin{tikzcd}
    \calL_r \ar[r] \ar[d, "\iota"] & \Omega^\infty \calL_r^{\st} \ar[d] \\
    \calK_r(\R^d) \ar[r, "\kappa_{\R^d}"] & \Omega^\infty\calK_r^{\st}(\R^d).
  \end{tikzcd}
  \label{eq:meridian-cofiber-square}
\end{equation}

Let $F[-]$ be Milnor's free simplicial-group functor, with a natural equivalence $|F[K]|\simeq\Omega\Sigma|K|$ for $K$ a reduced simplicial set~\cite[Definition~4.8 and Theorem~4.11]{CohenWu}.
Choose reduced simplicial $(d-2)$-spheres $Q_i$ with orientation-preserving homeomorphisms $\Sigma|Q_i|\cong S_i$.
The simplicial groups
\[
  G_\Gamma\coloneqq\prod_{U\in\pi_0(\Gamma-r)}
  F\Bigl[\bigvee_{i\in U\cap N_\Gamma}Q_i\Bigr]
\]
give natural equivalences $|G_\Gamma|\simeq\Omega\bar{Y}_\Gamma$.

\begin{convention}[{\cite[II, (15.11) and Theorem~17.24]{BauesAlgebraicHomotopy}}]
  \label{conv:meridian-signs}
  We take Whitehead products to be adjoint to Samelson products with no sign.
  Under Hurewicz, Samelson products map to graded commutators $[x,y]\coloneqq xy-(-1)^{|x||y|}yx$.
\end{convention}

Let $g_i\colon |Q_i|\to|G_{K_r}|$ be the generator inclusion, corresponding to the adjoint of $S_i\hookrightarrow Y_{K_r}$.
For $\sigma\in\frakS_{r-2}$, the iterated group commutator
\[
  c_\sigma\coloneqq w_\sigma(g_1,\ldots,g_{r-1})\colon S^{k_r-1}\longrightarrow|G_{K_r}|
\]
is defined on $|Q_{\sigma(1)}| \wedge |Q_{\sigma(2)}| \wedge \cdots \wedge |Q_{\sigma(r-2)}| \wedge |Q_{r-1}|$.
Kosanović lifts these Samelson products to the loop space of the total fiber of $W_\bullet$~\cite[Lemma~3.9]{Kosanovic}.
For the graph diagram, we must also consider edge deletions that split a component of $\Gamma-r$.
Let $T$ be the based diagram on $\Gr^{\ntc,+}_r$ such that $T(K_r)=S^{k_r-1}$ and $T(\Gamma)=*$ for $\Gamma\neq K_r$.

\begin{lemma}
  \label{lem:meridian-commutator-nullhomotopies}
  For every $\sigma\in\frakS_{r-2}$ and $\Gamma\in\Gr^{\ntc}_r$, the composite of $c_\sigma$ with $|G_{K_r}|\to|G_\Gamma|$ is constant.
  Consequently, we get a natural transformation $\eta_\sigma\colon T\to |G_\bullet|$ such that $K_r\mapsto c_\sigma$ and $K_r\neq\Gamma\mapsto *$.
\end{lemma}

\begin{proof}
  A factor containing all generators would require $\Gamma-r$ to be connected and all edges $ir$ to be present, which implies that $\Gamma$ is $2$-connected~\cite[p.~275, before Lemma~3.3]{BBLSW}.
  Thus at every non-$2$-connected graph, each factor has some generator mapping to its unit, and the whole commutator is identically the unit there.
\end{proof}

Taking matching fibers of $\eta_\sigma$ over $\calB_r^+$ gives a lift
\[
  S^{k_r-1}\longrightarrow
  \hofib\bigl(|G_{K_r}|\longrightarrow\holim_{\Gamma\in\calB_r}|G_\Gamma|\bigr)
  \simeq\Omega\calL_r,
\]
since $T(\Gamma)=*$ for every $\Gamma\in\calB_r$ and $|G_\bullet|\simeq\Omega\bar Y_\bullet\simeq\Omega Y_\bullet$ by Lemma~\ref{lem:meridian-diagram}.
Let $\tilde\beta_\sigma\in\pi_{k_r}\calL_r$ be its adjoint.
Let
\begin{equation}
  \beta_\sigma\in\pi_{k_r}\calK_r(\R^d)\label{eq:beta-sigma}
\end{equation}
be the image of $\tilde\beta_\sigma$ under the left vertical map $\calL_r \to \calK_r(\R^d)$ of \eqref{eq:meridian-cofiber-square}.
Finally, let
\begin{equation}
  \beta_\sigma^{\st}\in H_{k_r+1}(\Sigma \calL_r^{\st};\Z)
  \label{eq:h-sigma}
\end{equation}
be the image of $\tilde\beta_\sigma$ under the stabilization $\calL_r\to\Omega^\infty\calL_r^{\st}$ in~\eqref{eq:meridian-cofiber-square}, followed by stable Hurewicz and homology suspension.

Let $P=\R^d\setminus\{u_1,\ldots,u_{r-1}\}$, based at $0$, and let $\mu_i\in\pi_{d-1}P$ be the boundary-oriented meridian around $u_i$, based along a path in $P$.
Let $\rho\colon\calK_r(\R^d)\to P$ be the projection of Lemma~\ref{lem:puncture-reduction}.

\begin{proposition}
  \label{prop:meridian-commutator-basis}
  For each $\sigma\in\frakS_{r-2}$, we have
  \[
    \rho_*\beta_\sigma=(-1)^{d(r-1)}w_\sigma(\mu_1,\ldots,\mu_{r-1})
    \quad\text{in }\pi_{k_r}P.
  \]
  In particular, the classes $\beta_\sigma$ form a basis of $\pi_{k_r}\calK_r(\R^d)$.
\end{proposition}

\begin{proof}
  The fiber inclusion $j:P\to\Conf_r(\R^d)$, $z\mapsto(u_1,\ldots,u_{r-1},z)$, is injective on homotopy groups since the forgetful fibration splits.
  The class $[S_i]$ of $S_i\hookrightarrow Y_{K_r}\hookrightarrow\Conf_r(\R^d)$ lies in its image because $S_i$ bounds $D_i$ after forgetting point $r$.
  We compute the signs as in the linking-class calculation of Cohen--Gitler~\cite[Section~5]{CohenGitler}.
  The direction maps $\theta_{hr}(x)\coloneqq(x_h-x_r)/|x_h-x_r|$ have degrees $\delta_{hi}$ on $[S_i]$ and $(-1)^d\delta_{hi}$ on $j_*\mu_i$.
  Since the $\mu_i$ form a basis of $\pi_{d-1}P$, these degrees give $j_*\mu_i=(-1)^d[S_i]$.

  By Lemma~\ref{lem:puncture-reduction}, $(j\rho)_*\beta_\sigma=w_\sigma([S_1],\ldots,[S_{r-1}])$.
  Since $j_*$ is injective, multilinearity gives the stated sign.
  The basis assertion now follows from Proposition~\ref{prop:euclidean-hilton-decomposition}.
\end{proof}
\subsection{A bar model for the diagram of spheres and disks}
\label{sec:spheres-and-disks-bar}

We stabilize the lifts $\tilde\beta_\sigma\in\pi_{k_r}\calL_r$ of the chosen Whitehead products.
Applying the stable Hurewicz map and homology suspension then gives the classes $\beta_\sigma^{\st}$ of~\eqref{eq:h-sigma}.
To compute their images in $H_{k_r+1}(\Sigma\calK_r^{\st}(\R^d);\Z)$, we first represent them by cycles in a bar model for the diagram of spheres and disks.
We show that the classes $\beta_\sigma^{\st}$ form a basis for the summand of $H_{k_r+1}(\Sigma\calL_r^{\st};\Z)$ killed by every map that collapses one coordinate to its basepoint.

In $W_\bullet$, Rognes detects Whitehead products by Browder operations~\cite[proof of Lemma~13.12]{RognesRank}, and Kosanović evaluates the corresponding Samelson lifts under the loop of Johnson's map~\cite[Theorem~4.4]{Kosanovic}.

\begin{definition}
  \label{def:coordinate-retractions}
  Let $r_i\colon Y_\Gamma\to Y_\Gamma$ replace the $i$th coordinate by its basepoint $u_i$ and fix the others.
  These commuting retractions respect graph inclusions and hence act on $\calL_r$ and $\Sigma\calL_r^{\st}$.
  On $\Sigma\calL_r^{\st}$ the idempotent $E_{\full}\coloneqq\prod_{i=1}^{r-1}(\id-r_i)$ is, in homology, a projector onto the \emph{full-support summand} $\bigcap_i\ker\bigl((r_i)_*\bigr)$~\cite[Proposition~2.9]{DjamentVespa}.
\end{definition}

\begin{definition}
  \label{def:graph-algebras}
  For $\Gamma\in\calB_r^+$ with neighbor set $N_\Gamma$ at $r$, let
  \begin{equation}
    A_\Gamma\coloneqq\bigotimes_{U\in\pi_0(\Gamma-r)}T_\Z(x_i:i\in U\cap N_\Gamma),
    \qquad |x_i|\coloneqq d-2,
    \label{eq:graph-algebra}
  \end{equation}
  be the tensor product of free associative graded unital algebras, with zero differential and augmentation $x_i\mapsto0$.
  The restriction $\res_{\Gamma,\Gamma'}$ kills $x_i$ if $ir$ is deleted and otherwise sends it to the factor containing $i$.
  For an augmented graded algebra $A$, let $BA\coloneqq B(\Z,A,\Z) = \bigoplus_{l \geq 0} (s\bar{A})^{\otimes l}$ be its normalized reduced two-sided bar complex~\cite[Section~10]{MayIterated}, where $\bar{A}$ is the augmentation ideal.
  For $a_1,\ldots,a_l\in\bar{A}$, let $[a_1|\cdots|a_l]$ denote the tensor $sa_1\otimes\cdots\otimes sa_l$.
  The differential is
  \begin{equation}
    \partial_{\barLabel}[a_1|\cdots|a_l]\coloneqq
    \sum_{j=1}^{l-1}
    (-1)^{|a_1|+\cdots+|a_j|+j-1}
    [a_1|\cdots|a_ja_{j+1}|\cdots|a_l].
    \label{eq:bar-differential}
  \end{equation}
  For an augmented differential graded algebra, we use the same bar construction with the additional internal differential induced by the differential of $A$.
  The \emph{multidegree} of a word counts the occurrences of each $x_i$.
  The multidegree of a tensor of words in the bar complex is the sum of the multidegrees of its factors.
  The \emph{multilinear part} is the summand of multidegree $(1,\ldots,1)$.
\end{definition}

With the signs of Convention~\ref{conv:meridian-signs}, the commutator associated to $\sigma\in\frakS_{r-2}$ is
\begin{equation}
  R_\sigma\coloneqq[x_{\sigma(1)},[x_{\sigma(2)},\ldots,
  [x_{\sigma(r-2)},x_{r-1}]\ldots]]\in A_{K_r}.
  \label{eq:multilinear-commutator}
\end{equation}

Let $J(L)$ be the James construction, the free monoid on $L$ with the basepoint as unit~\cite[Sections~3.C and~4.J]{Hatcher}.
For $\Gamma\in\calB_r^+$ and the spheres $\Sigma|Q_i|\cong S_i$ of Section~\ref{sec:meridian-spheres}, let
\[
  J_\Gamma\coloneqq\prod_{U\in\pi_0(\Gamma-r)}J\Bigl(\bigvee_{i\in U\cap N_\Gamma}|Q_i|\Bigr).
\]
For an arrow $\Gamma\to\Gamma'$, the map $J_\Gamma\to J_{\Gamma'}$ sends each word to its subwords in the sets $U'\cap N_{\Gamma'}$, for $U'\in\pi_0(\Gamma'-r)$, preserving the order of the letters.
The retraction $r_i$ deletes every letter from $|Q_i|$ and acts on $A_\Gamma$ by setting $x_i=0$.

The shuffle cross product followed by monoid multiplication gives the normalized singular chains $C_*(J_\Gamma;\Z)$ an augmented differential graded algebra structure.
Orient $|Q_i|$ so that its suspension has the given orientation of $S_i$.
For each $1\leq i\leq r-1$, choose a fundamental cycle $l_i\in C_{d-2}(|Q_i|;\Z)$ for this orientation, independently of the graph.
For $i\in N_\Gamma$, let $j_{i,\Gamma}\colon |Q_i|\to J_\Gamma$ be the inclusion as words of length one in the factor containing $i$, with the other factors at the unit.
These maps extend multiplicatively to
\begin{equation}
  f_\Gamma\colon A_\Gamma\longrightarrow C_*(J_\Gamma;\Z),
  \qquad x_i\longmapsto(j_{i,\Gamma})_*(l_i).
  \label{eq:james-chain-map}
\end{equation}
Let $BJ_\Gamma\coloneqq|B_\bullet(*,J_\Gamma,*)|$ be the classifying space~\cite[§§10--11]{MayIterated}.

\begin{lemma}
  \label{lem:graph-chain-model}
  The maps $f_\Gamma$ of \eqref{eq:james-chain-map} are quasi-isomorphisms of augmented differential graded algebras, natural in $\Gamma\in\calB_r^+$.
  There are natural zigzags of quasi-isomorphisms of chain complexes
  \[
    BA_\Gamma\simeq C_*(BJ_\Gamma;\Z)
    \simeq C_*(\bar Y_\Gamma;\Z)
    \xleftarrow{C_*(q_\Gamma)}C_*(Y_\Gamma;\Z).
  \]
  Both $f_\Gamma$ and these zigzags commute with every coordinate retraction $r_i$.
\end{lemma}

\begin{proof}
  Graph restrictions and $r_i$ preserve or kill each $l_i$ in normalized chains since $d-2>0$.
  The James tensor-algebra calculation~\cite[Proposition~3C.8]{Hatcher} and the Künneth formula show that $f_\Gamma$ is a quasi-isomorphism.
  The same holds for $Bf_\Gamma$ by the bar filtration, since the chains are nonnegatively graded and degreewise free.

  Let $H$ be a well-pointed topological monoid.
  May's theorem~\cite[Theorem~13.9]{MayClassifying} gives a natural equivalence $BC_*(H;\Z)\simeq C_*(BH;\Z)$.
  Let $b_H\colon\Delta^1\times H\to BH$ be the realization map on bar $1$-simplices.
  In length one, Moore's shuffle realization~\cite[proof of Lemma~6]{MenichiFreeLoop} sends $[c]$ to $(b_H)_*([\Delta^1]\times c)$.
  Here the oriented interval comes first in the bar evaluation, and $b_H$ induces evaluation $\Sigma H\to BH$ for $H\simeq\Omega BH$.
  The map $\Sigma X\to BJ(X)$ induced by words of length one is an equivalence for our based CW complexes~\cite[Theorem~6.10]{FiedorowiczClassifying}.
  Classifying spaces preserve finite products~\cite[Theorem~11.5]{MayIterated}, giving $BJ_\Gamma\simeq\bar Y_\Gamma\xleftarrow{\simeq}Y_\Gamma$ by Lemma~\ref{lem:meridian-diagram}.
\end{proof}

\begin{definition}
  \label{def:graph-total-bar-complex}
  For a diagram $V$ of chain complexes of abelian groups on $\calB_r^+$, let $\Tot_{\aug}(V)$ be its augmented total complex~\cite[Sections~5.7 and~17.1]{DuggerHocolim}, with columns
  \[
    \Tot_{\aug}(V)^p\coloneqq
    \begin{cases}
      V_{K_r},&p=-1,\\[.5em]
      \bigoplus_{\Gamma_0<\cdots<\Gamma_p}V_{\Gamma_p},&p\geq0,
    \end{cases},
  \]
  where the sum ranges over strict chains in $\calB_r$.
  An element of internal degree $q$ in column $p$ has total degree $q-p$.
  Let $c_{\Gamma_0\to\cdots\to\Gamma_p}$ be the component of $c$ at the indicated chain and let $\res_{\Gamma,\Gamma'}$ be the structure map $V_\Gamma\to V_{\Gamma'}$.
  The horizontal differential $\delta:\Tot_{\aug}(V)^p\to\Tot_{\aug}(V)^{p+1}$ is given for $p\geq0$ by
  \[
    (\delta c)_{\Gamma_0\to\cdots\to\Gamma_{p+1}}
    \coloneqq\sum_{j=0}^{p}(-1)^j
    c_{\Gamma_0\to\cdots\to\widehat{\Gamma_j}\to\cdots\to\Gamma_{p+1}}
    +(-1)^{p+1}\res_{\Gamma_p,\Gamma_{p+1}}
    c_{\Gamma_0\to\cdots\to\Gamma_p}.
  \]
  In column $-1$, it is $(\delta c)_\Gamma=\res_{K_r,\Gamma}c$.
  The total differential on column $p$ is $\delta+(-1)^p\partial_V$, where $\partial_V$ is the internal differential on each summand.
  Thus $\Tot_{\aug}(V)$ models the cofiber of $V_{K_r}\to\holim_{\calB_r}V$.
\end{definition}

For the graph diagram of bar complexes, let $\calR_{r,d}\coloneqq\Tot_{\aug}(BA_\bullet)$.
Its internal differential is the bar differential~\eqref{eq:bar-differential}, and a homogeneous tensor $[a_1|\cdots|a_l]$ in column $p$ has total degree $\sum_{j=1}^l|a_j|+l-p$.
In multidegree $(1,\ldots,1)$, this degree is $(r-1)(d-2)+l-p$.
Each coordinate retraction $r_i$ kills the multidegrees in which $x_i$ occurs and fixes the others, so $E_{\full}\calR_{r,d}$ consists of the multidegrees in which every generator occurs.

Since $\calB_r$ is finite, $H\Z\wedge\bullet$ preserves the matching limit and its cofiber.
Augmented totalization of Lemma~\ref{lem:graph-chain-model} therefore gives an isomorphism
\[
  \theta\colon H_*(\calR_{r,d})\xrightarrow{\cong}H_*(\Sigma\calL_r^{\st};\Z)
\]
commuting with the coordinate retractions.
Let $\overC_\Gamma$ be the augmentation ideal of $C_*(|G_\Gamma|;\Z)$.

\begin{lemma}
  \label{lem:graph-loop-chain-model}
  There are chain maps
  \begin{equation}\label{eq:graph-loop-chain-model}
    \Tot_{\aug}(s\overC_\bullet)
    \xleftarrow[\sim]{q}\Tot_{\aug}(s\bar A_\bullet)
    \xrightarrow{e}\calR_{r,d}
  \end{equation}
  commuting with the $r_i$.
  The algebra maps inducing $q$ send each $x_i$ to the image of $l_i$ under $|Q_i|\to|G_\Gamma|$, and $e$ sends $sx$ to $[x]$.
  Under $q_*$ and $\theta$, the map $e_*$ is induced by evaluation $\Sigma|G_\Gamma|\to B|G_\Gamma|\simeq\bar Y_\Gamma$.
\end{lemma}

\begin{proof}
  For each factor $F[Q_U]$ of $G_\Gamma$, where $Q_U\coloneqq\bigvee_{i\in U\cap N_\Gamma}Q_i$, Milnor's inclusion realizes to a monoid map $J(|Q_U|)\to|F[Q_U]|$ extending the generator inclusion and inducing a homotopy equivalence~\cite[Theorem~3.24]{WuSimplicialObjects}.
  Composing~\eqref{eq:james-chain-map} with the product of these maps on chains gives $q$ on suspended augmentation ideals after finite totalization.
  In this chain model, the length-one formula in Lemma~\ref{lem:graph-chain-model} expresses $e$ as evaluation, naturally for these inclusions and the graph maps and retractions.
\end{proof}

\begin{definition}
  \label{def:multilinear-bar-complex}
  Let $\calC_{r,d}$ be the multidegree $(1,\ldots,1)$ summand of $\calR_{r,d}$, in which each generator occurs once across the bar factors.
  Multiplication and graph restrictions preserve multidegrees, so $\calC_{r,d}$ is a subcomplex.
  Let $\upsilon_{\aug}$ denote the inclusion of the multilinear part of $BA_{K_r}$ into column $-1$ of $\calC_{r,d}$.
\end{definition}

\begin{proposition}
  \label{prop:multilinear-bar-reduction}
  The inclusion $\calC_{r,d} \hookrightarrow E_{\full}\calR_{r,d}$ is a quasi-isomorphism.
  Consequently, there is an isomorphism
  \begin{equation}
    \Phi\colon H_*(\calC_{r,d})\xrightarrow{\cong}E_{\full}H_*(\Sigma\calL_r^{\st};\Z),
    \qquad [z]\longmapsto\theta([z]).
    \label{eq:multilinear-bar-homology}
  \end{equation}
\end{proposition}

\begin{proof}
  For a free graded abelian group $V$, multiplication identifies $T(V)\otimes V$ with the augmentation ideal of $T(V)$.
  The resulting two-term resolution computes $H_*(BT(V))=\Z\oplus sV$.
  Tensoring the resolutions over the components of $\Gamma-r$ shows that $H_*(BA_\Gamma)$ has no multidegree with a repeated generator.
  Every multidegree in the quotient $E_{\full}\calR_{r,d}/\calC_{r,d}$ has full support and a repeated generator.
  The quotient is therefore acyclic by its finite column filtration.
  Restricting $\theta$ to the image of the idempotent gives $\Phi$.
\end{proof}

The multilinear summand of $BA_\Gamma$ is zero unless $\Gamma$ contains every edge $ir$.
The block graphs containing all these edges form the interval above the star centered at $r$ in the lattice of block graphs.
The star has a single cut vertex, incident to $r-1$ edge blocks, so its upper interval is the partition lattice on those edges~\cite[Lemmas~5.4(ii) and~5.5(ii)]{BBLSW}.
Let $\rho\leq\pi$ mean that $\rho$ refines $\pi$, and let $\top$ be the one-block (trivial) partition.
For a partition $\pi$ of $\finset{r-1}$, let
\[
  \Cone_r(\pi)\coloneqq\bigcup_{U\in\pi}K_{U\cup\{r\}} \subseteq K_r,
\]
the cone with vertex $r$ on the disjoint union of the cliques $K_U$ for $U\in\pi$.
This is the graph $\Gamma_\varphi$ associated to the operation given by the inclusions $U\cup\{r\}\hookrightarrow\finset{r}$ for $U\in\pi$ in Section~\ref{sec:configuration-coalgebras}.
Merging the edge blocks indexed by $U$ completes $U\cup\{r\}$ to a clique, so $\pi\mapsto\Cone_r(\pi)$ is the interval isomorphism, with inverse $\Gamma\mapsto\pi_0(\Gamma-r)$.

\begin{definition}
  \label{def:ordered-commutator-products}
  For a nonempty $U\subseteq\finset{r-1}$ and an ordering $\tau=(i_1,\ldots,i_t)$ of $U\setminus\{\max U\}$, let
  \[
    R_{U,\tau}\coloneqq[x_{i_1},[x_{i_2},\ldots,[x_{i_t},x_{\max U}]\ldots]]
    \in A_{K_r},
    \qquad R_{\{i\},\varnothing}\coloneqq x_i.
  \]
  For $U=\finset{r-1}$ and $\tau=\sigma$, this recovers $R_\sigma$ from~\eqref{eq:multilinear-commutator}.
  For a partition $\rho$ of $S\subseteq\finset{r-1}$, list its blocks as $U_1,\ldots,U_k$ so that $\max U_1<\cdots<\max U_k$.
  Given a family of orderings $\tau=(\tau_U)_{U\in\rho}$, let
  \begin{equation}
    P_{\rho,\tau}\coloneqq
    R_{U_1,\tau_{U_1}}\cdots R_{U_k,\tau_{U_k}}
    \in A_{K_r},
    \label{eq:ordered-commutator-products}
  \end{equation}
  with the empty product equal to $1$.
  We use the same notation for the images of these elements in $A_\Gamma$.
\end{definition}

\begin{lemma}
  \label{lem:graph-commutator-basis}
  Let $\Gamma\in\calB_r^+$ and $S\subseteq N_\Gamma$.
  Let $\rho$ range over the partitions of $S$ with $\rho\leq\pi_0(\Gamma-r)$, meaning that each block of $\rho$ lies in a connected component of $\Gamma-r$, and let $\tau=(\tau_U)_{U\in\rho}$ range over all families of orderings of $U\setminus\{\max U\}$.
  Then the products $P_{\rho,\tau}$ form a basis of the summand of $A_\Gamma$ in which each $x_i$ with $i\in S$ occurs once and no other generator occurs.
  For an arrow $\Gamma\to\Gamma'$,
  \begin{equation}
    \res_{\Gamma,\Gamma'}\colon P_{\rho,\tau}\longmapsto
    \begin{cases}
      P_{\rho,\tau},&S\subseteq N_{\Gamma'}\text{ and }\rho\leq\pi_0(\Gamma'-r),\\
      0,&\text{otherwise}.
    \end{cases}
    \label{eq:graph-basis-restriction}
  \end{equation}
\end{lemma}

\begin{proof}
  On each block $U$, the right-nested commutators ending in $x_{\max U}$ form the multilinear Lie basis of~\cite[equation~(2.2) and Lemma~2.1]{Kosanovic}.
  For $\Gamma=K_r$ in even degree, their ordered products form a basis by the PBW theorem~\cite[Section~8, Theorem~3]{ReutenauerFreeLie}.
  In odd degree, multiplying each multilinear tensor word by the sign of its permutation carries these products to the even-degree ones up to sign.
  Tensoring over the components of $\Gamma-r$, using the generators in $U\cap N_\Gamma$ in each factor, proves the general case.

  If a restriction kills a generator, it also kills its commutator.
  The same holds if the restriction splits the block of the commutator, since elements of distinct tensor factors graded commute.
  Every other restriction preserves the ordered product.
\end{proof}

\begin{proposition}
  \label{prop:bar-basis}
  The following map is a quasi-isomorphism:
  \begin{equation}
    \bigoplus_{\sigma\in\frakS_{r-2}}s^{k_r+1}\Z\longrightarrow\calC_{r,d},
    \qquad e_\sigma\longmapsto\upsilon_{\aug}[R_\sigma],
    \label{eq:bar-basis-map}
  \end{equation}
  where $e_\sigma$ is the generator of the summand indexed by $\sigma$.
\end{proposition}

\begin{proof}
  Filter the target by bar length and place the source in filtration degree one.
  By~\eqref{eq:graph-basis-restriction}, a tensor of basis elements with commutator blocks $\rho$ restricts nontrivially precisely to graphs containing $\Cone_r(\rho)$, and the restrictions between these graphs fix the tensor.
  Its horizontal summand consists of the augmented cochains of the poset of such proper block graphs.
  For $\rho<\top$, the poset has terminal object $\Cone_r(\rho)$.
  For $\rho=\top$, it is empty, leaving only the tensors $[R_\sigma]$ of length one in column $-1$.
  Their restrictions and bar differentials vanish, so~\eqref{eq:bar-basis-map} induces an isomorphism on the first page of the finite filtration (length at most $r-1$).
\end{proof}

\begin{lemma}
  \label{lem:meridian-bar-images}
  The isomorphism $\Phi$ of \eqref{eq:multilinear-bar-homology} satisfies
  \[
    \Phi\bigl([\upsilon_{\aug}[R_\sigma]]\bigr)=\beta_\sigma^{\st}
    \qquad\text{for every }\sigma\in\frakS_{r-2}.
  \]
\end{lemma}

\begin{proof}
  Let $\omega$ be the fundamental cycle of $S^{k_r-1}$, chosen to represent the ordered cross product $l_{\sigma(1)}\times\cdots\times l_{\sigma(r-2)}\times l_{r-1}$ on the smash product of Section~\ref{sec:meridian-spheres}.
  By Lemma~\ref{lem:meridian-commutator-nullhomotopies}, $sc_\sigma(\omega)$ in column $-1$ is a cycle of degree $k_r+1$, killed by each $r_i$ since $r_i$ sends $g_i$ to the unit.
  Lemma~\ref{lem:graph-loop-chain-model} gives a cycle $z$ in $\Tot_{\aug}(s\bar A_\bullet)$ with $q_*[z]=[sc_\sigma(\omega)]$ and $\theta(e_*[z])=\beta_\sigma^{\st}$ by adjunction.
  As $q$ commutes with the retractions, we may replace $z$ by $E_{\full}z$.

  In column $-1$, $q_*$ sends $x_i$ to the Hurewicz class of $g_i$ and therefore sends $R_\sigma$ to the Hurewicz class of $c_\sigma$ by Convention~\ref{conv:meridian-signs}.
  No horizontal differential enters this column and $A_{K_r}$ has zero differential, so the column $-1$ component of $z$ is $sR_\sigma$, of internal degree $k_r$ and total degree $k_r+1$.
  The multilinear component $z_{\mathrm{mult}}$ is a cycle since the differential preserves multidegrees.
  Each of its terms has internal degree $k_r$ and hence total degree $k_r-p$ in column $p$.
  Since the total degree is $k_r+1$, we must have $p=-1$.
  Thus $z_{\mathrm{mult}}$ has $sR_\sigma$ in column $-1$ and zero in all other columns.
  Since $e$ sends $sR_\sigma$ to $[R_\sigma]$, the image of $z_{\mathrm{mult}}$ under $e$ is $\upsilon_{\aug}[R_\sigma]$.
  The remaining multidegrees have full support and a repeated generator, so their images are boundaries by Proposition~\ref{prop:multilinear-bar-reduction}.
\end{proof}

\begin{corollary}
  \label{cor:stable-meridian-basis}
  The elements $\beta_\sigma^{\st}$ form a basis of $E_{\full}H_{k_r+1}(\Sigma \calL_r^{\st};\Z)$.
\end{corollary}

\begin{proof}
  Apply $\Phi$ to the basis of Proposition~\ref{prop:bar-basis} and use Lemma~\ref{lem:meridian-bar-images}.
\end{proof}
\subsection{Connectivity of the block map for Euclidean spaces}
\label{sec:bottom-disk}

It remains to determine where the classes $\beta_\sigma^{\st}$ go under the inclusion of the diagram of spheres and disks into the graph configuration spaces.
By dualizing this inclusion, we show that their images form a basis in homology, so $\kappa_{\R^d}$ induces an isomorphism on $\pi_{k_r}$.
The Freudenthal suspension theorem then gives the connectivity bound for the Euclidean block map.

Let $\Sigma\iota^{\st}\colon\Sigma\calL_r^{\st}\to\Sigma\calK_r^{\st}(\R^d)$ be induced by the inclusions $\iota_\Gamma:Y_\Gamma\hookrightarrow\Conf_\Gamma(\R^d)$ of Lemma~\ref{lem:meridian-diagram}.
In the following square, the left isomorphism sends $\beta_\sigma$ to $\beta_\sigma^{\st}$ by Proposition~\ref{prop:meridian-commutator-basis} and Corollary~\ref{cor:stable-meridian-basis}.
On the right, $h$ is the suspended stable Hurewicz map under the equivalence $\calZ_r(\R^d)\simeq\Omega^\infty\calK_r^{\st}(\R^d)$ (Remark~\ref{rem:euclidean-stable-fiber} and Corollary~\ref{cor:block-thom-fiber}).
The square commutes by \eqref{eq:meridian-cofiber-square}.
\begin{equation}\label{eq:euclidean-bottom-comparison}
  \begin{tikzcd}[column sep=large]
    \pi_{k_r}\calK_r(\R^d)\ar[r,"(\kappa_{\R^d})_*"]\ar[d,"\cong"'] &
    \pi_{k_r}\calZ_r(\R^d)\ar[d,"h","\cong"']\\
    E_{\full}H_{k_r+1}(\Sigma\calL_r^{\st};\Z)\ar[r,"(\Sigma\iota^{\st})_*"'] &
    H_{k_r+1}(\Sigma\calK_r^{\st}(\R^d);\Z).
  \end{tikzcd}
\end{equation}
To prove that the bottom arrow is an isomorphism, we compute the dual map $D E_{\full}\circ D(\Sigma\iota^{\st})$, where $D E_{\full}$ projects onto its image.
Let $V=\prod_{i=1}^{r-1}D_i$ be the product of disks from Definition~\ref{def:meridian-diagram} and $N_0\coloneqq(r-1)d$ its dimension.

Give $D_i$ the CW structure consisting of its basepoint $u_i$, an open $(d-1)$-cell $s_i$ in $S_i$, and its interior $d$-cell $t_i$, oriented so that $\partial t_i=s_i$.
For $S\subseteq\finset{r-1}$, let $e_S = \prod_{i=1}^{r-1}c_i$ be the product cell in $V$ with $c_i=s_i$ for $i\in S$ and $c_i=t_i$ for $i\notin S$.
Let $e_S^* \in C^{N_0-|S|}_{\mathrm{cell}}(V)$ be the corresponding cochain in the dual basis, multiplied by $(-1)^{d\sum_{i\in S}(i-1)}$.
These generators form the full $(r-1)$-variable Koszul complex
\begin{equation}\label{eq:dual-cell-signs}
  L_q \coloneqq \Z\{e_S^* \mid S \subseteq \finset{r-1},\ |S|=q\},
  \quad
  \partial e_{\{i_1<\cdots<i_q\}}^*
  \coloneqq\sum_{j=1}^q(-1)^{j-1}
  e_{\{i_1,\ldots,\widehat{i_j},\ldots,i_q\}}^*,
  \quad
  \partial e_{\{i\}}^*=e_\varnothing^*.
\end{equation}

For $r\geq3$, the cell $e_S$ belongs to $Y_\Gamma$ if and only if $E(\Gamma)\subseteq\{ir\mid i\in S\}$.
For $\Gamma\in\Gr^{\ntc}_r$, the generator $e_S^*$ occurs in $C_{\mathrm{cell}}^{N_0-*}(V,Y_\Gamma;\Z)$ if and only if $\Gamma$ belongs to the full subposet
\begin{equation}
  \calD_r(S)\coloneqq\{\Gamma\in\Gr^{\ntc}_r \mid
    E(\Gamma)\ne\varnothing,\quad
  E(\Gamma)\not\subseteq\{ir\mid i\in S\}\}.
  \label{eq:graph-cell-column}
\end{equation}
Let $C_*(|\calD^{\op}_r(S)|;\Z)$ be the simplicial chains on the order complex of the opposite poset.
We will use the cone
\begin{equation}
  C\coloneqq\operatorname{Cone}\biggl(
    \Tot\Bigl(
    \bigoplus_{S\subseteq\finset{r-1}}C_*(|\calD^{\op}_r(S)|;\Z)e_S^*\Bigr)
  \xrightarrow{\varepsilon} L\biggr).
  \label{eq:origin-koszul-cone}
\end{equation}
The total differential combines the simplicial boundary with \eqref{eq:dual-cell-signs} via the inclusions $\calD^{\op}_r(S)\subseteq\calD^{\op}_r(S\setminus\{i\})$ for $i\in S$.
For a $p$-simplex $\gamma$ of $|\calD^{\op}_r(S)|$, the generator $\gamma e_S^*$ lies in $\Tot_{p+|S|}$ and its copy in the cone lies in $C_{p+|S|+1}$.
The augmentation $\varepsilon$ sends $\gamma e_S^*$ to $e_S^*$ if $p=0$ and to zero otherwise.
Since $e_\varnothing^*$ is dual to $t_1\times\cdots\times t_{r-1}$ and $\partial e_\varnothing^*=0$, the terms for this cell form the subcomplex
\[
  C_\varnothing\coloneqq\operatorname{Cone}\bigl(C_*(|\calD^{\op}_r(\varnothing)|;\Z)\to\Z\bigr)e_\varnothing^*
  \ \subseteq C.
\]

\begin{lemma}
  \label{lem:meridian-dual-model}
  On chains, the inclusion $s^{-N_0}C_\varnothing \hookrightarrow s^{-N_0}C$ models the map $D E_{\full} \circ D(\Sigma\iota^{\st})$ up to quasi-isomorphism.
\end{lemma}

\begin{proof}
  Translation $(x_i)\mapsto(x_i-x_r)_{i<r}$ gives a natural homotopy equivalence from $\Conf_\Gamma(\R^d)$ to its subspace with $x_r=0$, fixing $Y_\Gamma$~\eqref{eq:iota-gamma}.
  Let $S^{N_0} = \R^{N_0}\cup\{\infty\}$ and
  \[
    A_\Gamma^{\compl}\coloneqq S^{N_0}\setminus Y_\Gamma,
    \qquad
    P_\Gamma^0\coloneqq P_\Gamma(\R^d)\cap
    \bigl((\R^d)^{r-1}\times\{0\}\bigr).
  \]
  Since $Y_\Gamma\subseteq\R^{N_0}\setminus P_\Gamma^0$, taking complements gives natural pointed inclusions $(P_\Gamma^0)^+\hookrightarrow A_\Gamma^{\compl}$.

  Let $I=\Gr^{\ntc,\op}_r$ and $Q_\Gamma=\cofib(\Sigma^\infty A_\Gamma^{\compl}\to\Sigma^\infty S^{N_0})$.
  Spanier--Whitehead duality for the compact neighborhood retract $Y_\Gamma\subset\R^{N_0}$ and excision at infinity give $D\Sigma^\infty_+Y_\Gamma\simeq\Sigma^{-N_0}Q_\Gamma$~\cite[Theorem~3.1 and Lemma~3.4]{DoldPuppe}.
  By Definition~\ref{def:meridian-fibers} and Lemma~\ref{lem:block-graphs-homotopy-initial}, $\Sigma\calL_r^{\st}$ is the cofiber of $\Sigma^\infty_+Y_{K_r}\to\holim_{\Gamma\in I^{\op}}\Sigma^\infty_+Y_\Gamma$.
  Dualizing this map turns the finite homotopy limit into a homotopy colimit and gives
  \[
    D(\Sigma\calL_r^{\st})\simeq\Sigma^{-N_0}
    \fib\Bigl(\hocolim_{\Gamma\in I}Q_\Gamma\longrightarrow Q_{K_r}\Bigr).
  \]
  The inclusions $A_\Gamma^{\compl}\hookrightarrow A_{K_r}^{\compl}$ induce a map of cofiber sequences
  \[
    \begin{tikzcd}
      \hocolim_{\Gamma\in I}\Sigma^\infty A_\Gamma^{\compl}\ar[r]\ar[d] &
      \hocolim_{\Gamma\in I}\Sigma^\infty S^{N_0}\ar[r]\ar[d] &
      \hocolim_{\Gamma\in I}Q_\Gamma\ar[d] \\
      \Sigma^\infty A_{K_r}^{\compl}\ar[r] &
      \Sigma^\infty S^{N_0}\ar[r] & Q_{K_r}.
    \end{tikzcd}
  \]
  The middle vertical map is an equivalence since the edgeless graph is initial in $I$.
  Taking vertical fibers, we see that the right-hand fiber is equivalent to the suspension of the left-hand fiber, hence to the cofiber of the left vertical map.
  Substituting into the formula for $D(\Sigma\calL_r^{\st})$ gives
  \begin{equation}
    D(\Sigma \calL_r^{\st})\simeq\Sigma^{-N_0}
    \cofib\left(
      \hocolim_{\Gamma\in\Gr^{\ntc,\op}_r}
      \Sigma^\infty A_\Gamma^{\compl}
    \longrightarrow\Sigma^\infty A_{K_r}^{\compl}\right).
    \label{eq:meridian-dual-cofiber}
  \end{equation}
  Replacing $A_\Gamma^{\compl}$ by $(P_\Gamma^0)^+$ gives $D(\Sigma\calK_r^{\st}(\R^d))$, and the complement inclusions induce $D(\Sigma\iota^{\st})$ by naturality of Spanier--Whitehead duality.

  For each graph $\Gamma$, the resolution of $(P_\Gamma^0)^+$ uses the one-point compactifications of the diagonal intersections
  \[
    \Delta_F^0\coloneqq\{(x_1,\ldots,x_r)\in(\R^d)^r\mid x_r=0,\ x_i=x_j\text{ for each }ij\in F\},
    \qquad \varnothing\ne F\subseteq E(\Gamma).
  \]
  A face $F$ of $\Delta_r$ lies outside $\Delta_r^{\ntc}$ if and only if the graph $(\finset r,F)$ is $2$-connected.
  For such $F$, every vertex is joined to $r$ by a path, so the equations defining $\Delta_F^0$ force $x_1=\cdots=x_r=0$.
  Since $\Delta_F^0=\{0\}$ on these faces, Lemma~\ref{lem:relative-graph-resolution} shows that the inclusions $\{0\}^+\hookrightarrow(\Delta_F^0)^+$ induce an equivalence
  \[
    \Sigma^\infty(\Delta_r/\Delta_r^{\ntc})\xrightarrow{\simeq}
    \Sigma^{N_0}D(\Sigma\calK_r^{\st}(\R^d)).
  \]
  The reduced chains of $\Delta_r/\Delta_r^{\ntc}$ are modeled by $C_\varnothing$, since $\Delta_r$ is contractible and $|\calD_r^{\op}(\varnothing)|$ subdivides $\Delta_r^{\ntc}$.
  To model $D(\Sigma\calL_r^{\st})$, note that $S^{N_0}\setminus V$ is a contractible subspace of every $A_\Gamma^{\compl}$ containing infinity.
  The spaces $Y_\Gamma$ are product CW subcomplexes, so relative cellular Alexander duality gives quasi-isomorphisms natural in the graph inclusions
  \[
    \tilde C_*(A_\Gamma^{\compl};\Z)
    \simeq C_*(A_\Gamma^{\compl},S^{N_0}\setminus V;\Z)
    \simeq C_{\mathrm{cell}}^{N_0-*}(V,Y_\Gamma;\Z).
  \]
  Here we use the product orientation of $V$ and a common subdivision in which every $Y_\Gamma$ is a subcomplex.

  For the triple $S^{N_0}\setminus V\subseteq S^{N_0}\setminus Y_\Gamma\subseteq S^{N_0}$, the same oriented cellular duality takes the relative chain triangle to
  \[
    C_{\mathrm{cell}}^{N_0-*}(V,Y_\Gamma)\longrightarrow
    C_{\mathrm{cell}}^{N_0-*}(V)\longrightarrow C_{\mathrm{cell}}^{N_0-*}(Y_\Gamma).
  \]
  The last term models the chains of $Q_\Gamma$, and the middle term is constant in the graph.
  Thus the action of the dual retractions on the $Q_\Gamma$ terms corresponds, through this triangle, to pullback on the relative cochain model for~\eqref{eq:meridian-dual-cofiber}.
  Each coordinate retraction $r_i$ is a cellular map of pairs $(V,Y_\Gamma)\to(V,Y_\Gamma)$, so its pullback $r_i^*$ acts on the relative cellular cochains and commutes with restriction along graph inclusions.
  It fixes the cochains dual to product cells with $i$th factor $u_i$ and kills the other basis cochains.
  Thus $D E_{\full}$ acts by $\prod_i(1-r_i^*)$, the projection onto the span of the $e_S^*$ that occur at $\Gamma$.
  Their graph columns are the nerve chains of $\calD_r^{\op}(S)$, since the support is upward closed under edge inclusion and restrictions fix surviving generators.
  At $K_r$, the wedge $Y_{K_r}=\bigvee_iS_i$ contains none of their cells, giving $L$ with the column augmentations in \eqref{eq:origin-koszul-cone}.

  If $\Gamma$ has an edge, then $E(\Gamma)$ is initial in $\Sub(\Gamma)$, so the constant diagram at $\{0\}^+$ has pointed homotopy colimit $\{0\}^+$.
  For the edgeless graph this colimit is the basepoint.
  The inclusions of the origin into the diagonal intersections are natural in $\Gamma$.
  Under the same cellular duality, the origin represents the cochain $e_\varnothing^*$ dual to $t_1\times\cdots\times t_{r-1}$ with coefficient $+1$, by the product orientation.
  The complement inclusions $(P_\Gamma^0)^+\hookrightarrow A_\Gamma^{\compl}$ therefore induce
  \begin{equation}\label{eq:meridian-dual-chain-map}
    s^{-N_0}C_\varnothing\hookrightarrow s^{-N_0}C,
    \qquad \gamma e_\varnothing^*\longmapsto\gamma e_\varnothing^*,
  \end{equation}
  since the inclusion on each graph simplex $\gamma$ sends the origin to $e_\varnothing^*$ and the inclusion at $K_r$ induces the identity on the augmentation term.
  Since the $i$th factor of $e_\varnothing$ is $t_i$ for every $i$, $D E_{\full}$ fixes $e_\varnothing^*$.
\end{proof}

\begin{lemma}
  \label{lem:stable-meridian-bottom-isomorphism}
  The map $\Sigma\iota^{\st}$ induces an isomorphism
  \[
    (\Sigma\iota^{\st})_*\colon E_{\full}H_{k_r+1}(\Sigma \calL_r^{\st};\Z)
    \longrightarrow H_{k_r+1}(\Sigma\calK_r^{\st}(\R^d);\Z).
  \]
\end{lemma}

\begin{proof}
  By Lemma~\ref{lem:meridian-dual-model}, it suffices to prove that $C_\varnothing\hookrightarrow C$ is a quasi-isomorphism.
  For nonempty $S$, deleting the edges $ir$ with $i\in S$ from a graph in $\calD_r(S)$ leaves at least one edge by \eqref{eq:graph-cell-column}.
  This retraction lies pointwise above the identity, so it preserves the homotopy type of the nerve.
  In its image the allowed neighbors of $r$ form $U=\finset{r-1}\setminus S$.
  For $|U|\leq1$ the complete graph on $\finset{r-1}$ with the edges $ir$ for $i\in U$ is initial.
  Otherwise the nerve subdivides the contractible complex $\Delta(|U|+1)$ of~\cite[Lemmas~3.3--3.4]{BBLSW}, with distinguished vertex $r$ and $2\leq|U|\leq r-2$.
  Filter $C/C_\varnothing$ by $|S|$.
  The cellular differential lowers this filtration, so its graded pieces are sums of shifts of the augmentation cones of these contractible nerves.
  Hence $C/C_\varnothing$ is acyclic.
\end{proof}

\begin{proposition}
  \label{prop:euclidean-bottom-unit}
  The map $\kappa_{\R^d}$ induces an isomorphism on the first nonzero homotopy groups:
  \[
    (\kappa_{\R^d})_*\colon
    \pi_{k_r}\calK_r(\R^d)\cong\Z^{(r-2)!}
    \longrightarrow\pi_{k_r}\calZ_r(\R^d)\cong\Z^{(r-2)!}.
  \]
\end{proposition}

\begin{proof}
  Apply Lemma~\ref{lem:stable-meridian-bottom-isomorphism} to the bottom arrow of \eqref{eq:euclidean-bottom-comparison}.
\end{proof}

\begin{example}\label{ex:triple-bottom-map}
  For three-point configurations, $\pi_{2d-3}\calK_3(\R^d)\cong\Z$ by~\cite[Example~3.11]{Kosanovic}, and Proposition~\ref{prop:meridian-commutator-basis} fixes its generator $\beta$ by $\rho_*\beta=[\mu_1,\mu_2]$.
  By Lemma~\ref{lem:meridian-bar-images}, the homology class of $\upsilon_{\aug}[x_1x_2-(-1)^{d-2}x_2x_1]$ maps under $\Phi$ to the suspended stable Hurewicz image of the lift $\tilde\beta\in\pi_{2d-3}\calL_3$.
  In the dual complex~\eqref{eq:origin-koszul-cone}, the graph complex for $S=\varnothing$ is the boundary of the triangle on $12,13,23$, with reduced homology $\Z$ in degree one.
  The cochain represented by the origin takes the value $+1$ on the oriented top cell of $D_1\times D_2$.
  For $S=\{1\},\{2\},\{1,2\}$, deleting the edges $i3$ with $i\in S$ retracts $\calD_3(S)$ onto a poset with initial graph $\{12,23\}$, $\{12,13\}$, or $\{12\}$, respectively.
  Their augmentation cones are acyclic, so $(\kappa_{\R^d})_*\beta$ generates $\pi_{2d-3}\calZ_3(\R^d)\cong\Z$.
  This rank-one group in degree $k_3$ is distinct from the first nonzero homotopy group of the block-map fiber, computed in Part~II~\cite{IdrissiII}.
\end{example}

\begin{remark}
  Under the equivalence $\Conf_3^{\blk}(\R^d)\simeq(S^{d-1})^3$ from Lemma~\ref{lem:matching-fibre}, $p_3^{\blk}$ is represented by $\theta\colon\Conf_3(\R^d)\to(S^{d-1})^3$, $x\mapsto\bigl(\frac{x_i-x_j}{\|x_i-x_j\|}\bigr)_{i<j}$.
  Munson lifted $\theta$ to the homotopy fiber of a cobordism obstruction $(S^{d-1})^3\to C_3([3])$.
  His map on matching fibers takes values in $\Omega C_3([3])\simeq QS^{2d-3}$ and sends a generator in degree $k_3=2d-3$ to a generator~\cite[Lemmas~32--34 and \S4.2.2]{MunsonThreeFourths}.
  Arone--Krushkal constructed an equivariant obstruction square on $\Conf_2(\R^d)^3$ whose underlying square is $\ell_3$-cartesian~\cite[Convention~2.12, Proposition~2.13 and Remark~2.14]{AroneKrushkal}.
  On underlying matching fibers its target is likewise $QS^{2d-3}$, and its map induces an isomorphism on $\pi_{k_3}$ since $k_3<\ell_3$.
  The block map lifts $\theta$ to $T_3(\R^d)$, the homotopy fiber of the map $(S^{d-1})^3\to\Omega^\infty\Sigma\calK_3^{\st}(\R^d)$ obtained by stabilizing the matching data and passing to the cofiber~\eqref{eq:block-cofiber}.
  Example~\ref{ex:triple-bottom-map} gives the generator calculation for the block map, so for the lift $\beta$ of $[\mu_1,\mu_2]$ each composite $S^{k_3}\xrightarrow{\beta}\hofib(\theta)\to QS^{k_3}$ is stabilization up to sign.
  It follows from Freudenthal that all three lifts are $\ell_3$-connected.
  This bound is sharp, since the next Hilton summands of $\hofib(\theta)$ occur in degree $\ell_3=3d-5$ (Proposition~\ref{prop:euclidean-hilton-decomposition}).
\end{remark}

\begin{corollary}\label{cor:euclidean-block-connectivity}
  The block map $u_{r,\R^d}$ is $\ell_r$-connected.
\end{corollary}

\begin{proof}
  The multilinear sphere summands in~\cite[(3.7)]{Kosanovic} exhaust $\pi_i\calK_r(\R^d)$ for $i<\ell_r$ by Proposition~\ref{prop:euclidean-hilton-decomposition}.
  By Proposition~\ref{prop:euclidean-bottom-unit}, $\kappa_{\R^d}$ sends their generators to a basis of $\pi_{k_r}\calZ_r(\R^d)$, so on these summands it induces stabilization into $\prod_{(r-2)!}QS^{k_r}$ followed by a change of basis (Corollary~\ref{cor:block-thom-fiber}).
  Since $\ell_r\leq2k_r-2$, Freudenthal gives an isomorphism below $\ell_r$ and surjectivity at $\ell_r$ from these summands alone.
  Connectedness of the matching base (Lemma~\ref{lem:matching-connectivity}) gives the same connectivity bound for $u_{r,\R^d}$.
\end{proof}

We can now construct the obstruction square for $p_r^{\sub}$ and thereby prove \cite[Conjecture~7.14]{AroneKrushkal} for $r\geq3$ and $d\geq3$.
Let $G_r$ be the unreduced suspension of the complex $\Delta_r^{\ntc}$ of non-$2$-connected graphs, based at one pole, and let $\bar\rho_r=\R^r/\R(1,\ldots,1)$.

\begin{corollary}\label{cor:arone-krushkal}
  For $r\geq3$ and a real inner-product space $V$ of dimension $d\geq3$, there is an $\frakS_r$-equivariant homotopy commutative square
  \[
    \begin{tikzcd}[row sep=small]
      \Conf_r(V)\ar[r,"p_r^{\sub}"]\ar[d] & \Conf_r^{\sub}(V)\ar[d,"o_{r,V}"] \\
      *\ar[r] & \Map_*(G_r,QS^{V\otimes\bar\rho_r})
    \end{tikzcd}
  \]
  which is $(r(d-2)+1)$-cartesian on underlying spaces.
  Here $Q=\Omega^\infty\Sigma^\infty$, the action is by conjugation, and the bottom arrow selects the constant based map.
  The square, including its nullhomotopy, is natural in continuous families of linear isometric embeddings $i\colon V\hookrightarrow W$, which act on the target by postcomposition with $QS^{i\otimes1}$.
\end{corollary}

\begin{proof}
  As in Remark~\ref{rem:euclidean-stable-fiber}, we view $\Conf_r^{\blk,\st}(V)$ and $\calK_r^{\st}(V)$ as spectra and use Definition~\ref{def:augmented-stabilization} with $B=*$.
  Let $\delta_r(V)\subset V^r$ be the small diagonal.
  For $\Gamma\in\Gr_r^{\ntc,+}$, let $U_\Gamma=V^r\setminus\delta_r(V)$ if $\Gamma$ has an edge and $U_\Gamma=V^r$ otherwise.
  By Lemma~\ref{lem:block-graphs-homotopy-initial} and the proof of Proposition~\ref{prop:block-thom-cofiber}, the inclusions $\Conf_\Gamma(V)\subseteq U_\Gamma$ induce an equivalence
  \[
    \Sigma\calK_r^{\st}(V)\xrightarrow{\simeq}
    \cofib\Bigl(\Sigma^\infty_+U_{K_r}\longrightarrow
    \holim_{\Gamma\in\Gr_r^{\ntc}}\Sigma^\infty_+U_\Gamma\Bigr).
  \]

  Let $Z=\cofib(\Sigma^\infty_+(V^r\setminus\delta_r(V))\to\Sigma^\infty_+V^r)$.
  The calculation of the fiber of the constant-function map in the proof of Proposition~\ref{prop:block-thom-cofiber} gives
  \[
    \Omega^\infty\Sigma\calK_r^{\st}(V)\simeq
    \hofib_*\bigl(\Omega^\infty Z\longrightarrow\Map(\Delta_r^{\ntc},\Omega^\infty Z)\bigr)
    \simeq\Map_*(G_r,\Omega^\infty Z).
  \]
  Orthogonal projection to $N=\delta_r(V)^\perp\cong V\otimes\bar\rho_r$ and the disk pair $(D(N),S(N))\hookrightarrow(N,N\setminus0)$ give an equivalence $Z\simeq\Sigma^\infty S^N$, hence $\Omega^\infty Z\simeq QS^{V\otimes\bar\rho_r}$.
  The projections and inclusions commute with permutations and with continuous families of linear isometric embeddings, which act on disk quotients by $S^{i\otimes1}$.

  Let $o_{r,V}$ be the composite
  \[
    \Conf_r^{\sub}(V)\simeq\Conf_r^{\blk}(V)\longrightarrow
    \Omega^\infty_{*,1}\Conf_r^{\blk,\st}(V)\longrightarrow
    \Omega^\infty\Sigma\calK_r^{\st}(V)\simeq
    \Map_*(G_r,QS^{V\otimes\bar\rho_r})
  \]
  of the equivalence of Lemma~\ref{lem:matching-fibre}, the stabilization units of Definition~\ref{def:extension-target}, the map in~\eqref{eq:block-cofiber} and the equivalences above.
  Applying $\Omega^\infty$ to~\eqref{eq:block-cofiber} and taking homotopy fibers over $1\in\Omega^\infty\Sph$ gives a fiber sequence
  \[
    \calQ_*\Conf_r(V)\longrightarrow
    \Omega^\infty_{*,1}\Conf_r^{\blk,\st}(V)\longrightarrow
    \Omega^\infty\Sigma\calK_r^{\st}(V).
  \]
  By Lemma~\ref{lem:matching-fibre} and naturality of the stabilization units, $o_{r,V}\circ p_r^{\sub}$ is homotopic to the unit $\Conf_r(V)\to\calQ_*\Conf_r(V)$ followed by the two maps of this fiber sequence, which gives the nullhomotopy.
  Since $V^r$ is contractible, pulling the fiber sequence back along the stabilization map $\Conf_r^{\blk}(V)\to\Omega^\infty_{*,1}\Conf_r^{\blk,\st}(V)$ gives an equivalence $\hofib_*(o_{r,V})\simeq T_r(V)$ in~\eqref{eq:block-target} that carries the lift of $p_r^{\sub}$ given by the nullhomotopy to $u_{r,V}$.
  After a choice of linear isometry $V\cong\R^d$, Corollary~\ref{cor:euclidean-block-connectivity} shows that $u_{r,V}$ is $(r(d-2)+1)$-connected.
\end{proof}
\subsection{Connectivity of the block map for closed manifolds}
\label{sec:block-connectivity}

Let $M$ be a simply connected closed smooth $d$-manifold, let $r,d\geq3$, and fix $x=(x_1,\ldots,x_r)\in\Conf_r(M)$.
Let $D$ be an oriented open disk in $M$ containing $x_1,\ldots,x_r$.
Let $N$ denote either $M$ or $D$, and recall from~\eqref{eq:unit-degrees} that $k_r=(r-1)(d-2)+1$ and $\ell_r=k_r+d-2$.

For the point $x_r$ and the punctures $x_1,\ldots,x_{r-1}$, the multirelative intersection theorem of Klein--Williams~\cite[Theorem~C]{KW} gives an $\ell_r$-connected map from $\calK_r(M)$ to a space that is equivalent to $\calZ_r(M)$ by Corollary~\ref{cor:block-thom-fiber}.
We need this connectivity for the specific map $\kappa_M\colon\calK_r(M)\to\calZ_r(M)$ of~\eqref{eq:fibre-comparison} induced by the block map.
Its homotopy fiber at the basepoint is equivalent to that of $u_{r,M}$ at $u_{r,M}(x)$, so path connectedness of $T_r(M)$ gives the same connectivity bound for $u_{r,M}$.

\begin{proposition}\label{prop:block-connectivity}
  The block map $u_{r,M}\colon\Conf_r(M)\to T_r(M)$ is $\ell_r$-connected.
\end{proposition}

We first express $\kappa_N$ as the composite of an $\ell_r$-connected map and the map of infinite loop spaces induced by a map of cofibers $\phi_N$.
By Lemma~\ref{lem:block-fiber-reduction}, the required bound at $u_{r,M}(x)$ follows if the spectrum $\fib(\phi_M)_x$ is $(\ell_r+1)$-connective.
The Klein--Williams cone theorem~\cite[Theorem~3.12]{KW} gives a second map $\gamma_N$ after pushforward to $N^r$, and we prove this bound for $\fib(\gamma_N)_x$.
With the last coordinate fixed at $x_r$, the isomorphism induced by $\kappa_D$ on $\pi_{k_r}$ gives a section of the restriction of $\phi_D$.
Its composite with the restriction of $\gamma_D$ is an equivalence, so after transport to $M^{r-1}$ its cofiber computes the fibers of both restricted maps (Lemma~\ref{lem:disk-common-section}).

Let $\Conf_r(N)_x$ and $\Conf_r^{\blk}(N)_x$ be the homotopy fibers at $x$ of the coordinate maps to $N^r$.
Let $\bar x=p_r^{\blk}(x)$, and use $x$ and $\bar x$, with the constant paths at their coordinates, as basepoints in these homotopy fibers.
Taking fibers over $x\in N^r$ gives a based map $(p_r^{\blk})_x\colon\Conf_r(N)_x\to\Conf_r^{\blk}(N)_x$ whose fiber at $\bar x$ is the original matching fiber $\calK_r(N)$.
Let $C_x(N)\coloneqq\cofib(p_r^{\blk})_x$, based at its cone point, and let
\begin{equation}\label{eq:matching-cofiber}
  \calC_r(N)\coloneqq\cofib\bigl(
    \Sigma^\infty_{N^r,+}\Conf_r(N)\longrightarrow
  \Sigma^\infty_{N^r,+}\Conf_r^{\blk}(N)\bigr)\in\Sp_{N^r},
\end{equation}
so that $(\calC_r(N))_x\simeq\Sigma^\infty C_x(N)$.
The canonical map from the suspension spectrum of the block homotopy limit to the homotopy limit of the suspension spectra lies under $\Sigma^\infty_{N^r,+}\Conf_r(N)$.
Let
\[
  \phi_N\colon\calC_r(N)\to\Sigma\calK_r^{\st}(N)
\]
be the resulting map from~\eqref{eq:matching-cofiber} to~\eqref{eq:block-cofiber}.
Let $\lambda_N$ be the composite of the fiber-to-cofiber map and the stabilization map,
\begin{equation}\label{eq:matching-stabilization-connectivity}
  \lambda_N\colon\calK_r(N)\longrightarrow\Omega C_x(N)
  \longrightarrow\Omega QC_x(N)\simeq\Omega^\infty\Sigma^{-1}(\calC_r(N))_x.
\end{equation}

\begin{lemma}\label{lem:block-fiber-reduction}
  The map $\kappa_N$ of~\eqref{eq:fibre-comparison} factors as
  \[
    \kappa_N\simeq\Omega^\infty\Sigma^{-1}(\phi_N)_x\circ\lambda_N\colon
    \calK_r(N)\longrightarrow\Omega^\infty\Sigma^{-1}(\calC_r(N))_x
    \longrightarrow\calZ_r(N).
  \]
  This factorization induces a fiber sequence
  \begin{equation}\label{eq:original-block-fiber-sequence}
    \fib(\lambda_N)\longrightarrow\hofib_{u_{r,N}(x)}(u_{r,N})\longrightarrow
    \Omega^\infty\Sigma^{-1}\fib(\phi_N)_x.
  \end{equation}
  The map $\lambda_N$ is $\ell_r$-connected.
\end{lemma}

\begin{proof}
  The commutative square defining $u_{r,N}$ in Definition~\ref{def:extension-target} is the horizontal composite of
  \[
    \begin{tikzcd}
      \Conf_r(N)\ar[r]\ar[d,"p_r^{\blk}"'] & \calQ_{N^r}\Conf_r(N)\ar[r,equal]\ar[d] & \calQ_{N^r}\Conf_r(N)\ar[d]\\
      \Conf_r^{\blk}(N)\ar[r] & \calQ_{N^r}\Conf_r^{\blk}(N)\ar[r] & \Omega^\infty_{N^r,1}\Conf_r^{\blk,\st}(N).
    \end{tikzcd}
  \]
  After taking fibers over $x$, the points $x$ and $\bar x$ split the augmentations, so the middle vertical map is $Q\bigl((p_r^{\blk})_x\bigr)$.
  Under the stable fiber--cofiber equivalence $\hofib(Qf)\simeq\Omega QC_x(N)$, the left square induces $\lambda_N$ by naturality of the fiber-to-cofiber map, and the right square induces $\Omega^\infty\Sigma^{-1}(\phi_N)_x$.
  Their composite $\kappa_N$ is the map induced by $u_{r,N}$ on homotopy fibers over $\bar x$, so its homotopy fiber is $\hofib_{u_{r,N}(x)}(u_{r,N})$, which gives~\eqref{eq:original-block-fiber-sequence}.

  The homotopy fiber $\Conf_r(N)_x$ is $(d-2)$-connected by Corollary~\ref{cor:configuration-inclusion-connectivity}.
  The map $(p_r^{\blk})_x$ is $k_r$-connected by Lemma~\ref{lem:matching-connectivity}, so $C_x(N)$ is $k_r$-connected.
  The two maps out of $\Conf_r(N)_x$ in the square defining $C_x(N)$ have connectivities $k_r$ and $d-1$, so Blakers--Massey gives connectivity $k_r+d-2=\ell_r$ for the fiber-to-cofiber map~\cite[Theorem~4.23]{Hatcher}.
  Freudenthal gives connectivity $2k_r+1$ for $C_x(N)\to QC_x(N)$, hence $2k_r$ after looping~\cite[Corollary~4.24]{Hatcher}.
  Since $\ell_r\leq2k_r$, the map $\lambda_N$ is $\ell_r$-connected.
\end{proof}

The map $\phi_N$ is a map of spectra over $N^r$, whereas the puncture cube $\Punct_\bullet(N,x)$ depends on $x$.
To apply the Klein--Williams cone theorem~\cite[Theorem~3.12]{KW} over a subspace of $N^r$, we forget the basepoint $x_r$ in $\Punct_\bullet(N,x)$ and let the punctures vary over $\Conf_{r-1}(N)$.
Let $\xi_N\colon \Conf_{r-1}(N)\times N\hookrightarrow N^r$ be the inclusion.
For $U\subseteq\finset{r-1}$, let
\begin{equation}
  X_U(N)\coloneqq\{(z_1,\ldots,z_{r-1},y)\in \Conf_{r-1}(N)\times N
  \mid y\ne z_i\text{ for every }i\in U\}.
  \label{eq:varying-puncture-cube}
\end{equation}
For $U\subseteq T$, we have $X_T(N)\subseteq X_U(N)$.
With the subsets of $\finset{r-1}$ ordered by reverse inclusion, these inclusions form an $(r-1)$-cube $X_\bullet(N)$.
Its initial vertex is $X_{\finset{r-1}}(N)=\Conf_r(N)$, and its terminal vertex is $X_\varnothing(N)=\Conf_{r-1}(N)\times N$.
The fibers of the projections $X_U(N)\to\Conf_{r-1}(N)$ over $(x_1,\ldots,x_{r-1})$ form the puncture cube $\Punct_\bullet(N,x)$ without its basepoint.

\begin{lemma}\label{lem:puncture-cube-cocartesian}
  Every square face of $X_\bullet(N)$ is homotopy cocartesian and every edge map is $(d-1)$-connected.
\end{lemma}

\begin{proof}
  The vertices of $X_\bullet(N)$ are the complements of unions of the pairwise disjoint codimension-$d$ submanifolds $\{y=z_i\}$, $i<r$, in $X_\varnothing(N)$, as in~\cite[\S4]{KW}.
  Thus the square face with terminal vertex $X_T(N)$ in the directions of distinct $i,j\notin T$ is the square of inclusions of the open cover $X_T(N)=X_{T\cup\{i\}}(N)\cup X_{T\cup\{j\}}(N)$, hence a homotopy pushout.
  Each edge map is $(d-1)$-connected by Corollary~\ref{cor:configuration-inclusion-connectivity}.
\end{proof}

\begin{lemma}\label{lem:puncture-cube-matching}
  There is an equivalence over $X_\varnothing(N)$ and under $\Conf_r(N)$
  \[
    \holim_{U\subsetneq\finset{r-1}} X_U(N)\simeq\Conf_r^{\blk}(N),
  \]
  where $\Conf_r^{\blk}(N)$ maps to $X_\varnothing(N)$ by projection to the term indexed by the graph in $\calB_r$ that is complete on $\finset{r-1}$ and has $r$ as an isolated vertex.
\end{lemma}

\begin{proof}
  For $T\subseteq\finset{r-1}$, the space $X_T(N)$ is the pullback of the Fadell--Neuwirth bundle $\Conf_{T\cup\{r\}}(N)\to\Conf_T(N)$~\cite[Theorem~3]{FadellNeuwirth} along the restriction $\Conf_{r-1}(N)\to\Conf_T(N)$.
  Taking homotopy limits over $T\subsetneq\finset{r-1}$ of these pullbacks gives
  \[
    \Conf_{r-1}(N)\times^h_{\holim_{T\subsetneq\finset{r-1}}\Conf_T(N)}
    \holim_{T\subsetneq\finset{r-1}}\Conf_{T\cup\{r\}}(N).
  \]
  Splitting the proper subsets of $\finset r$ according to whether they contain $r$ gives an equivalence from this pullback to $\Conf_r^{\sub}(N)$.
  Lemma~\ref{lem:matching-fibre} gives the equivalence to $\Conf_r^{\blk}(N)$ under $\Conf_r(N)$.
  Evaluating the right Kan extension in its proof at the graph with maximal cliques $\finset{r-1}$ and $\{r\}$ gives the two projections to $\Conf_{r-1}(N)$ and $N$, hence the map to $X_\varnothing(N)$ on both sides.
\end{proof}

By Lemma~\ref{lem:puncture-cube-matching}, the fiberwise homotopy cofiber of $p_r^{\blk}$ over $X_\varnothing(N)$ is the cofiber $C(X_\bullet(N))$ of the matching map in~\cite[Theorem~3.12]{KW}.
Let $C_{\xi_N}$ denote this cofiber, based fiberwise at the cone point, and let $\calC_{\xi_N}\coloneqq\Sigma^\infty_{X_\varnothing(N)}C_{\xi_N}$.
The projection from $\Conf_r^{\blk}(N)$ to the term indexed by the graph in Lemma~\ref{lem:puncture-cube-matching}, followed by $\xi_N$, gives the coordinate map to $N^r$ by restriction to the edgeless graph.
Since $(\xi_N)_!$ preserves cofibers and carries the fiberwise suspension-plus spectra to those over $N^r$, it gives $(\xi_N)_!\calC_{\xi_N}\simeq\calC_r(N)$ by~\eqref{eq:matching-cofiber}.

We construct the cone over $X_\varnothing(N)$ using the unbased Goodwillie tower, so that its construction commutes with transport in the base without choosing points in the homotopy fibers.
Let $\bbP^{\mathrm{u}}_k$ and $\bbP_k$ be the $k$th Goodwillie approximations of the identity on unbased and based spaces, respectively, and let $L_k$ be the $k$th derivative of the based identity.

\begin{lemma}\label{lem:unbased-principal-stage}
  For an unbased space $A$, let
  \[
    H(A)\coloneqq\Sigma\bigl(L_{r-1}\otimes
    \fib(\Sigma^\infty_+A\to\Sph)^{\otimes(r-1)}\bigr)_{h\frakS_{r-1}}.
  \]
  A natural map $\bbP^{\mathrm{u}}_{r-2}A\to\Omega^\infty H(A)$ classifies the principal fibration $\bbP^{\mathrm{u}}_{r-1}A\to \bbP^{\mathrm{u}}_{r-2}A$, so that
  \begin{equation}\label{eq:unbased-principal-stage}
    \bbP^{\mathrm{u}}_{r-1}A\simeq \bbP^{\mathrm{u}}_{r-2}A\times^h_{\Omega^\infty H(A)}*.
  \end{equation}
\end{lemma}

\begin{proof}
  The identity on unbased spaces preserves the terminal object, so the principal fibration theorem gives a natural fiber sequence $\bbP^{\mathrm{u}}_{r-1}\to\bbP^{\mathrm{u}}_{r-2}\to R$, where $R$ is an $(r-1)$-homogeneous functor with values in pointed spaces and the fiber is taken over the basepoint~\cites[Theorem~6.1.2.4]{HA}[\S3.5]{ABFJCalculus}.
  The construction of $\bbP_j$ uses joins with nonempty finite sets $U$, and the based join of a based space $X$ with $U$ is the quotient of the join $X\ast U$ by the contractible join of the basepoint with $U$.
  Hence $\bbP^{\mathrm{u}}_j$ restricts to $\bbP_j$ on based inputs.

  For a based space $X$ and $k\geq1$, let
  \[
    \bbD_k(X)\coloneqq\bigl(L_k\otimes(\Sigma^\infty X)^{\otimes k}\bigr)_{h\frakS_k}.
  \]
  The homogeneous layer formula~\cite[\S3]{Johnson}, in the notation of~\cite[equation~(5.4)]{Kosanovic}, gives $\fib(\bbP_k X\to\bbP_{k-1}X)\simeq\Omega^\infty\bbD_k(X)$.
  Thus on based inputs $\Omega R\simeq\Omega^\infty\bbD_{r-1}$, and the map $\Omega R\to\bbP_{r-1}$ of the fiber sequence is the inclusion of the layer.
  The linear extension of the reduced suspension spectrum to unbased spaces is $A\mapsto\fib(\Sigma^\infty_+A\to\Sph)$~\cite[p.~651]{GoodwillieIII}, since a basepoint splits the augmentation.
  Goodwillie's delooping and restriction theorems~\cite[Theorems~2.1 and~4.1]{GoodwillieIII} then give an equivalence $R\simeq\Omega^\infty H$ on all unbased spaces.
\end{proof}

The target of the cone involves one Thom spectrum for each puncture.
For $1\leq i<r$, let $\Th_{X_\varnothing(N)}(\nu_{y=z_i})$ be the parametrized Thom spectrum of the normal bundle of $\{y=z_i\}$, pushed forward to $X_\varnothing(N)$.
Let
\[
  T_{\xi_N}\coloneqq\Sigma^{2-r}L_{r-1}\otimes\bigotimes_{i=1}^{r-1}\Th_{X_\varnothing(N)}(\nu_{y=z_i}),
\]
where the Thom spectra are tensored over $X_\varnothing(N)$.
For $b\in X_\varnothing(N)$ and $U\subseteq\finset{r-1}$, let $X_{U,b}(N)\coloneqq\hofib_b(X_U(N)\hookrightarrow X_\varnothing(N))$.
Under the straightening equivalence of Definition~\ref{def:augmented-stabilization}, the cube $X_\bullet(N)$ over $X_\varnothing(N)$ corresponds to the functor $b\mapsto X_{\bullet,b}(N)$ from $X_\varnothing(N)$ to $(r-1)$-cubes of unbased spaces.

\begin{lemma}\label{lem:puncture-cube-cone}
  The natural maps $X_{U,b}(N)\to\bbP^{\mathrm{u}}_{r-1}X_{U,b}(N)$, for $b\in X_\varnothing(N)$ and $U\subseteq\finset{r-1}$, induce a fiberwise based map
  \[
    c_{\xi_N}\colon C_{\xi_N}\longrightarrow\Omega^\infty_{X_\varnothing(N)}T_{\xi_N}.
  \]
\end{lemma}

\begin{proof}
  Fix $N$ and $b\in X_\varnothing(N)$.
  We omit $N$ from $X_{U,b}(N)$ in this proof.
  Let $h$ be the matching map of spectra induced by the inclusions from the initial vertex,
  \[
    h\colon H(X_{\finset{r-1},b})\to
    \holim_{U\subsetneq\finset{r-1}}H(X_{U,b}).
  \]
  The identity on sources and $h$ on targets give a map of arrows from $\id_{H(X_{\finset{r-1},b})}$ to $h$.
  Taking fibers gives the right column of the square
  \begin{equation}\label{eq:principal-layer-square}
    \begin{tikzcd}
      \Omega H(X_{\finset{r-1},b})\ar[r]\ar[d,"{\Omega h}"'] & \fib(\id_{H(X_{\finset{r-1},b})})\ar[d] \\
      \Omega\bigl(\holim_{U\subsetneq\finset{r-1}}H(X_{U,b})\bigr)\ar[r] & \fib(h).
    \end{tikzcd}
  \end{equation}
  Its horizontal maps are the canonical maps from the loop spectra of the two targets to the respective fibers.
  We use the right column to construct the cone and the left column to compute its target.
  The cube $X_{\bullet,b}$ is strongly homotopy cocartesian by Lemma~\ref{lem:puncture-cube-cocartesian} and base change, so $(r-2)$-excision gives an equivalence on its $\bbP^{\mathrm{u}}_{r-2}$ matching map.
  Both fibers in the right column project to $H(X_{\finset{r-1},b})$.
  Apply $\Omega^\infty$ to this column and pull it back along the classifying map $\bbP^{\mathrm{u}}_{r-2}X_{\finset{r-1},b}\to\Omega^\infty H(X_{\finset{r-1},b})$.
  By~\eqref{eq:unbased-principal-stage}, the upper pullback is $\bbP^{\mathrm{u}}_{r-1}X_{\finset{r-1},b}$.
  The matching equivalence at stage $r-2$ and commutation of homotopy limits with pullbacks give the lower pullback as $\holim_{U\subsetneq\finset{r-1}}\bbP^{\mathrm{u}}_{r-1}X_{U,b}$.
  The stage units followed by the pullback projections thus map the original matching arrow to $\Omega^\infty\fib(\id_{H(X_{\finset{r-1},b})})\to\Omega^\infty\fib(h)$.
  Contracting the source gives the nullhomotopy on the initial vertex and hence a based map $(C_{\xi_N})_b\to\Omega^\infty\fib(h)$~\cite[proof of Theorem~3.12, (26)--(29), and Lemma~5.5]{KW}.

  To compute the target, pull the right column of~\eqref{eq:principal-layer-square} back along $0\to H(X_{\finset{r-1},b})$.
  This gives the left column, so the square is cartesian and hence cocartesian in spectra.
  We use the resulting equivalences
  \[
    \Sigma\fib(\Omega h)\xrightarrow{\simeq}\cofib(\Omega h)\xrightarrow{\simeq}\fib(h),
  \]
  where the first map is adjoint to the fiber-to-cofiber map and the second comes from the cocartesian square with $\fib(\id)\simeq0$.

  The cube of augmentation fibers $\fib(\Sigma^\infty_+X_{U,b}\to\Sph)$ has cartesian square faces and zero terminal vertex, so the singleton projections split its value at $U$ as the sum of its values at $\{i\}$ for $i\in U$.
  A summand of the $(r-1)$st tensor power indexed by a list missing $i$ is constant in direction $i$, so only lists containing every index contribute to the total fiber.
  Each such list uses each index once, and $\frakS_{r-1}$ acts freely and transitively on the lists.
  Taking homotopy orbits as in~\cite[proof of Proposition~5.2, (24)]{KW} therefore gives
  \begin{equation}\label{eq:preferred-matching-layer}
    \fib(\Omega h)\simeq L_{r-1}\otimes
    \bigotimes_{i=1}^{r-1}\fib(\Sigma^\infty_+X_{\{i\},b}\to\Sph).
  \end{equation}
  Over $X_\varnothing(N)$, suspending the $i$th augmentation fiber gives the suspension spectrum of the fiberwise unreduced suspension of $X_{\{i\}}(N)$, based at the cone tip $t=0$~\cite[\S2.3]{KW}.
  Since $X_{\{i\}}(N)$ is the complement of $\{y=z_i\}$, excision in a tubular neighborhood of this submanifold identifies that spectrum over $X_\varnothing(N)$ with $\Th_{X_\varnothing(N)}(\nu_{y=z_i})$~\cite[p.~1102]{KW}.
  Suspending the $r-1$ factors in order leaves the coefficient $\Sigma^{2-r}L_{r-1}$ in $\Sigma\fib(\Omega h)$~\cite[equations~(22) and~(26)]{KW}.
  The stage units, pullback projections and contraction used to define the cone are natural in the cube.
  The singleton projections give~\eqref{eq:preferred-matching-layer} naturally in $b$, and tubular excision is an equivalence of spectra over $X_\varnothing(N)$.
  Composing with $\Omega^\infty$ of $\fib(h)\simeq\Sigma\fib(\Omega h)\simeq(T_{\xi_N})_b$ thus gives $c_{\xi_N}$ in $\Fun(X_\varnothing(N),\Spaces_*)$.
\end{proof}

Let $c_{\xi_N}^\sharp\colon\calC_{\xi_N}\to T_{\xi_N}$ be the adjoint of the map $c_{\xi_N}$ of Lemma~\ref{lem:puncture-cube-cone}.
To match its coefficient with the graph factor of Proposition~\ref{prop:block-thom-cofiber}, let $\mathcal T_k$ be the double suspension of the order complex of the partitions of $\finset k$ other than the discrete and indiscrete ones, with $\mathcal T_2=S^1$~\cite[\S2b(i)]{Kosanovic}.
Arone--Mahowald identify Johnson's derivative spectrum $L_k$~\cite[Corollary~2.3]{Johnson} with $D\Sigma^\infty\mathcal T_k$~\cite[Theorem~2.1]{AroneMahowald}.
Dualizing the nonequivariant equivalence $\Delta_r/\Delta_r^{\ntc}\simeq\Sigma^{r-2}\mathcal T_{r-1}$ of~\cite[Lemmas~3.2--3.3]{BBLSW} gives
\[
  w_0\colon\Sigma^{2-r}L_{r-1}
  \xrightarrow{\sim} D\Sigma^\infty(\Delta_r/\Delta_r^{\ntc}).
\]
By~\eqref{eq:graph-complex-spheres}, the target is equivalent to $\bigvee_{(r-2)!}\Sph^{4-2r}$.
We use the same $w_0$ for the disk and the manifold throughout Sections~\ref{sec:block-connectivity} and~\ref{sec:disk-locality}.

\begin{lemma}\label{lem:auxiliary-cone}
  For every $b\in X_\varnothing(N)$, the spectrum $\fib(c_{\xi_N}^\sharp)_b$ is $(\ell_r+1)$-connective.
  The equivalence from the tensor product of the puncture Thom spectra to $\xi_N^*\Th_{N^r}(\nu_r|_N)$, together with $w_0$ and Proposition~\ref{prop:block-thom-cofiber}, gives an equivalence $\theta_{\xi_N}\colon T_{\xi_N}\simeq\xi_N^*(\Sigma\calK_r^{\st}(N))$.
  In particular, the composite
  \[
    \psi_{\xi_N}\coloneqq\theta_{\xi_N}\circ c_{\xi_N}^\sharp\colon\calC_{\xi_N}\to\xi_N^*(\Sigma\calK_r^{\st}(N))
  \]
  has $(\ell_r+1)$-connective fiber at every $b$.
\end{lemma}

\begin{proof}
  The cube $X_\bullet(N)$ satisfies~\cite[Hypothesis~3.9]{KW} by Lemma~\ref{lem:puncture-cube-cocartesian}, since its terminal vertex $X_\varnothing(N)$ is connected and its edges are $(d-1)$-connected.
  To check connectivity at $b$, choose a point of the initial vertex $X_{\finset{r-1},b}(N)$, which is nonempty since $\Conf_r(N)\to X_\varnothing(N)$ is $(d-1)$-connected.
  Its images give a based cube with contractible terminal vertex $X_{\varnothing,b}(N)$.
  The stage units restrict to the based units by the proof of Lemma~\ref{lem:unbased-principal-stage}.
  The matching pullbacks and the contraction of $\fib(\id)$ in~\eqref{eq:principal-layer-square} then give the based cone and its nullhomotopy as in the proof of~\cite[Theorem~3.12]{KW}.
  The edges of the fiber cube are $(d-1)$-connected by base change, so the Klein--Williams parameters are $r_i=d-2$, $\mu=d-2$ and $\Sigma=(r-1)(d-2)$.
  The $\bbP_{r-1}$ matching map, followed by the pullback projection to $\Omega^\infty(T_{\xi_N})_b$, gives the fiber sequence of~\cite[equation~(27)]{KW} through degree $1+\mu+\Sigma=\ell_r$.
  The stage unit induces an $\ell_r$-connected map on total fibers by~\cite[Proposition~5.4]{KW}, so the original matching map gives a fiber sequence through the same degree~\cite[equation~(28)]{KW}.
  Dual Blakers--Massey then gives connectivity $\ell_r+1$ for the induced map $(c_{\xi_N})_b$ from the cofiber, as in the proof of~\cite[Theorem~3.12]{KW}.

  By Lemmas~\ref{lem:matching-connectivity} and~\ref{lem:puncture-cube-matching}, the matching map over $X_\varnothing(N)$ is $k_r$-connected.
  Its pullback to $b$ is still $k_r$-connected, so its cofiber $(C_{\xi_N})_b$ is $k_r$-connected.
  The stabilization unit of this cofiber is $(2k_r+1)$-connected and its composite with $\Omega^\infty(c_{\xi_N}^\sharp)_b$ is $(c_{\xi_N})_b$.
  Since $2k_r+1>\ell_r+1$, the map $\Omega^\infty(c_{\xi_N}^\sharp)_b$ is $(\ell_r+1)$-connected.

  For $i<r$, recall the diagonal $\Delta_{ir}=\{a\in N^r\mid a_i=a_r\}$ and let $\nu_{ir}$ be its normal bundle.
  Projection to the first $r-1$ coordinates is a fibration on $N^r$ and restricts to a diffeomorphism $\Delta_{ir}\to N^{r-1}$.
  Pulling both projections back to $\Conf_{r-1}(N)$ gives a homotopy pullback of $\Delta_{ir}\to N^r$ along $\xi_N$, with upper left vertex $\{y=z_i\}$.
  Hence $\Th_{X_\varnothing(N)}(\nu_{y=z_i})\simeq\xi_N^*\Th_{N^r}(\nu_{ir})$ by base change.
  The iterated homotopy pullback of the $\Delta_{ir}$ over $N^r$ has a model consisting of $a\in N^r$ and paths from $a_i$ to $a_r$ for $i<r$.
  Including the constant paths gives a map from the small diagonal over $N^r$.
  It is a homotopy equivalence on total spaces, since we can contract each path toward its endpoint while allowing its initial point to move.
  The normal bundle of the small diagonal in $N^r$ is $\nu_r|_N\cong(TN)^{\oplus(r-1)}$, the sum of the restrictions of the $\nu_{ir}$.
  By base change and the projection formula, the tensor product over $N^r$ of the Thom spectra $\Th_{N^r}(\nu_{ir})$ is therefore the Thom spectrum $\Th_{N^r}(\nu_r|_N)$ of the small diagonal.
  Since pullback is symmetric monoidal, this gives
  \[
    T_{\xi_N}\simeq\xi_N^*\bigl(\Th_{N^r}(\nu_r|_N)\otimes \Sigma^{2-r}L_{r-1}\bigr).
  \]
  Composing with $\id\otimes w_0$ and the equivalence of Proposition~\ref{prop:block-thom-cofiber} gives $\theta_{\xi_N}$.
  Corollary~\ref{cor:block-thom-fiber} applies at every $\xi_N(b)\in N^r$, so $(T_{\xi_N})_b$ is connective, and $(\calC_{\xi_N})_b$ is a suspension spectrum.
  The bound on $\Omega^\infty(c_{\xi_N}^\sharp)_b$ therefore gives the asserted connectivity of the fiber spectrum.
\end{proof}

\begin{lemma}\label{lem:auxiliary-cone-disk-inclusion}
  Let $e\colon X_\varnothing(D)\hookrightarrow X_\varnothing(M)$ be the inclusion.
  Disk inclusion induces the vertical maps in the homotopy commutative square in $\Sp_{X_\varnothing(D)}$
  \[
    \begin{tikzcd}
      \calC_{\xi_D} \ar[r,"\psi_{\xi_D}"] \ar[d] &
      \xi_D^*(\Sigma\calK_r^{\st}(D)) \ar[d] \\
      e^*\calC_{\xi_M} \ar[r,"e^*\psi_{\xi_M}"'] &
      e^*\xi_M^*(\Sigma\calK_r^{\st}(M)).
    \end{tikzcd}
  \]
\end{lemma}

\begin{proof}
  Disk inclusion maps the functor $b\mapsto X_{\bullet,b}(D)$ on $X_\varnothing(D)$ to the restriction along $e$ of the functor $b\mapsto X_{\bullet,b}(M)$.
  The stage units, the pullbacks along the classifying maps of~\eqref{eq:unbased-principal-stage} and the contraction in~\eqref{eq:principal-layer-square} commute with this map of cubes.
  The singleton projections and the equivalences in~\eqref{eq:preferred-matching-layer} are natural for the same map.
  Over each locus $\{y=z_i\}$ in $X_\varnothing(D)$, shrink the normal disks for $M$ to lie in $X_\varnothing(D)$, so that excision commutes with disk inclusion.
  Disk inclusion preserves constant paths in the homotopy intersection and restricts the normal bundles on all the diagonals.
  Naturality of base change and the projection formula thus gives the disk map on the small-diagonal Thom factor.
  Both coefficient maps use $w_0$, so Lemma~\ref{lem:block-thom-disk-inclusion} gives the stated square after composition with $\theta_{\xi_D}$ and $e^*\theta_{\xi_M}$.
\end{proof}

To obtain a map with the same source and target as $\phi_N$, we push forward along $\xi_N$ and apply the counit of $(\xi_N)_!\dashv\xi_N^*$.
This gives
\begin{equation}\label{eq:auxiliary-block-map}
  \gamma_N\colon\calC_r(N)\xrightarrow{(\xi_N)_!\psi_{\xi_N}}
  (\xi_N)_!\xi_N^*(\Sigma\calK_r^{\st}(N))
  \longrightarrow\Sigma\calK_r^{\st}(N),
\end{equation}
where the source of $(\xi_N)_!\psi_{\xi_N}$ is written as $\calC_r(N)$ via $(\xi_N)_!\calC_{\xi_N}\simeq\calC_r(N)$.
Let $a\colon D^r\hookrightarrow M^r$ denote disk inclusion, so $a\xi_D=\xi_M e$.
Taking adjoints in Lemma~\ref{lem:auxiliary-cone-disk-inclusion} gives a homotopy commutative square from $a_!\gamma_D$ to $\gamma_M$.
On the sources, $a_!(\xi_D)_!\simeq(\xi_M)_!e_!$ carries the map induced by $e$ to the disk map $a_!\calC_r(D)\to\calC_r(M)$ of~\eqref{eq:matching-cofiber}, since both come from disk inclusion on configurations and on their block matching objects.
On the targets the square uses the disk map on the suspended stable fibers.

\begin{lemma}\label{lem:auxiliary-fiber-connectivity}
  The spectrum $\fib(\gamma_N)_x$ is $(\ell_r+1)$-connective.
\end{lemma}

\begin{proof}
  By~\cite[Proposition~3.4(4)]{ABG}, for $E\in\Sp_{N^r}$ we can write the counit $(\xi_N)_!\xi_N^*E\to E$ as the composite
  \[
    (\xi_N)_!\xi_N^*E\simeq E\otimes_{N^r}(\xi_N)_!\Sph_{X_\varnothing(N)}
    \xrightarrow{\id\otimes\epsilon}E\otimes_{N^r}\Sph_{N^r}\simeq E,
  \]
  where $\epsilon\colon(\xi_N)_!\Sph_{X_\varnothing(N)}\to\Sph_{N^r}$ is the augmentation.
  For $E=\Sigma\calK_r^{\st}(N)$, exactness of $(\xi_N)_!$ and of tensoring with $E$ gives the fiber sequence for the composite~\eqref{eq:auxiliary-block-map}
  \begin{equation}\label{eq:auxiliary-fiber-triangle}
    (\xi_N)_!\fib(\psi_{\xi_N})\longrightarrow\fib(\gamma_N)\longrightarrow
    (\Sigma\calK_r^{\st}(N))\otimes_{N^r}
    \fib(\epsilon)
    \longrightarrow\Sigma(\xi_N)_!\fib(\psi_{\xi_N}).
  \end{equation}
  The first term is $(\ell_r+1)$-connective by Lemma~\ref{lem:auxiliary-cone}, since pushforward preserves this bound.

  At $x$, the augmentation is the map $\Sigma^\infty_+\hofib_x(\xi_N)\to\Sph$, which is split by the point of $\hofib_x(\xi_N)$ given by $x\in X_\varnothing(N)$.
  Its fiber is therefore $\Sigma^\infty\hofib_x(\xi_N)$.
  The fiber $\hofib_x(\xi_N)$ is equivalent to the homotopy fiber of $\Conf_{r-1}(N)\hookrightarrow N^{r-1}$ at $(x_1,\ldots,x_{r-1})$, which is $(d-2)$-connected by Corollary~\ref{cor:configuration-inclusion-connectivity}.
  Thus this spectrum is $(d-1)$-connective.
  Corollary~\ref{cor:block-thom-fiber} shows that $(\Sigma\calK_r^{\st}(N))_x$ is $(k_r+1)$-connective, so the fiber at $x$ of the third term is $(k_r+d)$-connective, that is, $(\ell_r+2)$-connective.
  Hence $\fib(\gamma_N)_x$ is $(\ell_r+1)$-connective.
\end{proof}

It remains to relate the fibers of $\phi_N$ and $\gamma_N$.
When the last coordinate is fixed at $x_r$, the small diagonal pulls back to the single point $(x_r,\ldots,x_r)$ in $D^{r-1}$.
We use this to express the restricted target over $M^{r-1}$ as a pushforward from the disk.
Let $j_N\colon N^{r-1}\hookrightarrow N^r$ be the inclusion $z\mapsto(z,x_r)$, and let $\iota\colon D^{r-1}\hookrightarrow M^{r-1}$ be the inclusion.
Let $x'=(x_1,\ldots,x_{r-1})$, so that $j_N(x')=x$.

\begin{lemma}\label{lem:thom-fixed-last-point}
  Restrict the disk map $\Sigma\calK_r^{\st}(D)\to a^*(\Sigma\calK_r^{\st}(M))$ along $j_D$.
  Since $aj_D=j_M\iota$, its adjoint under $\iota_!\dashv\iota^*$ is an equivalence
  \begin{equation}\label{eq:fixed-last-point-pushforward}
    \iota_!j_D^*(\Sigma\calK_r^{\st}(D))
    \xrightarrow{\simeq}j_M^*(\Sigma\calK_r^{\st}(M)).
  \end{equation}
\end{lemma}

\begin{proof}
  Let $q_N\colon\{x_r\}\to N^{r-1}$ be the map with value $(x_r,\ldots,x_r)$, and consider the diagram
  \[
    \begin{tikzcd}
      \{x_r\} \ar[r,"q_N"] \ar[d,hook] & N^{r-1} \ar[r] \ar[d,"j_N"] & * \ar[d,"x_r"] \\
      N \ar[r,"\delta_r"'] & N^r \ar[r,"\operatorname{pr}_r"'] & N.
    \end{tikzcd}
  \]
  The right square and the outer rectangle are pullbacks of the fibrations $\operatorname{pr}_r$ and $\operatorname{pr}_r\circ\delta_r=\id_N$ along the point $x_r$, respectively.
  Hence the left square is homotopy cartesian.
  Choose a frame of $T_{x_r}D=T_{x_r}M$.
  Since $(\nu_r)_{x_r}\cong(T_{x_r}N)^{\oplus(r-1)}$, homotopy base change in the left square gives
  \[
    j_N^*\Th_{N^r}(\nu_r|_N)\simeq q_{N!}\Sph^{(\nu_r)_{x_r}}\simeq q_{N!}\Sph^{(r-1)d}.
  \]
  Since $\iota\circ q_D=q_M$ and the frame is the same for $D$ and $M$, the map on the restricted Thom spectra induced by $D\hookrightarrow M$ is the equivalence
  \[
    \iota_!q_{D!}\Sph^{(r-1)d}\simeq(\iota\circ q_D)_!\Sph^{(r-1)d}=q_{M!}\Sph^{(r-1)d}.
  \]
  By Lemma~\ref{lem:block-thom-disk-inclusion}, the map induced by disk inclusion on $\Sigma\calK_r^{\st}$ is this Thom map tensored with the identity on the dual graph factor, so the restrictions along $j_D$ and $j_M$ give~\eqref{eq:fixed-last-point-pushforward}.
\end{proof}

\begin{lemma}\label{lem:disk-common-section}
  There are maps $s_N\colon j_N^*(\Sigma\calK_r^{\st}(N))\to j_N^*\calC_r(N)$ for $N=D,M$ and a homotopy commutative diagram
  \begin{equation}\label{eq:original-auxiliary-fibers}
    \begin{tikzcd}
      \fib(\phi_D)_x \ar[r,"\simeq"] \ar[d] & \cofib(s_D)_{x'} \ar[d] & \fib(\gamma_D)_x \ar[l,"\simeq"'] \ar[d] \\
      \fib(\phi_M)_x \ar[r,"\simeq"] & \cofib(s_M)_{x'} & \fib(\gamma_M)_x \ar[l,"\simeq"']
    \end{tikzcd}
  \end{equation}
  whose vertical maps are induced by $D\hookrightarrow M$.
\end{lemma}

\begin{proof}
  Evaluating the restricted maps at $x'$ gives $(\phi_N)_x$ and $(\gamma_N)_x$.
  Choose an orientation-preserving diffeomorphism $D\cong\R^d$.
  By~\eqref{eq:Rd-fiber}, $(V_D)_{x'}$ is a finite wedge of sphere spectra of dimension $k_r+1$, so a self-map is determined up to homotopy by its matrix on $\pi_{k_r+1}$.
  Proposition~\ref{prop:euclidean-bottom-unit} gives an isomorphism on $\pi_{k_r}$ for $\kappa_D$, and $\lambda_D$ induces an isomorphism in that degree since $k_r<\ell_r$.
  The factorization in Lemma~\ref{lem:block-fiber-reduction} thus gives an isomorphism on $\pi_{k_r+1}$ for $(\phi_D)_x$.
  Lifting the sphere generators along $(\phi_D)_x$ therefore gives a section, which extends over the contractible base $D^{r-1}$ to a section $s_D\colon V_D\to j_D^*\calC_r(D)$ of $j_D^*\phi_D$.
  By Lemma~\ref{lem:auxiliary-fiber-connectivity}, $(\gamma_D)_x$ also induces an isomorphism on $\pi_{k_r+1}$, since $k_r+1\leq\ell_r$.
  On $\pi_{k_r+1}$ at $x'$, the section induces the inverse of $(\phi_D)_{x*}$.
  Thus $(j_D^*\gamma_D)\circ s_D$ acts invertibly on the sphere generators and is an equivalence over $D^{r-1}$.

  Over $M^{r-1}$, let $s_M$ be the composite
  \[
    V_M\xrightarrow{\simeq}\iota_!V_D\xrightarrow{\iota_!s_D}\iota_!j_D^*\calC_r(D)\longrightarrow j_M^*\calC_r(M)
  \]
  of the inverse of~\eqref{eq:fixed-last-point-pushforward}, the pushforward of $s_D$ and the map induced by disk inclusion.
  Disk inclusion gives squares for $\phi_N$ by naturality of stabilization and for $\gamma_N$ by the adjunction in~\eqref{eq:auxiliary-block-map}.
  We take the adjoint squares over $D^r$, restrict them along $j_D$ and take adjoints under $\iota_!\dashv\iota^*$.
  Conjugating the pushforwards of $(j_D^*\phi_D)\circ s_D$ and $(j_D^*\gamma_D)\circ s_D$ by~\eqref{eq:fixed-last-point-pushforward} therefore gives $(j_M^*\phi_M)\circ s_M$ and $(j_M^*\gamma_M)\circ s_M$, respectively.
  The first composite is homotopic to the identity and the second is an automorphism of $V_M$.

  For maps $V\xrightarrow{s}C\xrightarrow{f}V$ with $fs$ an equivalence, the canonical map $\fib(f)\to C\to\cofib(s)$ is an equivalence, since the section $s(fs)^{-1}$ splits $C$ as $\fib(f)\oplus V$.
  Applying this to the two restrictions gives a zigzag over $N^{r-1}$,
  \[
    \fib(j_N^*\phi_N)\xrightarrow{\simeq}\cofib(s_N)\xleftarrow{\simeq}\fib(j_N^*\gamma_N).
  \]
  By definition of $s_M$, composing $\iota_!s_D$ with the disk map on the sources gives $s_M$ composed with~\eqref{eq:fixed-last-point-pushforward}.
  Taking adjoints and then fibers and cofibers gives the vertical maps between the two zigzags.
  Evaluation at $x'$ gives~\eqref{eq:original-auxiliary-fibers}.
\end{proof}

\begin{proof}[Proof of Proposition~\ref{prop:block-connectivity}]
  For $N=M$, the first term of the fiber sequence~\eqref{eq:original-block-fiber-sequence} is $\fib(\lambda_M)$, which is $(\ell_r-1)$-connected because $\lambda_M$ is $\ell_r$-connected by Lemma~\ref{lem:block-fiber-reduction}.
  The last term $\Omega^\infty\Sigma^{-1}\fib(\phi_M)_x$ is also $(\ell_r-1)$-connected because the spectrum $\fib(\phi_M)_x$ is $(\ell_r+1)$-connective by Lemmas~\ref{lem:auxiliary-fiber-connectivity} and~\ref{lem:disk-common-section}.
  The long exact sequence of homotopy groups therefore shows that $\hofib_{u_{r,M}(x)}(u_{r,M})$ is $(\ell_r-1)$-connected.

  Since $\Conf_r(M)$ is path connected and $p_r^{\blk}$ is $k_r$-connected by Lemma~\ref{lem:matching-connectivity}, $\Conf_r^{\blk}(M)$ is path connected.
  The homotopy fiber of $T_r(M)\to\Conf_r^{\blk}(M)$ over $\bar x$ is $\calZ_r(M)$, which is path connected by Corollary~\ref{cor:block-thom-fiber}.
  Hence $T_r(M)$ is path connected, and transport along a path from $u_{r,M}(x)$ to any point of $T_r(M)$ gives an equivalence between the corresponding homotopy fibers of $u_{r,M}$.
  Every homotopy fiber is thus $(\ell_r-1)$-connected, so $u_{r,M}$ is $\ell_r$-connected.
\end{proof}
\subsection{Disk locality of the block fiber}
\label{sec:disk-locality}

Let $M$ be a simply connected closed smooth $d$-manifold with $d\geq3$, and let $r\geq3$.
Recall that $k_r=(r-1)(d-2)+1$ and $\ell_r=k_r+d-2$.
By Proposition~\ref{prop:block-connectivity}, the homotopy fiber of $u_{r,M}$ is $(\ell_r-1)$-connected.
We compare its first possible nonzero homotopy group with that of the block fiber for an open disk $D\subset M$.
When $M$ is $2$-connected, disk inclusion induces an equivariant isomorphism in degree $\ell_r$.
Part~II~\cite{IdrissiII} computes this degree-$\ell_r$ group for the disk and uses the isomorphism to determine the primary obstruction coefficient and its permutation action for $M$.

Let $N$ denote $M$ or $D$, and let $x\in\Conf_r(N)$.
The homotopy fiber $\hofib_{u_{r,N}(x)}(u_{r,N})$ is based at $x$ with the constant path at $u_{r,N}(x)$.
Since $\Conf_r(N)$ is simply connected (Section~\ref{sec:graph-configurations}), transport canonically identifies the homotopy groups of these fibers as $x$ varies.
A permutation $\sigma\in\frakS_r$ acts on these groups by permuting coordinates and then transporting from $\sigma x$ back to $x$.
For $x\in\Conf_r(D)$, let
\[
  i_x:\hofib_{u_{r,D}(x)}(u_{r,D})\longrightarrow\hofib_{u_{r,M}(x)}(u_{r,M})
\]
be the map induced by inclusion.

\begin{theorem}\label{thm:original-disk-locality}
  Let $M$ be a $c$-connected closed smooth $d$-manifold, with $d\geq3$ and $c\geq1$, let $D\subset M$ be an oriented open disk, and let $x\in\Conf_r(D)$ with $r\geq3$.
  The map $i_x$ is $(\ell_r+c-1)$-connected, and $\pi_q(i_x)$ is $\frakS_r$-equivariant for every $q\geq1$.
\end{theorem}

Fix $M$, $D$ and $x$ as in the theorem.
Since $H_d(M;\Z/2)\ne0$, we have $c\leq d-1$.
For a space or spectrum $Y(N)$ depending functorially on $N$, we call the map $Y(D)\to Y(M)$ induced by inclusion the \emph{disk map} on $Y$.

By~\eqref{eq:original-block-fiber-sequence}, $i_x$ is the disk map on the middle term of the fiber sequence
\[
  \fib(\lambda_N)\longrightarrow\hofib_{u_{r,N}(x)}(u_{r,N})
  \longrightarrow\Omega^\infty\Sigma^{-1}\fib(\phi_N)_x.
\]
We bound the disk maps on the two outer terms.
Here $\lambda_N$ is the stabilized fiber-to-cofiber map of~\eqref{eq:matching-stabilization-connectivity}, formed over $N^r$.
Stabilization of the block diagram induces the map $\phi_N\colon\calC_r(N)\to\Sigma\calK_r^{\st}(N)$.
Lemma~\ref{lem:disk-common-section} relates its fiber at $x$ to that of a second map $\gamma_N$ with the same source and target.
As in~\eqref{eq:auxiliary-block-map}, we obtain $\gamma_N$ by pushing the cone map $\psi_{\xi_N}$ forward along $\xi_N\colon X_\varnothing(N)=\Conf_{r-1}(N)\times N\hookrightarrow N^r$ and applying the counit of $(\xi_N)_!\dashv\xi_N^*$.
To bound the disk map on $\fib(\psi_{\xi_N})_x$, we use the $(r-1)$st Goodwillie approximation of the puncture cube.

For $x\in\Conf_r(N)$, the constant path at $x$ gives compatible basepoints in the homotopy fibers $X_{U,x}(N)$ of $X_U(N)\to X_\varnothing(N)$ over $x$, since $x\in X_U(N)$ for every $U\subseteq\finset{r-1}$.
Equivalently, $X_{U,x}(N)$ is the homotopy fiber of $\Punct_U(N,x)\hookrightarrow N$ at $x_r$, based at the constant path.
The resulting based cube $X_{\bullet,x}(N)$ has contractible terminal vertex $X_{\varnothing,x}(N)$.
By Lemma~\ref{lem:puncture-reduction}, the matching fiber $\calK_r(N)$ is equivalent to the total fiber of $X_{\bullet,x}(N)$.
The natural maps $X_{U,x}(N)\to\bbP_{r-1}X_{U,x}(N)$ to the Goodwillie approximations of Section~\ref{sec:block-connectivity} induce a map of total fibers
\[
  g_{r,N,x}\colon\calK_r(N)\simeq\tfib_U X_{U,x}(N)\longrightarrow\tfib_U\bbP_{r-1}X_{U,x}(N).
\]

By Lemma~\ref{lem:puncture-cube-matching}, the block matching map $p_r^{\blk}$ lies over $X_\varnothing(N)$.
Taking homotopy fibers over $x\in X_\varnothing(N)$ gives a map with source $X_{\finset{r-1},x}(N)$, homotopy fiber $\calK_r(N)$ at the image of $x$ and homotopy cofiber $(C_{\xi_N})_x$.
Let
\[
  \lambda_{\xi_N}\colon\calK_r(N)\longrightarrow\Omega(C_{\xi_N})_x
  \longrightarrow\Omega Q(C_{\xi_N})_x\simeq\Omega^\infty\Sigma^{-1}(\calC_{\xi_N})_x
\]
be the composite of the fiber-to-cofiber map and stabilization, where $(\calC_{\xi_N})_x=\Sigma^\infty(C_{\xi_N})_x$.
As in the proof of Lemma~\ref{lem:block-fiber-reduction}, the map $\lambda_{\xi_N}$ is $\ell_r$-connected.

For $N=D,M$ and $x\in\Conf_r(N)$, we will use an equivalence from the target of $g_{r,N,x}$ to $\calZ_r(N)=\Omega^\infty((\calK_r^{\st}(N))_x)$.
To obtain a map of fiber sequences under disk inclusion, we construct this equivalence and the factorization of $g_{r,N,x}$ naturally in $x$ and in $D\hookrightarrow M$.
Let $\calI$ be the Grothendieck construction of the inclusion $\Conf_r(D)\hookrightarrow\Conf_r(M)$, viewed as a diagram of $\infty$-groupoids indexed by $\Delta^1$.
Giving a functor $\calI\to\Spaces_*$ is equivalent to giving functors $F_D\colon\Conf_r(D)\to\Spaces_*$ and $F_M\colon\Conf_r(M)\to\Spaces_*$ together with a natural transformation from $F_D$ to the restriction of $F_M$ to $\Conf_r(D)$.

\begin{lemma}\label{lem:auxiliary-stage-projection}
  Using $\theta_{\xi_N}$ from Lemma~\ref{lem:auxiliary-cone}, we obtain an equivalence $\tfib_U \bbP_{r-1}X_{U,x}(N)\simeq\calZ_r(N)$ under which $g_{r,N,x}$ is homotopic to the composite
  \[
    \calK_r(N)\xrightarrow{\lambda_{\xi_N}}\Omega^\infty\Sigma^{-1}(\calC_{\xi_N})_x
    \xrightarrow{\Omega^\infty\Sigma^{-1}(\psi_{\xi_N})_x}\calZ_r(N).
  \]
  As $x$ varies over $\Conf_r(N)$ for $N=D,M$, these equivalences and homotopies assemble into an equivalence and a homotopy in $\Fun(\calI,\Spaces_*)$.
\end{lemma}

\begin{proof}
  We apply the cone construction of Lemma~\ref{lem:puncture-cube-cone} to $X_{\bullet,x}(N)$.
  Taking homotopy fibers over $x\in X_\varnothing(N)$ preserves homotopy pushouts, so $X_{\bullet,x}(N)$ is strongly homotopy cocartesian by Lemma~\ref{lem:puncture-cube-cocartesian}.
  The constant paths at the configurations $x$ give a section of the family of initial vertices and hence compatible basepoints throughout the cube.
  Disk inclusion preserves this section, so we take total fibers in $\Fun(\calI,\Spaces_*)$.
  On these based inputs the unbased stage units restrict to the based stage units, as in the proof of Lemma~\ref{lem:unbased-principal-stage}.

  Let $h$ be the matching map of the cube of spectra $U\mapsto H(X_{U,x}(N))$ in~\eqref{eq:principal-layer-square}.
  By $(r-2)$-excision the matching map of $\bbP_{r-2}X_{\bullet,x}(N)$ is an equivalence, so the inclusion of the layer into $\bbP_{r-1}X_{\bullet,x}(N)$ induces an equivalence on total fibers.
  At each vertex the basepoint gives a point in $\bbP^{\mathrm{u}}_{r-2}X_{U,x}(N)$, and the stage unit lifts it to $\bbP^{\mathrm{u}}_{r-1}X_{U,x}(N)$.
  By~\eqref{eq:unbased-principal-stage}, this lift gives a path from the value of the classifying map at that point to zero.
  With these paths, the pullback projections in the construction of Lemma~\ref{lem:puncture-cube-cone} carry the matching map of the layer to $*\to\Omega^\infty\fib(h)$ by applying $\Omega^\infty$ to~\eqref{eq:principal-layer-square}.
  On total fibers they induce $\Omega^\infty$ of the composite
  \[
    \fib(\Omega h)\xrightarrow{\simeq}\Omega\cofib(\Omega h)\xrightarrow{\simeq}\Omega\fib(h).
  \]
  The first equivalence is the stable fiber-to-cofiber map and the second is the loop of the map on cofibers induced by the horizontal arrows in the cocartesian square~\eqref{eq:principal-layer-square}.
  The cone construction uses the inverse composite to express $\Omega\fib(h)$ in terms of $\fib(\Omega h)$, so in these coordinates the projections induce the identity on the total fiber of the layer.

  Composing the stage units with those projections gives a map from the original matching arrow to the right column of~\eqref{eq:principal-layer-square} after applying $\Omega^\infty$.
  Contracting its upper vertex $\Omega^\infty\fib(\id)$ gives the specified nullhomotopy on the initial vertex.
  By Lemma~\ref{lem:puncture-cube-cone}, the resulting map on the matching cofiber $(C_{\xi_N})_x$ is $(c_{\xi_N})_x$ under the equivalence $\fib(h)\simeq(T_{\xi_N})_x$ obtained from~\eqref{eq:preferred-matching-layer} by excision in the normal disks to the puncture diagonals.
  By naturality of the fiber-to-cofiber map, under these target equivalences $g_{r,N,x}$ is homotopic to $\calK_r(N)\to\Omega(C_{\xi_N})_x$ followed by $\Omega(c_{\xi_N})_x$.
  Taking the stable adjoint of the cone and applying the fixed equivalence $\theta_{\xi_N}$ gives the stated factorization through $\lambda_{\xi_N}$.
  The projections and the contraction are natural in the cube, and the normal-disk and coefficient equivalences commute with disk inclusion over $X_\varnothing(D)$ by Lemma~\ref{lem:auxiliary-cone-disk-inclusion}.
  Restricting to the configuration families with their constant-path sections gives the equivalence and homotopy in $\Fun(\calI,\Spaces_*)$.
\end{proof}

Klein--Williams~\cite[Proposition~5.4]{KW} give the $(\ell_r-1)$-connectivity of $\fib(g_{r,N,x})$ for each $N$.
To bound the map between these fibers, we extend their layer calculation to a map of cubes.
We will use the relative bound twice, first for the $(r-1)$-cube of puncture fibers at stage $r-1$, then for the square defining the matching cofiber at stage zero.

For $s\geq1$, index $s$-cubes by the subsets of $\finset{s}$ ordered by reverse inclusion.
Let $A_\bullet$ be an $s$-cube of based spaces and let $v_i\geq2$ be integers for $i\in\finset{s}$.
For $n\geq0$, let
\[
  R_n(A)\coloneqq\fib\bigl(\tfib A_\bullet\to
  \tfib \bbP_nA_\bullet\bigr),\qquad
  b_n\coloneqq\sum_i(v_i-1)+\max(0,n+1-s)\min_i(v_i-1).
\]

\begin{lemma}\label{lem:relative-cubical-tower}
  Suppose that $A_\bullet$ is strongly homotopy cocartesian with simply connected vertices, that $A_\varnothing$ is contractible, and that $A_{\{i\}}$ is $(v_i-1)$-connected for each $i$.
  Then $R_n(A)$ is $b_n$-connected.
  Let $A_\bullet\to B_\bullet$ be a map of cubes with $B_\bullet$ satisfying the same hypotheses, and let $t\geq1$ be an integer.
  If $A_{\{i\}}\to B_{\{i\}}$ is $(v_i+t-1)$-connected for every $i$, then $R_n(A)\to R_n(B)$ is $(b_n+t)$-connected.
\end{lemma}

\begin{proof}
  For $k\geq n$, the fibers of the maps $\tfib\bbP_kA_\bullet\to\tfib\bbP_nA_\bullet$ form a tower that starts at a point for $k=n$ and converges to $R_n(A)$, since the vertices are simply connected.
  Its layer at $k>n$ is $\Omega^\infty\tfib\bbD_k A_\bullet$.
  By~\cite[Lemma~3.7 and proof of Proposition~5.2, equations~(23)--(24)]{KW}, the spectrum $\tfib\bbD_k A_\bullet$ splits as a wedge indexed by families $(m_i)_{i\in\finset{s}}$ of integers $m_i\geq1$ with $\sum_i m_i=k$, so the layer is trivial for $k<s$.
  The projections to the singleton vertices give the stable wedge decomposition of the cube, so a map of cubes acts on each summand through its singleton maps.
  The summand indexed by $(m_i)$ is obtained by smashing the $k$th derivative $L_k$ of the identity with $m_i$ copies of each $\Sigma^\infty A_{\{i\}}$ and taking homotopy orbits under $\prod_i\frakS_{m_i}$.
  Since $L_k$ is $(1-k)$-connective and homotopy orbits preserve connectivity, this summand is $(1+\sum_i m_i(v_i-1))$-connective.
  Thus the layer for $k\geq s$ is $b_{k-1}$-connected, since
  \[
    \min_{m_i\geq1,\;\sum_i m_i=k}\sum_i m_i(v_i-1)
    =\sum_i(v_i-1)+(k-s)\min_i(v_i-1)=b_{k-1}.
  \]

  For a map of cubes $A_\bullet\to B_\bullet$, filter each smash product by the number of factors in which $\Sigma^\infty A_{\{i\}}$ has been replaced by $\Sigma^\infty B_{\{i\}}$.
  In the cofiber of the map of smash products, each filtration quotient is a wedge of smash products with at least one relative factor $\cofib(\Sigma^\infty A_{\{i\}}\to\Sigma^\infty B_{\{i\}})$.
  This factor is $(v_i+t)$-connective in place of a $v_i$-connective factor, and the filtration by the number of factors is preserved by $\prod_i\frakS_{m_i}$.
  Hence the cofiber of the map on layer spectra is $(b_{k-1}+t+1)$-connective, and the map of layers is $(b_{k-1}+t)$-connected.
  At the first possible layer, $k=\max(s,n+1)$, we have $b_{k-1}=b_n$.
  Induction gives both conclusions at finite stages, and they pass to the limit since $b_{k-1}\to\infty$ and hence homotopy groups stabilize in each degree.
\end{proof}

To apply this result to the puncture cube, we need a connectivity bound for the map of puncture fibers induced by $D\subset M$.
For $1\leq s\leq r$, let $\Conf_s(N)_x$ be the homotopy fiber of $\Conf_s(N)\to N^s$ at $(x_1,\ldots,x_s)$.
For $s=r$, this is the space $\Conf_r(N)_x$ of Section~\ref{sec:block-connectivity}.

\begin{lemma}\label{lem:disk-puncture-excision}
  Let $P\subseteq\{x_1,\ldots,x_{r-1}\}$ be nonempty and let $y\in D\setminus P$.
  Disk inclusion induces a $(d+c-2)$-connected map from the homotopy fiber of $D\setminus P\hookrightarrow D$ at $y$ to the homotopy fiber of $M\setminus P\hookrightarrow M$ at $y$.
  The disk maps $\Conf_s(D)_x\to\Conf_s(M)_x$, for $1\leq s\leq r$, are $(d+c-2)$-connected, and the disk map $\calK_r(D)\to\calK_r(M)$ is $(k_r+c-1)$-connected.
\end{lemma}

\begin{proof}
  Disk inclusion gives a map $\Punct_\bullet(D,x)\to\Punct_\bullet(M,x)$ of $(r-1)$-cubes, which we view as an $r$-cube.
  For $Q'\subset Q\subseteq\{x_1,\ldots,x_{r-1}\}$, the open sets $D\setminus Q'$ and $M\setminus Q$ cover $M\setminus Q'$ with intersection $D\setminus Q$.
  Thus each square in the disk direction and a puncture direction is a homotopy pushout, as is the square filling all points of $P$ at once.
  The squares in two puncture directions are also homotopy pushouts by the open cover obtained by filling either puncture, so the $r$-cube is strongly homotopy cocartesian.
  Excision identifies $H_*(M\setminus Q,D\setminus Q)$ with $H_*(M,D)$, which vanishes in degrees at most $c$.
  By Lemma~\ref{lem:submanifold-complement-connectivity}, the edges that fill a puncture are $(d-1)$-connected and the punctured manifolds are simply connected.
  Relative Hurewicz therefore gives connectivity $c$ for the edges in the disk direction.
  Lemma~\ref{lem:puncture-reduction} gives equivalences $\calK_r(N)\simeq\tfib\Punct_\bullet(N,x)$ compatible with disk inclusion.
  Higher Blakers--Massey~\cite[Theorem~2.3]{Goodwillie} therefore gives connectivity $1-r+c+(r-1)(d-1)=k_r+c-1$ for $\calK_r(D)\to\calK_r(M)$.

  Applied to the square filling all points of $P$ at once, the same theorem gives connectivity $d+c-2$ for the map of homotopy fibers in the first assertion.
  Each of these homotopy fibers is $(d-2)$-connected by Lemma~\ref{lem:submanifold-complement-connectivity}.
  For $P=\{x_1,\ldots,x_{s-1}\}$ and $y=x_s$, they are the fibers of the Fadell--Neuwirth sequences for $\Conf_s(D)_x\to\Conf_{s-1}(D)_x$ and $\Conf_s(M)_x\to\Conf_{s-1}(M)_x$.
  Induction from $s=1$ shows that $\Conf_s(D)_x\to\Conf_s(M)_x$ is $(d+c-2)$-connected.
\end{proof}

\begin{lemma}\label{lem:disk-stage-projection}
  For $N=D,M$, the space $\fib(g_{r,N,x})$ is $(\ell_r-1)$-connected, and the disk map $\fib(g_{r,D,x})\to\fib(g_{r,M,x})$ is $(\ell_r+c-1)$-connected.
\end{lemma}

\begin{proof}
  By Lemma~\ref{lem:puncture-reduction} and the definition of $g_{r,N,x}$, $\fib(g_{r,N,x})\simeq R_{r-1}(X_{\bullet,x}(N))$, naturally under disk inclusion.
  Every vertex $X_{U,x}(N)$ is the homotopy fiber of $\Punct_U(N,x)\hookrightarrow N$ at $x_r$, so it is $(d-2)$-connected by Lemma~\ref{lem:submanifold-complement-connectivity}.
  The cube is strongly homotopy cocartesian by the proof of Lemma~\ref{lem:auxiliary-stage-projection}, and its terminal vertex is contractible.
  By Lemma~\ref{lem:disk-puncture-excision} with $P=\{x_i\}$ and $y=x_r$, the disk map on $X_{\{i\},x}$ is $(d+c-2)$-connected.
  Lemma~\ref{lem:relative-cubical-tower} with $s=n=r-1$, $v_i=d-1$ and $t=c$ gives $b_{r-1}=r(d-2)=\ell_r-1$, proving both assertions.
\end{proof}

\begin{lemma}\label{lem:relative-matching-stabilization}
  The disk maps $\fib(\lambda_D)\to\fib(\lambda_M)$ and $\fib(\lambda_{\xi_D})\to\fib(\lambda_{\xi_M})$ are $(\ell_r+c-1)$-connected.
\end{lemma}

\begin{proof}
  By~\eqref{eq:matching-stabilization-connectivity} and the proof of Lemma~\ref{lem:block-fiber-reduction}, $\lambda_N$ is the composite of the fiber-to-cofiber map $\calK_r(N)\to\Omega C_x(N)$ and the stabilization map $\Omega C_x(N)\to\Omega QC_x(N)$, which are $\ell_r$-connected and $2k_r$-connected, respectively.

  Pulling the homotopy cocartesian square defining $C_x(N)$ back along the basepoint of $C_x(N)$ gives a homotopy cocartesian square $A_\bullet(N)$ with contractible terminal vertex and singleton vertices
  \[
    A_{\{1\}}(N)=\fib\bigl(\Conf_r^{\blk}(N)_x\to C_x(N)\bigr),\qquad A_{\{2\}}(N)=\Omega C_x(N).
  \]
  The total fiber of this square is $\fib(\calK_r(N)\to\Omega C_x(N))$.
  The space $\Conf_r(N)_x$ is $(d-2)$-connected by Corollary~\ref{cor:configuration-inclusion-connectivity}, and $C_x(N)$ is $k_r$-connected by the proof of Lemma~\ref{lem:block-fiber-reduction}.
  It follows that $A_{\{2\}}(N)=\Omega C_x(N)$ is $(k_r-1)$-connected.
  Since $k_r\geq3$, the homotopy exact sequence shows that the initial vertex $\fib(\Conf_r(N)_x\to C_x(N))$ is simply connected.
  Blakers--Massey for the square defining $C_x(N)$ gives an $\ell_r$-connected map $\Conf_r(N)_x\to A_{\{1\}}(N)$, so $A_{\{1\}}(N)$ is $(d-2)$-connected.
  Since $d+c-2\leq2d-3\leq\ell_r$, this map and Lemma~\ref{lem:disk-puncture-excision} show that the disk map on $A_{\{1\}}$ is $(d+c-2)$-connected.
  For the second vertex, first compare the disk map on $\calK_r$ with the one on $\Omega QC_x$ using $\lambda_D$ and $\lambda_M$.
  Both maps $\lambda_N$ are $\ell_r$-connected, so Lemma~\ref{lem:disk-puncture-excision} gives connectivity $k_r+c-1\leq\ell_r$ for the disk map on $\Omega QC_x$.
  Stabilization $\Omega C_x(N)\to\Omega QC_x(N)$ induces isomorphisms through degree $k_r+c-1<2k_r$, so the disk map on $A_{\{2\}}$ is also $(k_r+c-1)$-connected.

  The functor $\bbP_0$ is constant at a point, so $R_0$ of this square is its total fiber.
  For $s=2$, $n=0$, $(v_1,v_2)=(d-1,k_r)$ and $t=c$, Lemma~\ref{lem:relative-cubical-tower} gives $b_0=k_r+d-3=\ell_r-1$, so the disk map on $\fib(\calK_r(N)\to\Omega C_x(N))$ is $(\ell_r+c-1)$-connected.
  The map $\fib(\calK_r(N)\to\Omega C_x(N))\to\fib(\lambda_N)$ is $(2k_r-1)$-connected by Freudenthal and the fiber sequence for the composite $\lambda_N$.
  This covers degree $\ell_r+c-1$, since $c\leq d-1$ and
  \begin{equation}\label{eq:locality-stabilization-inequality}
    2k_r-1-(\ell_r+c-1)=(r-2)(d-2)+1-c
    \geq(r-3)(d-2)\geq0.
  \end{equation}
  Comparing these maps for $D$ and $M$ proves the assertion for $\fib(\lambda_N)$.
  If $\ell_r+c-1=2k_r-1$, surjectivity in that degree follows by lifting a class in $\pi_{2k_r-1}\fib(\lambda_M)$ first to $\pi_{2k_r-1}\fib(\calK_r(M)\to\Omega C_x(M))$ and then to the corresponding group for $D$.

  For $\lambda_{\xi_N}$ the same argument applies to the map induced by $p_r^{\blk}$ on homotopy fibers over $x\in X_\varnothing(N)$.
  Its cofiber $(C_{\xi_N})_x$ is $k_r$-connected by the proof of Lemma~\ref{lem:auxiliary-cone}.
  Its source is the homotopy fiber of $N\setminus\{x_1,\ldots,x_{r-1}\}\hookrightarrow N$ at $x_r$, so Lemmas~\ref{lem:submanifold-complement-connectivity} and~\ref{lem:disk-puncture-excision} give the same absolute and relative bounds as for $\Conf_r(N)_x$.
  The preceding argument therefore gives the same $(\ell_r+c-1)$-connectivity for $\fib(\lambda_{\xi_D})\to\fib(\lambda_{\xi_M})$.
\end{proof}

\begin{proof}[Proof of Theorem~\ref{thm:original-disk-locality}]
  We first prove that the disk map on $\fib(\psi_{\xi_N})_x$ is $(\ell_r+c)$-connected.
  For $N=D,M$, let
  \[
    \lambda_{\xi_N}^\sharp\colon\Sigma^\infty\calK_r(N)\to\Sigma^{-1}(\calC_{\xi_N})_x,\qquad
    g_{r,N,x}^\sharp\colon\Sigma^\infty\calK_r(N)\to(\calK_r^{\st}(N))_x
  \]
  be the stable adjoints of $\lambda_{\xi_N}$ and of $g_{r,N,x}$ followed by the target equivalence of Lemma~\ref{lem:auxiliary-stage-projection}, respectively.
  Taking stable adjoints in the factorization of Lemma~\ref{lem:auxiliary-stage-projection} gives $g_{r,N,x}^\sharp\simeq\Sigma^{-1}(\psi_{\xi_N})_x\circ\lambda_{\xi_N}^\sharp$, hence a fiber sequence of spectra
  \begin{equation}\label{eq:auxiliary-fixed-base-triangle}
    \fib(\lambda_{\xi_N}^\sharp)\longrightarrow\fib(g_{r,N,x}^\sharp)\longrightarrow\Sigma^{-1}\fib(\psi_{\xi_N})_x
    \longrightarrow\Sigma\fib(\lambda_{\xi_N}^\sharp).
  \end{equation}
  The fiber sequences~\eqref{eq:auxiliary-fixed-base-triangle} for $D$ and $M$ are compatible with the disk maps by Lemmas~\ref{lem:auxiliary-cone-disk-inclusion} and~\ref{lem:auxiliary-stage-projection}.
  For $f=\lambda_{\xi_N}$ or $g_{r,N,x}$, the map $\fib(f)\to\Omega^\infty\fib(f^\sharp)$ is a base change of the stabilization unit $\calK_r(N)\to Q\calK_r(N)$.
  Since $\calK_r(N)$ is $(k_r-1)$-connected, Freudenthal gives connectivity $2k_r-1$ for this map.
  In both cases $\fib(f)$ is $(\ell_r-1)$-connected, by the connectivity of $\lambda_{\xi_N}$ and Lemma~\ref{lem:disk-stage-projection}.
  Its stabilization unit is therefore $(2\ell_r-1)$-connected.
  The source and target of $f^\sharp$ are $k_r$-connective by the connectivity of $\calK_r(N)$, the cofiber bound in the proof of Lemma~\ref{lem:auxiliary-cone} and Corollary~\ref{cor:block-thom-fiber}.
  Thus $\fib(f^\sharp)$ is connective, and since $2\ell_r-1\geq2k_r-1$ the adjoint $\Sigma^\infty\fib(f)\to\fib(f^\sharp)$ is $(2k_r-1)$-connected.
  By Lemmas~\ref{lem:disk-stage-projection} and~\ref{lem:relative-matching-stabilization}, the disk map on $\Sigma^\infty\fib(f)$ is $(\ell_r+c-1)$-connected.
  Since $\ell_r+c-1\leq2k_r-1$ by~\eqref{eq:locality-stabilization-inequality}, the square of adjoints for $D$ and $M$ gives the same connectivity on $\fib(f^\sharp)$, using surjectivity in the top degree.
  Taking relative cofibers in~\eqref{eq:auxiliary-fixed-base-triangle} and suspending now proves that
  \begin{equation}\label{eq:auxiliary-fixed-base-locality}
    \fib(\psi_{\xi_D})_x\longrightarrow \fib(\psi_{\xi_M})_x
    \quad\text{is }(\ell_r+c)\text{-connected}.
  \end{equation}

  To pass from $\psi_{\xi_N}$ to $\gamma_N$, we bound the disk maps on the outer terms of~\eqref{eq:auxiliary-fiber-triangle}, the fiber sequence for $\fib(\gamma_N)$.
  The first term, $(\xi_N)_!\fib(\psi_{\xi_N})$, has fiber at $x$ given by the homotopy colimit of $\fib(\psi_{\xi_N})$ over $\hofib_x(\xi_N)$.
  Since $\xi_N$ is the product of $\Conf_{r-1}(N)\hookrightarrow N^{r-1}$ with $\id_N$, this indexing space is equivalent to $\Conf_{r-1}(N)_x$, which is $(d-2)$-connected by Corollary~\ref{cor:configuration-inclusion-connectivity}.
  Choose a CW model of $\hofib_x(\xi_N)$ with one zero-cell, at the basepoint given by $x$, and all other cells in dimensions $h\geq d-1$.
  Over an $h$-cell the family is trivial, so attaching the cell contributes the relative cofiber $\Sigma^h\fib(\psi_{\xi_N})_z$ for a point $z$ of the cell, with transport entering only in the attaching map.
  Each $\fib(\psi_{\xi_N})_z$ is $(\ell_r+1)$-connective by Lemma~\ref{lem:auxiliary-cone}.
  Hence the inclusion of the fiber at $x$ into the homotopy colimit is $(\ell_r+d-1)$-connected for both $D$ and $M$.
  Since $c\leq d-1$, \eqref{eq:auxiliary-fixed-base-locality} shows that the disk map on $((\xi_N)_!\fib(\psi_{\xi_N}))_x$ is $(\ell_r+c)$-connected.

  For the counit term let $\epsilon\colon(\xi_N)_!\Sph_{X_\varnothing(N)}\to\Sph_{N^r}$ be the augmentation.
  The proof of Lemma~\ref{lem:auxiliary-fiber-connectivity} expresses the counit as $\id\otimes\epsilon$, so the third term at $x$ is $(\Sigma\calK_r^{\st}(N))_x\otimes\fib(\epsilon)_x$ with $\fib(\epsilon)_x\simeq\Sigma^\infty\hofib_x(\xi_N)$.
  By Lemma~\ref{lem:block-thom-disk-inclusion}, the disk map on $(\Sigma\calK_r^{\st}(N))_x$ is $(k_r+c)$-connected.
  The equivalence $\hofib_x(\xi_N)\simeq\Conf_{r-1}(N)_x$ and Lemma~\ref{lem:disk-puncture-excision} give connectivity $d+c-2$ for the disk map on the second factor.
  The two factors are $(k_r+1)$- and $(d-1)$-connective, respectively, by Corollary~\ref{cor:block-thom-fiber} and the connectivity of $\hofib_x(\xi_N)$.
  The two possible contributions to the cofiber of the disk map on the smash product have the same lower bound on their degrees, since
  \[
    (k_r+c+1)+(d-1)=(k_r+1)+(d+c-1)=\ell_r+c+2.
  \]
  Hence the disk map on this term is $(\ell_r+c+1)$-connected.

  The disk maps on these two terms come from the disk square for~\eqref{eq:auxiliary-block-map} and naturality of the counit.
  Taking relative cofibers in the resulting map of fiber sequences~\eqref{eq:auxiliary-fiber-triangle} shows that the disk map $\fib(\gamma_D)_x\to\fib(\gamma_M)_x$ is $(\ell_r+c)$-connected.
  To transfer this bound to $\phi_N$, Lemma~\ref{lem:disk-common-section} uses the Euclidean calculation of Proposition~\ref{prop:euclidean-bottom-unit}.
  On the disk, the block map induces $\kappa_D$ on matching fibers, and $\pi_{k_r}(\kappa_D)$ is an isomorphism.
  Since $\lambda_D$ is $\ell_r$-connected and $k_r<\ell_r$, the factorization of $\kappa_D$ in Lemma~\ref{lem:block-fiber-reduction} gives an isomorphism on $\pi_{k_r+1}$ for $(\phi_D)_x$.
  Let $j_N\colon N^{r-1}\hookrightarrow N^r$ send $z$ to $(z,x_r)$.
  Lifting the generators of the sphere summands in~\eqref{eq:Rd-fiber} gives a section $s_D$ of $j_D^*\phi_D$ over the contractible base $D^{r-1}$, and $(j_D^*\gamma_D)\circ s_D$ is an equivalence.
  Pushing $s_D$ forward along $D^{r-1}\hookrightarrow M^{r-1}$ and applying the disk map on the matching cofibers gives $s_M$ under the equivalence~\eqref{eq:fixed-last-point-pushforward}.
  At $x'=(x_1,\ldots,x_{r-1})$, the maps from $\fib(\phi_N)_x$ and $\fib(\gamma_N)_x$ to $\cofib(s_N)_{x'}$ are equivalences compatible with disk inclusion.
  Thus~\eqref{eq:original-auxiliary-fibers} gives an $(\ell_r+c)$-connected disk map on $\fib(\phi_N)_x$.
  Applying $\Omega^\infty\Sigma^{-1}$ gives an $(\ell_r+c-1)$-connected disk map on the last term of~\eqref{eq:original-block-fiber-sequence}.
  Since the disk map on $\fib(\lambda_N)$ is $(\ell_r+c-1)$-connected by Lemma~\ref{lem:relative-matching-stabilization}, it follows that $i_x$ is $(\ell_r+c-1)$-connected.

  For $\sigma\in\frakS_r$, choose a path in $\Conf_r(D)$ from $\sigma x$ to $x$ and use its image for transport in $\Conf_r(M)$.
  Disk inclusion commutes with permutations of the vertices of the block graphs and with transport along these paths, so $\pi_q(i_x)$ is $\frakS_r$-equivariant.
\end{proof}
\section{Homotopy invariance}
\label{sec:uniform-applications}

Let $f:M\simeq N$ be a homotopy equivalence of $c$-connected closed smooth $d$-manifolds, where $d\geq3$ and $c\geq1$.
For $c\geq2$, the dimension and connectivity bounds of the preceding sections show that the obstruction groups for extending the two-point equivalence vanish up to arity $c$.
This proves Theorem~\ref{thm:A} once we construct the stabilization homotopy at the start of the induction.

Let $q=\max(2,c)$.
To recover a Postnikov truncation for larger configurations, we use the configuration diagram up to arity $q$ and the compatible stable coalgebra up to arity $q+1$ (Section~\ref{sec:postnikov}).
This gives Theorem~\ref{thm:postnikov-comparisons} in every arity, including the case $c=1$.
When $c\geq2$, Theorem~\ref{thm:A} also gives invariance of the full configuration space of a chordal graph whose cliques have at most $c$ vertices (Theorem~\ref{thm:chordal-invariance}).

\subsection{Proof of Theorem~\ref{thm:A}}
\label{sec:main-proof}

The induction starts with Schultz's equivariant equivalence of two-point configuration spaces.
To construct the required homotopy from its fiberwise stabilization to the equivalence given by duality, we decompose the ambient product into a neighborhood of the diagonal and its exterior (Proposition~\ref{prop:two-point-marking}).
Equivariant lifting then extends the equivalence and its stabilization homotopy up to arity $c$, as required for Theorem~\ref{thm:A}.

Let $\alpha=\alpha_\bullet(f)$ denote the augmented stable equivalence of Proposition~\ref{prop:stable-comparison-diagram}, and let $\alpha_\Gamma=\alpha_\Gamma(f)$ denote its extension~\eqref{eq:stable-graph-comparison} to a graph $\Gamma$.

A \emph{compact triad} $(B;P_0,C)$ is a decomposition $B=P_0\cup_J C$ into compact codimension-zero submanifolds with common boundary $J$.
We call $C$ the \emph{exterior} of $P_0$.
A homotopy equivalence of triads gives an equivalence between their squares of inclusions from $J$ through $P_0$ and $C$ to $B$.

\begin{lemma}[{\cite[Theorem~A and proof of Theorem~2.1]{Schultz}}]
  \label{lem:schultz-input}
  Let $f:M\simeq N$ be a homotopy equivalence of simply connected closed smooth $d$-manifolds, with $d\geq3$.
  Let $D_N\subset N^2$ be a closed $\frakS_2$-invariant tubular neighborhood of $\Delta_N$ with exterior $C_{D_N}$.
  There is an $\frakS_2$-invariant compact triad $(M^2;P,C_P)$ with $\Delta_M\subset\interior P$ and an $\frakS_2$-equivariant homotopy equivalence of triads
  \[
    \varphi:(M^2;P,C_P)\longrightarrow(N^2;D_N,C_{D_N}).
  \]
  On the ambient products there is an equivariant homotopy $H:\varphi\simeq f^2$.
  Moreover, there is a closed $\frakS_2$-invariant tubular neighborhood $D\subset\interior P$ of $\Delta_M$ such that $P\setminus\interior D$ is equivariantly diffeomorphic to $\partial D\times[0,1]$.
\end{lemma}

Here $D_N$ retracts onto $N$, and its boundary is an $S^{d-1}$-bundle over $N$.
Radial retraction shows that the inclusion $i_N:C_{D_N}\hookrightarrow\Conf_2(N)$ is an equivariant homotopy equivalence.
By Corollary~\ref{cor:configuration-inclusion-connectivity}, the exterior is therefore simply connected.
The free $h$-cobordism in Schultz's proof lies between $\partial D$ and $\partial P$.
Its quotient has fundamental group $\frakS_2$ since $\partial D$ is simply connected, and is a product by the smooth $s$-cobordism theorem since $2d\geq6$ and $\operatorname{Wh}(\frakS_2)=0$.

We next relate the equivalence on exteriors to the induced equivalence on relative cofibers by duality.
For the induction, the homotopy expressing this relation must respect the augmentations.
For a finite group $G$ acting smoothly on $B$ and preserving the triad, spectra over $B$ with coherent $G$-action form the category $\Fun(B_{hG},\Sp)$ of Section~\ref{sec:normalized-duality}.
An object of the slice category $\Fun(B_{hG},\Sp)_{/\Sph_B}$ is such a spectrum with an augmentation to $\Sph_B$.
A morphism in the slice consists of a map of these spectra and a homotopy in $\Fun(B_{hG},\Sp)$ between the source augmentation and the composite with the target augmentation.

\begin{lemma}
  \label{lem:triad-marking}
  Let $h:(B;P_0,C)\simeq(B';P'_0,C')$ be an $\frakS_2$-equivariant homotopy equivalence of invariant compact triads in connected closed smooth $\frakS_2$-manifolds.
  It induces an equivalence $\Phi:\calU_B(P_0)\xrightarrow{\simeq}h^*\calU_{B'}(P'_0)$ of relative cofibers.
  Under the geometric duality of Lemma~\ref{lem:relative-complement-duality}, there is a homotopy
  \[
    \Sigma^\infty_{B,+}(h|_C)\simeq(\frakD_B\Phi)^{-1}
  \]
  of maps from $\Sigma^\infty_{B,+}C$ to $h^*\Sigma^\infty_{B',+}C'$ in $\Fun(B_{h\frakS_2},\Sp)_{/\Sph_B}$.
\end{lemma}

\begin{proof}
  Let $p:B\to*$, $U\coloneqq\calU_B(P_0)$ and $Z\coloneqq\Sigma^\infty_{B,+}C$.
  Let $u:\Sph_B\to U$ be the quotient map and let $a_Z:Z\to\Sph_B$ be the augmentation.
  Excision gives an equivalence $U\simeq\cofib(\Sigma^\infty_{B,+}J\to Z)$ for the inclusion $J\subset C$.
  From the diagonal of this pair we obtain the relative diagonal $\delta$ and its counit homotopy
  \[
    \delta:U\longrightarrow U\otimes_B Z,
    \qquad (1_U\otimes a_Z)\delta\simeq1_U.
  \]
  The counit homotopy comes from projection onto the first coordinate of the diagonal, and is natural together with the quotient and excision maps.

  Let $\eta_B:\Sph\to p_!I_B$ correspond to $\id_{I_B}$ under~\eqref{eq:duality-mates} applied to $\Sph_B$ with $E=I_B=D_B\Sph_B$.
  Equivalences of bases transport this dual pair and its identity, so $h$ carries $\eta_B$ to $\eta_{B'}$ coherently with the involution.
  Under the normalization of Section~\ref{sec:normalized-duality}, $\eta_B$ is the absolute Pontryagin--Thom coevaluation.
  Boundary Atiyah duality for $(C,J)$, pushed along $C\to B$, gives the dual pair $(U,I_B\otimes_B Z)$ \cite[Theorems~18.7.2 and~17.3.3]{MS} with coevaluation
  \begin{equation}
    \Sph\xrightarrow{\eta_B}p_!I_B
    \xrightarrow{p_!(1\otimes u)}p_!(I_B\otimes_B U)
    \xrightarrow{p_!(1\otimes\delta)}p_!(I_B\otimes_B U\otimes_B Z).
    \label{eq:relative-triad-coevaluation}
  \end{equation}
  To see the augmentation homotopy, use the same invariant normal tube for $B$ and the pair $(B,P_0)$ in~\cite[Theorem~18.5.1 and~(18.8.1)]{MS}.
  In the relative factor the quotient by $P_0$ induces $u$.
  After excision to $(C,J)$, each surviving normal vector lies over $c\in B\setminus P_0$ and contributes $(c,c)$ with the constant path at $c$, giving $\delta$.
  The inclusion $B\setminus P_0=\interior C\hookrightarrow C$ is an equivalence over $B$ by an invariant collar, so this collapse represents the relative-complement coevaluation of Lemma~\ref{lem:relative-complement-duality}.

  In this same model $a_Z$ forgets the second copy of $c$.
  First projection on the diagonal of $(C,J)$ is the identity before passage to cofibers, so the resulting path to $p_!(1\otimes u)\eta_B$ is the counit homotopy above.
  The endpoint is the mate of $\frakD_Bu$ by~\eqref{eq:duality-mates}, so this path gives the geometric duality equivalence $\frakD_B U\simeq Z$ over $\Sph_B$.
  The triad map $h$ preserves $u$, $\delta$ and its counit homotopy, so taking mates in the equivariant slice gives the asserted homotopy.
\end{proof}

\begin{proposition}
  \label{prop:two-point-marking}
  Let $f:M\simeq N$ be a homotopy equivalence of simply connected closed smooth $d$-manifolds, with $d\geq3$.
  Then there is an equivalence realizing $\alpha$ up to arity two over $f$ in $\FI$, in the sense of Definition~\ref{def:full-marked-cones}.
\end{proposition}

\begin{proof}
  Choose $\varphi$, $H:\varphi\simeq f^2$ and $D\subset\interior P$ as in Lemma~\ref{lem:schultz-input}.
  Radial deformation in $D\setminus\Delta_M$ followed by retraction across the product collar $P\setminus\interior D$ shows that the inclusion $i_M:C_P\hookrightarrow\Conf_2(M)$ is an equivariant equivalence over $M^2$.
  Taking the inverse of $i_M$ over $M^2$ and transporting along $H$ gives
  \[
    g_2=H_*(i_N\circ\varphi|_{C_P}\circ i_M^{-1}).
  \]

  Let $\theta_\varphi$ and $\Phi$ be the maps of relative cofibers induced by $\varphi$ on the diagonals and on $P\to D_N$, respectively.
  The inclusions $\Delta_M\subset P$ and $\Delta_N\subset D_N$ give a commutative square from $\theta_\varphi$ to $\Phi$ under the units.
  By Lemma~\ref{lem:relative-complement-duality} and the collar equivalences from the proof of Lemma~\ref{lem:triad-marking}, the normalized duals of these inclusions of pairs are the stabilizations of $i_M$ and $i_N$ over the augmentations.
  Dualizing the square and applying Lemma~\ref{lem:triad-marking} to $\varphi|_{C_P}$ therefore gives the first homotopy in
  \[
    \Sigma^\infty_+g_2\simeq H_*\bigl((\frakD_{M^2}\theta_\varphi)^{-1}\bigr)
    \simeq (\frakD_{M^2}\theta_{K_2})^{-1}=\alpha_{K_2}.
  \]
  The second homotopy comes from $H$ on diagonal pairs, since each $H_t$ preserves the fixed-point sets, and the last equality is the definition of $\alpha_{K_2}$ in Proposition~\ref{prop:stable-comparison-diagram}.
  This gives the equivariant augmented homotopy $h_2$.
  Projecting the ambient homotopy of $g_2$ onto the two coordinates gives the two forgetful homotopies exchanged by the transposition.
  Up to arity two the stable structure maps are the permutations and the augmentations, as observed after Definition~\ref{def:full-marked-cones}.
  Together with $\id_*$ in arity zero and $f$ in arity one, these data give $(g_2,h_2)\in\scrM_2^{\FI}(f)$.
\end{proof}

\begin{proof}[Proof of Theorem~\ref{thm:A}]
  \phantomsection
  \label{proof:configuration-diagrams}
  Since $c\geq2$, the manifolds $M$ and $N$ are simply connected, so Proposition~\ref{prop:two-point-marking} gives $m_2=(g_2,h_2)\in\scrM_2^{\FI}(f)$.
  For $3\leq r\leq c$, let $m=(g,h)\in\scrM_{r-1}^{\FI}(f)$ be the pair at the preceding stage.
  By Propositions~\ref{prop:homotopy-dimension} and~\ref{prop:block-connectivity}, the space $\Conf_r(M)$ has homotopy dimension at most $D_r$ and the block map $u_{r,N}$ is $\ell_r$-connected, where $D_r-\ell_r=r-c\leq0$.
  Homotopy pullback preserves this connectivity bound for $(f^r)^*u_{r,N}$.
  Since $\Conf_r(M)$ is simply connected (Section~\ref{sec:graph-configurations}) and has finite free $\frakS_r$-CW type (Lemma~\ref{lem:finite-free-model}), Proposition~\ref{prop:equivariant-lifting} with $R=\Z$ gives an equivariant homotopy lift of $t_r(m)u_{r,M}$ along $(f^r)^*u_{r,N}$.
  Composing the lift homotopy with the target projection to $M^r$ gives the ambient homotopy for the lift over $M^r$.
  By Lemma~\ref{lem:marked-extension}, this lift extends $m$ to a pair in $\scrM_r^{\FI}(f)$.
  Induction gives the asserted equivalence over $f^S$ up to arity $c$.
  For $r\leq c$ and $G\leq\frakS_r$, taking $G$-homotopy orbits gives $\Conf_r(M)/G\simeq\Conf_r(N)/G$ since both actions are free.
\end{proof}
\subsection{Reconstruction from bounded arity}
\label{sec:postnikov}

Let $A$ be a simply connected closed smooth $d$-manifold with $d\geq3$, and fix $q\geq2$ and $\XI\in\{\FI,\OI\}$.
We keep the configuration spaces of $A$ up to arity $q$, use the extension targets in arity $q+1$, and take homotopy limits over subsets with at most $q+1$ elements.
The resulting diagram recovers the $(q+1)(d-2)$-Postnikov truncations in every arity.
For a chordal graph a different homotopy limit, taken over its cliques, recovers the full graphical configuration space.

\begin{definition}\label{def:postnikov-models}
  Let $\sfC^{(q)}(A)$ be the diagram on $\XI_{\leq q+1}^{\op}$ defined by
  \begin{equation}\label{eq:postnikov-bounded-diagram}
    \sfC^{(q)}_S(A)\coloneqq
    \begin{cases}
      \Conf_S(A),&|S|\leq q,\\
      T_S(A),&|S|=q+1.
    \end{cases}
  \end{equation}
  For $|V|=q+1$, the projection $T_V(A)\to\Conf_V^{\blk}(A)\simeq\Conf_V^{\sub}(A)$ gives the restrictions to proper subsets of $V$, and by Lemma~\ref{lem:matching-fibre} their composites with $u_{V,A}$ agree up to coherent homotopy with the usual coordinate restrictions.
  The identities up to arity $q$ and the block map in arity $q+1$ define a natural transformation $\Conf_{\bullet\leq q+1}(A)\to\sfC^{(q)}(A)$.
  For $R\in\XI$, let the homotopy right Kan extension be
  \begin{equation}\label{eq:postnikov-kan-extension}
    \hatC^{(q)}_R(A)\coloneqq\holim_{S\subseteq R,\;|S|\leq q+1}\sfC^{(q)}_S(A).
  \end{equation}
  The composites $\Conf_R(A)\to\Conf_S(A)\to\sfC^{(q)}_S(A)$ give a map natural in $R\in\XI^{\op}$:
  \begin{equation}\label{eq:postnikov-natural-map}
    v_{A,R}:\Conf_R(A)\to\hatC^{(q)}_R(A).
  \end{equation}
\end{definition}

To construct the extension targets in arity $q+1$, it suffices to know the following data for $A$.
\begin{enumerate}[label=\textup{(\roman*)},ref=\roman*]
  \item\label{itm:bounded-unstable} The configuration diagram $\Conf_\bullet(A)$ on $\XI_{\leq q}^{\op}$, over the products $A^S$.
  \item\label{itm:bounded-stable} The augmented parametrized $\HF^{\XI}_{\leq q+1}$-coalgebra $\Sigma^\infty_+\Conf(A)$ in $\Sp^{\aug}_\bullet$.
  \item\label{itm:bounded-identification} A specified equivalence $\iota_A$ of augmented parametrized $\HF^{\XI}_{\leq q}$-coalgebras from the stabilization of the configuration diagram in~\textup{(\ref{itm:bounded-unstable})} to the restriction of the stable coalgebra in~\textup{(\ref{itm:bounded-stable})} up to arity $q$.
\end{enumerate}
Here we view the configuration diagram as a coalgebra by Corollary~\ref{lem:cartesian-coalgebras} before stabilizing it.
For the model of Definition~\ref{def:postnikov-models}, $\iota_A$ is the canonical coalgebra equivalence.

Let $f:M\simeq N$ be a homotopy equivalence between such manifolds.
An equivalence of these data over $f$ consists of an equivalence $g$ of the configuration diagrams in~\textup{(\ref{itm:bounded-unstable})} and an equivalence $\gamma$ of the stable coalgebras in~\textup{(\ref{itm:bounded-stable})}, both over the product maps $f^S$, together with a specified homotopy of augmented parametrized $\HF^{\XI}_{\leq q}$-coalgebra maps over $f^\bullet$
\[
  h:\iota_N\circ\Sigma^\infty_+g \simeq (\gamma|_{\leq q})\circ\iota_M.
\]

\begin{proposition}\label{prop:bounded-arity-reconstruction}
  The data \textup{(\ref{itm:bounded-unstable})}--\textup{(\ref{itm:bounded-identification})} determine $\hatC^{(q)}(A)$ up to equivalence over $A^\bullet$.
  Every equivalence of these data over $f:M\simeq N$ induces an equivalence $\hatC^{(q)}(M)\simeq(f^\bullet)^*\hatC^{(q)}(N)$ in $\Fun(\XI^{\op},\Spaces)$ over $M^\bullet$.
\end{proposition}

\begin{proof}
  Let $V$ be a set of size $q+1$.
  Every block of a proper block graph on $V$ has at most $q$ vertices, and so does every clique, since it lies in a block.
  Lemma~\ref{lem:clique-reconstruction} therefore recovers the diagram $\Gamma\mapsto\Conf_\Gamma(A)$ on $\calB_V$ from~\textup{(\ref{itm:bounded-unstable})}.
  To recover the stable diagram $\Gamma\mapsto\Sigma^\infty_{A^V,+}\Conf_\Gamma(A)$, we use the external smash products of Lemma~\ref{lem:glued-configurations} and the restriction of~\textup{(\ref{itm:bounded-stable})} up to arity $q$.
  The homotopy limits of the two diagrams are $\Conf_V^{\blk}(A)$ and $\Conf_V^{\blk,\st}(A)$, respectively.
  The units of stabilization, followed by the equivalence~\textup{(\ref{itm:bounded-identification})}, give the map $\Conf_V^{\blk}(A)\to\Omega^\infty_{A^V,1}\Conf_V^{\blk,\st}(A)$ in~\eqref{eq:block-target}.
  The coalgebra~\textup{(\ref{itm:bounded-stable})} in arity $q+1$ gives the map from $\calQ_{A^V}\Conf_V(A)$ to the same space, and the homotopy pullback of these two maps is $T_V(A)$.
  Its projection to $\Conf_V^{\blk}(A)$ gives the cone of restrictions to proper subsets of $V$.
  We have thus recovered the diagram $\sfC^{(q)}(A)$ of~\eqref{eq:postnikov-bounded-diagram}.

  An equivalence of the data for $M$ and $N$ induces an equivalence of the spans defining $T_V(M)$ and $(f^V)^*T_V(N)$ as in the proof of Proposition~\ref{prop:block-clique-model}.
  Naturality of the stable glued diagram on $\calB_V^+$ gives the square for the arrow out of $\calQ_{A^V}\Conf_V(A)$, while $h$ gives the square for the arrow out of $\Conf_V^{\blk}(A)$.
  As in that proposition, the induced equivalences of extension targets are natural in bijections in $\XI$ and respect the cones of restrictions to proper subsets via $g$.
  They therefore extend $g$ to an equivalence $\sfC^{(q)}(M)\simeq(f^\bullet)^*\sfC^{(q)}(N)$ over $M^\bullet$.
  It remains to take the homotopy limits defining the models over the ambient products.
  Pullback along $f^R$ preserves these limits, since it is an equivalence from the slice category over $N^R$ to the slice category over $M^R$.
\end{proof}

\begin{proposition}\label{prop:postnikov-model-connectivity}
  For every $R\in\XI$, the map $v_{A,R}:\Conf_R(A)\to\hatC^{(q)}_R(A)$ is $\ell_{q+1}$-connected.
  Consequently $v_A$ induces an equivalence
  \[
    P_{\ell_{q+1}-1}\Conf_\bullet(A)\simeq P_{\ell_{q+1}-1}\hatC^{(q)}(A)
    \quad\text{in }\Fun(\XI^{\op},\Spaces).
  \]
\end{proposition}

\begin{proof}
  Fix $R\in\XI$ and let $L_s(R)\coloneqq\holim_{S\subseteq R,\;|S|\leq s}\Conf_S(A)$ for $s\geq0$.
  This is stage $s$ of the Goodwillie--Weiss embedding tower for the finite source $R$~\cite[\S2]{GoodwillieWeiss}.
  Factor $v_{A,R}$ as
  \[
    \Conf_R(A)\longrightarrow L_{q+1}(R)\longrightarrow \hatC^{(q)}_R(A),
  \]
  where the first arrow is given by restrictions and the second is induced by the natural transformation of Definition~\ref{def:postnikov-models}.
  If $|R|\leq q+1$, the first arrow is an equivalence because $R$ is initial in the indexing poset.
  Otherwise, starting with $\Conf_R(A)\simeq L_{|R|}(R)$, we successively restrict from $L_s(R)$ to $L_{s-1}(R)$ until we reach $L_{q+1}(R)$.
  Adjoining the subsets of size $s$ to those of size at most $s-1$ gives the homotopy pullback
  \[
    L_s(R)\simeq
    L_{s-1}(R)\times^h_{\prod_{|S|=s}\Conf_S^{\sub}(A)}
    \prod_{|S|=s}\Conf_S(A),
  \]
  for $s\geq2$, where the products run over the subsets $S\subseteq R$ of size $s$.
  By Lemmas~\ref{lem:matching-fibre} and~\ref{lem:matching-connectivity}, each $p_S^{\sub}$ with $|S|=s$ is $k_s$-connected, hence $k_{q+2}$-connected for $s\geq q+2$.
  It follows from these pullbacks that the first arrow is $\ell_{q+1}$-connected, since $k_{q+2}=\ell_{q+1}=(q+1)(d-2)+1$ by~\eqref{eq:unit-degrees}.
  The two diagrams agree on subsets of size at most $q$, so in the pullback for $s=q+1$ the second arrow replaces each factor $\Conf_V(A)$ by $T_V(A)$ via its block map.
  The second arrow is therefore a homotopy pullback of the product of the block maps $u_{V,A}$ over the subsets $V\subseteq R$ of size $q+1$.
  Each block map is $\ell_{q+1}$-connected by Proposition~\ref{prop:block-connectivity}.
  Hence $v_{A,R}$ is $\ell_{q+1}$-connected and induces an equivalence after applying $P_{\ell_{q+1}-1}$.
\end{proof}

\begin{proposition}\label{prop:postnikov-propagation}
  Let $f:M\simeq N$ be a homotopy equivalence of simply connected closed smooth $d$-manifolds, where $d\geq3$, and let $q\geq2$ and $\XI\in\{\FI,\OI\}$.
  Fix $m=(g,h)\in\scrM_q^{\XI}(f)$ as in Definition~\ref{def:full-marked-cones}.
  There is a zigzag, natural in $R\in\XI^{\op}$, fitting into the following diagram, which commutes up to coherent homotopy:
  \[
    \begin{tikzcd}
      \Conf_R(M)\ar[r,"v_{M,R}"]\ar[d]&
      \hatC^{(q)}_R(M)\ar[r,"\sim"]\ar[d]&
      \hatC^{(q)}_R(N)\ar[d]&
      \Conf_R(N)\ar[l,"v_{N,R}"']\ar[d]\\
      M^R\ar[r,equal]&M^R\ar[r,"f^R","\sim"']&N^R&N^R\ar[l,equal]
    \end{tikzcd}
  \]
\end{proposition}

\begin{proof}
  Apply Proposition~\ref{prop:bounded-arity-reconstruction} to $g$ and the restriction of $\alpha$ up to arity $q+1$.
  The homotopy $h$ gives the required compatibility, so we obtain the middle equivalence over $f^R$, naturally in $R$.
\end{proof}

\begin{proof}[Proof of Theorem~\ref{thm:postnikov-comparisons}]
  \phantomsection
  \label{proof:postnikov-comparisons}
  Let $q\coloneqq\max(2,c)$.
  Proposition~\ref{prop:two-point-marking} gives an FI equivalence realizing $\alpha$ up to arity two over $f$, since $M$ and $N$ are simply connected.
  For $c\geq3$, the induction in the proof of Theorem~\ref{thm:A} extends it up to arity $c$.
  Applying $P_j$ with $j=(q+1)(d-2)=\ell_{q+1}-1$ turns every map in the zigzag of Proposition~\ref{prop:postnikov-propagation} into an equivalence in $\Fun(\FI^{\op},\Spaces)$ ($v_{M,R}$ and $v_{N,R}$ are $\ell_{q+1}$-connected by Proposition~\ref{prop:postnikov-model-connectivity}).
  For $G\leq\frakS_r$, taking homotopy orbits in arity $r$ preserves the connectivity of the outer maps by the fiber sequences $X\to X_{hG}\to BG$.
  Since $G$ acts freely on both configuration spaces, their homotopy orbits are equivalent to their quotients, so applying $P_j$ gives the quotient equivalence.
\end{proof}

\begin{theorem}\label{thm:chordal-invariance}
  Let $f:M\simeq N$ be a homotopy equivalence of $c$-connected closed smooth $d$-manifolds, where $d\geq3$ and $c\geq2$.
  Let $\Gamma$ be a finite chordal graph with clique number at most $c$, that is, with at most $c$ vertices in each clique.
  Then there is an equivalence $\Conf_\Gamma(M)\simeq\Conf_\Gamma(N)$ lying over the product map $f^{V(\Gamma)}$.
  These equivalences are coherent under edge deletions between such chordal graphs and under injections of vertex sets that carry each edge to an edge.
  In particular, they commute coherently with graph automorphisms and induce equivalences on homotopy orbits for every group of graph automorphisms.
\end{theorem}

\begin{proof}
  \label{proof:uniform-chordal}
  Every clique of $\Gamma$ has at most $c$ vertices, so Theorem~\ref{thm:A} gives an equivalence over $f^S$ at each clique $S$, natural in injections.
  Taking limits over the cliques gives the equivalence over $f^{V(\Gamma)}$, natural under edge deletions and edge-preserving injections by Lemma~\ref{lem:clique-reconstruction}.
\end{proof}
\section{Choices and families of equivalences}
\label{sec:choices-families}

Let $f:M\simeq N$ be a homotopy equivalence between $c$-connected closed smooth $d$-manifolds, where $c\geq2$ and $d\geq3$.
Fix $\XI\in\{\FI,\OI\}$ and $2\leq q\leq c$, and let $\alpha=\alpha_\bullet(f)$ be the stable coalgebra equivalence of Proposition~\ref{prop:stable-comparison-diagram}.
We prove that the space $\scrM_q^{\XI}(f)$ of equivalences over $f$ realizing $\alpha$ up to arity $q$ (Definition~\ref{def:full-marked-cones}) is $(c-q-1)$-connected.
Let $f_b:M\simeq N$ vary over a finite CW complex $B$ of dimension at most $c-q$.
Given a family of pairs $(g_b,h_b)\in\scrM_q^{\XI}(f_b)$ on a subcomplex, we extend the equivalences $g_b$ and their chosen stabilization homotopies $h_b$ together over $B$.
Each extension gives a family of equivalences between the diagrams $P_{(q+1)(d-2)}\Conf_\bullet(M)$ and $P_{(q+1)(d-2)}\Conf_\bullet(N)$ in $\Fun(\XI^{\op},\Spaces)$.
For smooth fiber bundles, fiber-homotopy triviality of the bundle does not imply that of its configuration bundles: for odd $d\geq3$, we construct a fiber-homotopy trivial smooth $S^d$-bundle whose fiberwise $r$-point configuration bundles, for $r\geq3$, are not fiber-homotopy trivial even after applying $P_{2d-3}$ to the fibers.

\subsection{Equivalences between fixed manifolds}

In the induction proving Theorem~\ref{thm:A}, the possible lifts at each step form the space of sections of a fibration over a quotient of the ordered configuration space.

\begin{lemma}[{\cite[Ch.~VI, Theorems~6.5, 6.11 and~6.13]{WhiteheadElements}}]
  \label{lem:section-space-connectivity}
  Let $E\to B$ be a fibration over a finite CW complex $B$ of cohomological dimension at most $D$ for all local systems.
  Suppose that every fiber $F$ of $E\to B$ is $(a-1)$-connected, where $a\geq2$ and $D\leq a$.
  Then the space of sections is $(a-D-1)$-connected.
  If $a=D$, its set of path components is a torsor for $H^a(B;\pi_aF)$.
\end{lemma}

\begin{proposition}
  \label{prop:marked-comparison-connectivity}
  The space $\scrM_q^{\XI}(f)$ is $(c-q-1)$-connected.
  In particular, $\scrM_c^{\XI}(f)$ is nonempty, and $\scrM_q^{\XI}(f)$ is path-connected for $q<c$.
\end{proposition}

\begin{proof}
  We describe $\scrM_2^{\XI}(f)$ and the homotopy fibers of the restriction maps $\scrM_r^{\XI}(f)\to\scrM_{r-1}^{\XI}(f)$ as spaces of equivariant lifts along highly connected maps.
  For $r\geq2$, let $G_r\coloneqq\Aut_{\XI}(\finset r)$.
  Let $\eta_N:\Conf_2(N)\to\calQ_{N^2}\Conf_2(N)$ be the stabilization unit.
  Under the adjunction of Definition~\ref{def:augmented-stabilization}, the map $\alpha_{K_2}$ corresponds to a $G_2$-equivariant map $\Conf_2(M)\to(f^2)^*\calQ_{N^2}\Conf_2(N)$ over $M^2$.
  By the discussion of arity two after Definition~\ref{def:full-marked-cones} and Lemma~\ref{lem:marked-equivalence}, $\scrM_2^{\XI}(f)$ is equivalent to the space of $G_2$-equivariant homotopy lifts of this adjoint map along $(f^2)^*\eta_N$.
  Each homotopy fiber $X$ of $\Conf_2(N)\hookrightarrow N^2$ is $(d-2)$-connected by Corollary~\ref{cor:configuration-inclusion-connectivity}.
  For $x\in X$, the splitting of the augmentation determined by $x$ identifies the map induced by $\eta_N$ on this homotopy fiber with the stabilization map $X\to Q(X,x)$ (see the paragraph after Definition~\ref{def:augmented-stabilization}).
  Thus $\eta_N$ and its pullback $(f^2)^*\eta_N$ are $\ell_2$-connected by Freudenthal.
  For $3\leq r\leq q$ and $m\in\scrM_{r-1}^{\XI}(f)$, Lemma~\ref{lem:marked-extension} gives an equivalence between $\hofib_m(\scrM_r^{\XI}(f)\to\scrM_{r-1}^{\XI}(f))$ and the space of $G_r$-equivariant homotopy lifts of $t_r(m)u_{r,M}:\Conf_r(M)\to(f^r)^*T_r(N)$ along $(f^r)^*u_{r,N}$.
  The pullback $(f^r)^*u_{r,N}$ of the block map is $\ell_r$-connected by Proposition~\ref{prop:block-connectivity}.

  For every $2\leq r\leq q$, the group $G_r$ acts freely on $\Conf_r(M)$.
  The equivariant homotopy pullback defining the lifts over $M^r$ is also a homotopy pullback in $\Fun(BG_r,\Spaces)$, since the forgetful functor from the slice category over $M^r$ preserves pullbacks.
  As in the proof of Proposition~\ref{prop:equivariant-lifting}, each of these spaces of lifts is therefore equivalent to the space of sections of a fibration over $\Conf_r(M)/G_r$ with $(\ell_r-1)$-connected fibers.
  This quotient has finite CW type and cohomological dimension at most $D_r=rd-c-r+1$ for all local systems by Lemma~\ref{lem:finite-free-model}, Proposition~\ref{prop:homotopy-dimension} and Lemma~\ref{lem:cochain-norm}, since $\Conf_r(M)$ is simply connected (Section~\ref{sec:graph-configurations}).
  Pulling the fibration back to a homotopy equivalent finite CW complex preserves the section space up to equivalence and the cohomological dimension bound for local systems.
  Since $\ell_r-D_r=c-r\geq0$, Lemma~\ref{lem:section-space-connectivity} shows that $\scrM_2^{\XI}(f)$ is $(c-3)$-connected and that, for $3\leq r\leq q$, each homotopy fiber of $\scrM_r^{\XI}(f)\to\scrM_{r-1}^{\XI}(f)$ is $(c-r-1)$-connected.
  Since $c-r-1\geq c-q-1$ for $r\leq q$, induction on $r$ proves the proposition.
\end{proof}

\begin{corollary}
  \label{cor:families-marked-equivalences}
  Let $(B,B_0)$ be a finite CW pair with $\dim B\leq c-q$, and let $b\mapsto f_b$ be a map from $B$ to the space $\hEq(M,N)$ of homotopy equivalences.
  A family of pairs $(g_b,h_b)$ is a section of the fibration constructed below, whose fiber at $b\in B$ is $\scrM_q^{\XI}(f_b)$.
  Every section over $B_0$ extends over $B$.
  For $j\coloneqq\ell_{q+1}-1=(q+1)(d-2)$, each such family over $B$ induces a map
  \[
    B\longrightarrow
    \operatorname{Eq}_{\Fun(\XI^{\op},\Spaces)}
    \bigl(P_j\Conf_\bullet(M),P_j\Conf_\bullet(N)\bigr).
  \]
\end{corollary}

\begin{proof}
  For $S\in\XI_{\leq q}$, we pull back $\Conf_S(N)\to N^S$ and its fiberwise suspension spectrum along $B\times M^S\to N^S$, $(b,x)\mapsto f_b^S(x)$.
  The stabilization maps $\Sigma^\infty_+$ in the definition of the spaces $\scrM_q^{\XI}(f_b)$ then form a map of spaces over $B$.
  The homotopy pullback of this map along the section $b\mapsto\alpha_\bullet(f_b)|_{\leq q}$ of its target, given by Proposition~\ref{prop:stable-comparison-diagram}, is a fibration over $B$ with fibers $\scrM_q^{\XI}(f_b)$, which are $(c-q-1)$-connected by Proposition~\ref{prop:marked-comparison-connectivity}.
  Since $\dim B\leq c-q$, any section over $B_0$ extends over the relative cells of $(B,B_0)$ to $B$.
  For each $b$, the pair $(g_b,h_b)$ and $\alpha_\bullet(f_b)|_{\leq q+1}$ give the middle equivalence in the zigzag of Proposition~\ref{prop:postnikov-propagation}.
  These equivalences form a family over $B$ because the homotopy pullbacks~\eqref{eq:block-target} and homotopy limits~\eqref{eq:postnikov-kan-extension} in their construction are functorial and so induce maps of mapping spaces.
  The outer maps $v_M$ and $v_N$ of the zigzag do not depend on $b$, and $P_jv_M$ and $P_jv_N$ are equivalences by Proposition~\ref{prop:postnikov-model-connectivity}.
  Composing $P_jv_M$, the truncated middle equivalence and the inverse of $P_jv_N$ gives the map in the statement.
\end{proof}
\subsection{Configuration bundles of a fiber-homotopy trivial sphere bundle}
\label{sec:families}

Corollary~\ref{cor:families-marked-equivalences} concerns families of homotopy equivalences between two fixed manifolds.
For a smooth fiber bundle, the fiber-homotopy type of the bundle need not determine that of its fiberwise configuration bundles, even after Postnikov truncation in the range of Theorem~\ref{thm:postnikov-comparisons}.
For a simply connected closed manifold, Naef--Willwacher give a necessary condition for a rational homotopy class of self-homotopy equivalences to come from the identity component $\Diff_0$ of the diffeomorphism group: its action on reduced circle-equivariant loop homology must respect the string cobracket as a graded derivation~\cite[\S\S1.1 and~10.1]{NaefWillwacher}.
For odd-dimensional spheres, the action on truncated configuration spaces detects a class in the kernel of the same map on homotopy groups.
Let $\hAut(X)$ denote the space of self-homotopy equivalences of $X$, and let $\hAut_1(S^d)\subset\hAut(S^d)$ be the degree-one component.
We always take the identity as basepoint.

\begin{proposition}\label{thm:sphere-actions-families}
  Let $d\geq3$ be odd and let $k\coloneqq 2d-3$.
  For each $r\geq3$, the action map
  \[
    \Diff_0(S^d)\longrightarrow\hAut(P_k\Conf_r(S^d))
  \]
  does not factor up to based homotopy through the canonical map $\Diff_0(S^d)\to\hAut_1(S^d)$.
  Moreover, there is a smooth $S^d$-bundle $E\to S^{2d-2}$ with a section and a section-preserving fiber-homotopy trivialization.
  For every $r\geq3$, the fiberwise $r$-point configuration bundle of $E$ is not fiber-homotopy trivial even after applying $P_k$ to the fibers.
\end{proposition}

\begin{proof}
  We find $\gamma\in\pi_kSO(d)$ such that, under $SO(d)\subset SO(d+1)\subset\Diff_0(S^d)$ and the action maps, its image has infinite order in $\pi_k\hAut(P_k\Conf_r(S^d))$ for every $r\geq3$ and finite order in $\pi_k\hAut_1(S^d)$.
  To detect the first image for each $r\geq3$, we exhibit the unit tangent bundle $STS^d=\{(x,v)\in S^d\times S^d\mid x\perp v\}$ as an $SO(d+1)$-equivariant retract of $\Conf_r(S^d)$.
  Let $\sigma_x:S^d\setminus\{x\}\to T_xS^d$ be stereographic projection from $x$, and choose distinct real numbers $t_2,\ldots,t_r$ with $t_2=-1$ and $t_3=1$.
  The maps $s_r:STS^d\to\Conf_r(S^d)$ and $q_r:\Conf_r(S^d)\to STS^d$ given by
  \[
    \begin{aligned}
      s_r(x,v)&\coloneqq\bigl(x,\sigma_x^{-1}(t_2v),\ldots,\sigma_x^{-1}(t_rv)\bigr),
      &q_r(x_1,\ldots,x_r)&\coloneqq\left(x_1,\frac{\sigma_{x_1}(x_3)-\sigma_{x_1}(x_2)}
      {\|\sigma_{x_1}(x_3)-\sigma_{x_1}(x_2)\|}\right)
    \end{aligned}
  \]
  are $SO(d+1)$-equivariant and satisfy $q_rs_r=\id_{STS^d}$.
  For $r=3$, Fadell's fiber-homotopy equivalence $\Conf_3(S^d)\simeq STS^d$ is recalled in~\cite[proof of Proposition~4.4]{FeichtnerZiegler}, and Karasev--Landweber~\cite[\S4]{KarasevLandweber} give an $\frakS_3$-equivariant deformation retraction onto regular triangles.

  Fix $(x,v)\in STS^d$, taking $x=(1,0)\in S(\R\oplus\R^d)=S^d$.
  The stabilizer $SO(d)$ of $x$ acts on the unit tangent sphere $S^{d-1}$ at $x$, and its orbit map at $v$ induces
  \[
    \pi_kSO(d)\otimes\Q\xrightarrow{\cong}
    \pi_kS^{d-1}\otimes\Q\cong\Q,
  \]
  since $d-1$ is even, $k=2(d-1)-1$, and the fiber $SO(d-1)$ of this orbit map has zero rational homotopy in degrees $k$ and $k-1$~\cite[Example~2.9]{Rotation}.
  Because $d$ is odd and $k+1>d$, \cite[Proposition~3]{Serre1951} gives $\pi_{k+1}(S^d)\otimes\Q=0$, so the fiber inclusion $S^{d-1}\hookrightarrow STS^d$ is injective on $\pi_k\otimes\Q$.
  Choose $\gamma\in\pi_kSO(d)$ whose image under the orbit map at $(x,v)$ is rationally nonzero in $\pi_k(STS^d)$.
  By equivariance and $q_rs_r=\id_{STS^d}$, the retraction $q_r$ carries the orbit map at $s_r(x,v)$ to the orbit map at $(x,v)$, so the orbit map at $s_r(x,v)$ sends $\gamma$ to a rationally nonzero class in $\pi_k\Conf_r(S^d)$.
  By naturality of the truncation map $\Conf_r(S^d)\to P_k\Conf_r(S^d)$, its composite with the orbit map at $s_r(x,v)$ is homotopic to the composite of $SO(d)\to\hAut(P_k\Conf_r(S^d))$ with evaluation at the image of $s_r(x,v)$.
  Since the truncation map induces an isomorphism on $\pi_k$, this composite sends $\gamma$ to a rationally nonzero class, so $\gamma$ maps to a rationally nonzero class in $\pi_k\hAut(P_k\Conf_r(S^d))$.

  On the sphere itself, $SO(d)$ fixes $x$, so its action factors through the space $\Map_*(S^d,S^d)$ of self-maps fixing $x$.
  Since $\Map_*(S^d,S^d)=\Omega^dS^d$, translation between its components gives $\pi_k(\Map_*(S^d,S^d),\id)\cong\pi_{k+d}(S^d)$.
  Since $k+d=3d-3>d$, this group is again finite by Serre's theorem, so some integer $n\geq1$ annihilates the image of $\gamma$ in it.
  Thus $n\gamma$ maps to zero in $\pi_k\hAut_1(S^d)$, whereas its image in $\pi_k\hAut(P_k\Conf_r(S^d))$ is rationally nonzero for every $r\geq3$, ruling out the factorization.

  Let $\eta\to S^{k+1}=S^{2d-2}$ be the oriented rank-$d$ vector bundle with clutching class $n\gamma$.
  For the trivial line bundle $\varepsilon^1$, let $E\coloneqq S(\varepsilon^1\oplus\eta)$ with section $(1,0)$.
  By the choice of $n$, the clutching map $S^k\to SO(d)$ of $E$ is homotopic in $\Map_*(S^d,S^d)$ to the constant map at $\id_{S^d}$.
  Since this homotopy takes values in self-homotopy equivalences of $S^d$ fixing $(1,0)$, it gives a fiber-homotopy trivialization of $E$ that preserves the section $(1,0)$.
  For each $r\geq3$, the fiberwise $k$th Postnikov stage of the $r$-point configuration bundle of $E$ is a fibration over $S^{2d-2}$ with fiber $P_k\Conf_r(S^d)$ and with clutching class the nonzero image of $n\gamma$ in $\pi_k\hAut(P_k\Conf_r(S^d))$.
  Changing the homotopy equivalence between the fiber over the basepoint and $P_k\Conf_r(S^d)$ changes this class by an automorphism, so this fibration is not fiber-homotopy trivial.
\end{proof}

\begin{remark}\label{rem:family-total-manifold}
  For $d=3$, the bundle $p:E\to S^4$ in the proof satisfies $E\simeq S^4\times S^3$ by fiber-homotopy triviality, but $E$ is not homeomorphic to $S^4\times S^3$.
  The clutching class of $\eta$ is rationally nonzero in $\pi_3SO(3)$, so the first Pontryagin class $p_1(\eta)\in H^4(S^4;\Q)$ is nonzero~\cite[\S3.2]{CrowleyEscher}.
  Moreover, $p^*:H^4(S^4;\Q)\to H^4(E;\Q)$ is injective because $p$ has a section.
  The vector-bundle isomorphism
  \[
    TE\oplus\varepsilon^1\cong
    p^*(TS^4\oplus\varepsilon^1\oplus\eta)
  \]
  and the stable triviality of $TS^4$ give $p_1(TE)=p^*p_1(\eta)\ne0$.
  Since $T(S^4\times S^3)$ is stably trivial, Novikov's topological invariance of rational Pontryagin classes~\cite[Theorem~1]{NovikovPontryagin} excludes a homeomorphism.
\end{remark}

\subsection*{Tool use}

I made extensive use of large language models from Anthropic and OpenAI, especially Astra~6.2 (Codex) and Opus~5.5 (Claude Code), to explore mathematical ideas, develop and critically examine arguments, and revise the exposition.
I take full responsibility for the mathematical claims, proofs, and references in this paper.

\printbibliography
\end{document}